\documentclass[11pt,a4paper]{amsart}

\usepackage[utf8]{inputenc}
\usepackage[T1]{fontenc}
\usepackage[english]{babel}
\usepackage{lmodern}
\usepackage{csquotes}
\usepackage{microtype}
\usepackage[a4paper,margin=2.5cm]{geometry}

\usepackage{amsmath,amssymb,amsthm,amsfonts}
\allowdisplaybreaks[4] 
\usepackage{dsfont}
\usepackage{xcolor}

\theoremstyle{plain}
\newtheorem{theorem}{Theorem}[section]
\newtheorem{proposition}[theorem]{Proposition}
\newtheorem{lemma}[theorem]{Lemma}
\newtheorem{corollary}[theorem]{Corollary}

\theoremstyle{definition}
\newtheorem{definition}[theorem]{Definition}
\newtheorem{assumption}[theorem]{Assumption}

\theoremstyle{remark}
\newtheorem{remark}[theorem]{Remark}
\newtheorem{notation}[theorem]{Notation}

\usepackage[hidelinks]{hyperref}
\usepackage{enumitem}

\usepackage[
  backend=biber,
  style=alphabetic,
  sorting=nyt,
  maxbibnames=99,
  giveninits=true,
  uniquename=init
]{biblatex}
\makeatletter
\patchcmd{\@setauthors}{\endtrivlist}{%
  \par\smallskip
  Institute of Applied Mathematics, Leibniz University Hannover, Germany\par
  \emph{Present address:} Faculty of Mathematics, University of Vienna, Austria\par
  \href{mailto:math@laurinrodacker.com}{math@laurinrodacker.com}%
  \endtrivlist}{}{\errmessage{Patching \string\@setauthors\space failed}}
\makeatother

\renewcommand{\O}{\mathcal{O}} 
\newcommand{\A}{\mathfrak{A}}
\newcommand{\Om}{\Omega}
\newcommand{\R}{\mathbb{R}}
\newcommand{\N}{\mathbb{N}}
\newcommand{\Z}{\mathbb{Z}}
\newcommand{\E}{\mathbb{E}}
\renewcommand{\P}{\mathbb{P}}  
\newcommand{\Filt}{\mathbb{F}}
\newcommand{\pO}{{\partial\O}}
\newcommand{\F}{\mathcal{F}}
\newcommand{\D}{\mathcal{D}}
\newcommand{\W}{\mathcal{W}}
\renewcommand{\H}{\mathcal{H}} 
\newcommand{\HS}{\mathrm{HS}}
\DeclareMathOperator{\divv}{div}
\newcommand{\norm}[1]{\lVert #1 \rVert}
\newcommand{\abs}[1]{\left\lvert #1 \right\rvert}
\renewcommand{\d}{\,\mathrm{d}}  
\newcommand{\into}{\int_\O}
\newcommand{\eps}{\varepsilon}
\newcommand{\f}[2]{\frac{#1}{#2}}
\newcommand{\set}[1]{{\{#1\}}}
\newcommand{\llogl}{{L\!\log\! L}}

\begin{document}

\title[Stochastic chemotaxis--consumption system]{Global well-posedness of a one-dimensional stochastic chemotaxis--consumption system}

\author{Laurin Rodacker}


\date{December 21, 2026}

\begin{abstract}
We consider the stochastic chemotaxis--consumption system
\begin{equation*}
    \begin{cases} 
    \d u=\bigl(\Delta u-\divv(u\nabla v)\bigr)\d t+u\circ\d\W_1,\\
    \d v=\bigl(\Delta v-uv\bigr)\d t+v\circ\d\W_2,
    \end{cases}
\end{equation*}
on a bounded interval with initial data $(u(0),v(0))=(u_0,v_0)$ and homogeneous Neumann boundary conditions, in which the equations for the cell density $u$ and for the concentration $v$ of the consumed signal are perturbed by multiplicative Stratonovich noise given by time-homogeneous spatial Wiener processes $\W_1$ and $\W_2$. We prove that the system has a global solution on $[0,\infty)$ which is strong in the probabilistic sense and pathwise unique, and that $u\ge0$ and $0\le v\le\bar v$, where $\bar v$ solves the linear equation without consumption. The proof does not use compactness arguments: a single cutoff acting on a pathwise norm of the whole solution pair allows us to apply Banach's fixed-point theorem on the given probability space. Bounds which are uniform in the truncation level are obtained from a Lyapunov functional consisting of the entropy $\int u\log u$ and a multiple of the Fisher information, $2\int|\nabla\sqrt v|^2$, as known from the deterministic consumption model. The $L^2$-norm of $u$, which is not controlled by this functional, is bounded in probability by a stochastic Gronwall argument.
We also prove continuous dependence in probability in the solution norm under uniform initial moment and Fisher-information bounds, and hence well-posedness, including uniqueness in law (for independent noises).
\end{abstract}

\maketitle

\section{Introduction}

Chemotaxis, the directed movement of cells along the gradient of a chemical signal, is classically modeled by the Keller--Segel system~\cite{KellerSegel1970,KellerSegel1971}; see~\cite{Horstmann2003,HillenPainter2009,BellomoBellouquidTaoWinkler2015} for surveys. In many situations the signal is not produced but consumed by the cells, a prominent example being aerobic bacteria such as \emph{Bacillus subtilis}, which swim towards higher oxygen concentrations and consume oxygen~\cite{TuvalEtAl2005}. The corresponding chemotaxis--consumption system reads
\begin{equation*}
    u_t=\Delta u-\divv(u\nabla v),\qquad v_t=\Delta v-uv,
\end{equation*}
see~\cite{Lankeit2023Survey} for a survey of its analysis. A central tool for this system is the energy-type functional $\into u\log u+\f12\into\frac{|\nabla v|^2}{v}$ (cf.~\cite{Winkler2012}).

Random fluctuations of the environment motivate stochastic versions of these models. In~\cite{HausenblasMukherjeeTran2022}, the one-dimensional Keller--Segel system with production of the signal is perturbed by multiplicative noise in Stratonovich form, given by time-homogeneous spatial Wiener processes, and the existence of martingale solutions is shown by compactness methods; pathwise uniqueness for this model is studied in~\cite{MukherjeeHausenblasTran2026}. Other stochastic chemotaxis models are treated, e.g., in~\cite{HuangQiu2021,MisiatsStanzhytskyiTopaloglu2022,ChenZhaiZhang2024,MukherjeeHausenblasZakaria2025}, and stochastic chemotaxis--fluid systems, in which the signal is consumed, e.g., in~\cite{ZhaiZhang2020,ZhangLiu2022,HausenblasJidjouRazafimandimby2023}. In these chemotaxis--fluid systems, the noise acts on the fluid equation and, in~\cite{HausenblasJidjouRazafimandimby2023}, also as transport noise on the equation for the signal, whereas no noise acts directly on the equation for the cell density. In the models without fluid, all of which involve production of the signal, the noise acts on the equation for the cell density~\cite{HuangQiu2021,MisiatsStanzhytskyiTopaloglu2022,ChenZhaiZhang2024} or, as in~\cite{HausenblasMukherjeeTran2022}, on both equations~\cite{MukherjeeHausenblasZakaria2025}. To our knowledge, the chemotaxis--consumption system with multiplicative noise on both equations has not been treated before.

In this paper we study the chemotaxis--consumption system with the noise of~\cite{HausenblasMukherjeeTran2022}, i.e.\ system~\eqref{eq:main-system} below on a bounded interval. Our main result, Theorem~\ref{thm:main}, states that under moment assumptions on the initial data, which include the integrability of the Fisher information of $v_0$, the system has a global solution on $[0,\infty)$ on the given stochastic basis, and that this solution is pathwise unique. Moreover, $u\ge0$ and $0\le v\le\bar v$, where $\bar v$ solves the linear equation without consumption, and, for every $T>0$,
\begin{multline*}
    \E\Big[\sup_{t\in[0,T]}\norm{u(t)}_{\llogl_\O}\Big]+\E\Big[\sup_{t\in[0,T]}\into|\nabla\sqrt{v(t)}|^2\d x\Big]\\
    +\E\Big[\int_0^T\!\!\into\Big(\frac{|\nabla u|^2}{u}+\frac{|\Delta v|^2}{v}+u\frac{|\nabla v|^2}{v}\Big)\d x\d t\Big]\le C(T) .
\end{multline*}
If higher moments of the initial data are finite, we moreover obtain moment bounds for $\nabla v$ in $L^\infty(0,T;L^2(\O))\cap L^2(0,T;H^1(\O))$, see Theorem~\ref{thm:main}(ii).
Corollary~\ref{cor:continuous-dependence} adds continuous dependence in probability in the full solution norm under uniform bounds from Assumption~\ref{ass:setting}, and Remark~\ref{rem:wellposedness} establishes uniqueness in law, completing the well-posedness result.

In contrast to~\cite{HausenblasMukherjeeTran2022}, we do not use compactness arguments. We truncate the nonlinearities by a single cutoff, which acts on both equations and depends on a pathwise norm of the whole pair $(u,v)$ (Section~\ref{subsec:step-1}). On short time intervals the truncated coefficients are then Lipschitz continuous with deterministic constants, and Banach's fixed-point theorem yields a unique solution of the truncated system on the given probability space. Non-negativity of $u$ and the comparison $0\le v\le\bar v$ follow from It\^o formulas for the negative and positive parts (Section~\ref{subsec:step-2}), and the truncated solutions are consistent up to suitable stopping times (Section~\ref{subsec:step-3}). The central estimate is a Lyapunov estimate for the functional $\mathcal L(u,v)=\into u\log u+2\into|\nabla\sqrt v|^2$, uniform in the truncation level (Section~\ref{subsec:step-4}). Since $2\into|\nabla\sqrt v|^2=\f12\into\frac{|\nabla v|^2}{v}$, $\mathcal L$ is the energy-type functional of the deterministic system mentioned above. In the deterministic case, $\mathcal L$ is nonincreasing along solutions, the mass $\into u$ is conserved and $\norm{v(t)}_{L^\infty(\O)}\le\norm{v_0}_{L^\infty(\O)}$ by the maximum principle. In the stochastic system, the noise adds It\^o correction terms and martingale terms to the evolution of $\mathcal L$, the mass of $u$ is no longer conserved, and $v$ is only bounded by the random function $\bar v$. We therefore bound $\mathcal L$ in expectation on finite time intervals, with a constant depending on $T$. To make the estimate rigorous we prove It\^o formulas for regularized versions of both parts of $\mathcal L$, the one for the Fisher information term being an It\^o formula in $H^1(\O)$. Since $\mathcal L$ does not control the $L^2$-norm of $u$ in expectation, we finally show by a stochastic Gronwall argument that the pathwise norms of the truncated solutions are bounded in probability, uniformly in the truncation level (Section~\ref{subsec:step-5}). This yields existence on $[0,T]$ for every $T>0$, and pathwise uniqueness follows from the same Lipschitz estimates. By pathwise uniqueness, the solutions for different $T$ coincide on their common time interval and therefore define a global solution on $[0,\infty)$. A similar strategy, combining a truncation, Banach's fixed-point theorem and a Lyapunov functional, was recently used in~\cite{WangLiHuang2026} for a two-dimensional parabolic--parabolic Keller--Segel system with production of the signal, in which nonlocal multiplicative noise acts only on the equation for the cell density.

The paper is organized as follows. Section~\ref{sec:prelim} introduces the setting and collects notation and preliminaries, in particular It\^o formulas for functionals of the form $\into\psi(w)$ in a Gelfand triple. In Section~\ref{sec:main-result} we formulate the problem and state the main result. Section~\ref{sec:main-proof} contains the proof, divided into Steps~I--V as described above.

\section{Setting, Notation and Preliminaries}
\label{sec:prelim}

Throughout, let $\O\subset\R$ be a bounded open interval (so $d=1$) with boundary $\pO=\set{a,b}$ and length $L:=b-a$. In this section only, fix an arbitrary finite time horizon $T>0$. Let $\A=(\Om,\F,\Filt,\P)$ be a complete filtered probability space, where $\Filt=(\F_t)_{t\in[0,T]}$ satisfies the usual conditions, i.e.\ $\F_0$ contains all $\P$-null sets of $\F$ and $\F_t=\bigcap_{s>t}\F_s$ for all $t\in[0,T)$. In this section, $\H$ denotes a separable Hilbert space and $\W$ a cylindrical Wiener process on $\H$ over $\A$; for the system below they are specified in Assumption~\ref{ass:noise}. In Section~\ref{sec:main-result}, the stochastic basis and the driving Wiener processes are specified for all $t\ge0$. The tools of this section are then applied to their restrictions to finite time intervals.

We study the stochastic chemotaxis--consumption system, in Stratonovich form, with $\F_0$-measurable random initial data $u_0\colon\Om\to L^2(\O)$ and $v_0\colon\Om\to H^1(\O)$ (see Assumption~\ref{ass:setting}) and two cylindrical Wiener processes $\W_1$, $\W_2$ (see Assumption~\ref{ass:noise}),
\begin{equation}\label{eq:main-system}
    \begin{cases}
        \d u = \bigl(\Delta u - \divv(u\nabla v)\bigr)\d t + u\circ\d\W_1, & \text{in }(0,T)\times\O,\\[2pt]
        \d v = \bigl(\Delta v - uv\bigr)\d t + v\circ\d\W_2, & \text{in }(0,T)\times\O,\\[2pt]
        \partial_\nu u=\partial_\nu v=0, & \text{on }(0,T)\times\pO,\\[2pt]
        (u(0),v(0)) = (u_0,v_0), & \text{in }\O.
    \end{cases}
\end{equation}
The notion of solution used in this paper is introduced in Definition~\ref{def:solution}; other notions of solution are discussed in Remark~\ref{rem:solution-concepts}.

In this section we fix notation (Section~\ref{subsec:notation}) and collect the stochastic tools used in the proof. Section~\ref{subsec:ito-hilbert} recalls It\^o's formula in Hilbert spaces. Since the equations in Section~\ref{sec:main-proof} hold only in a weak sense, Section~\ref{subsec:ito-psi} states an It\^o formula for functionals $\into\psi(w)$ in a Gelfand triple, whose proof is given in Appendix~\ref{app:ito-psi}. This formula is the main tool for the estimates in Section~\ref{sec:main-proof}. Section~\ref{subsec:tools} contains It\^o's product rule and the Burkholder--Davis--Gundy inequality, as well as Agmon's inequality in one dimension.

\subsection{Notation}\label{subsec:notation}

\begin{notation}
We write $L^r_\O:=L^r(\O)$ for $r\in[1,\infty]$, $H^k_\O:=H^k(\O)$ for $k\in\N$, and $(H^1_\O)^*$ for the dual space of $H^1_\O$.
For $s,t\in\R$ let $s\wedge t:=\min\{s,t\}$ and $s\vee t:=\max\{s,t\}$.
The positive and negative parts of a real-valued function $w$ are $w^+:=\max\{w,0\}$ and $w^-:=\max\{-w,0\}$, so that $w=w^+-w^-$ and $w^\pm\ge0$. For separable Hilbert spaces $K$ and $U$, $L_2(K,U)$ denotes the space of Hilbert--Schmidt operators $\Phi\colon K\to U$ with the norm $\norm{\Phi}_{L_2(K,U)}^2:=\sum_k\norm{\Phi f_k}_U^2$, where $(f_k)_k$ is an orthonormal basis of $K$ (the norm does not depend on its choice), also written $\norm{\Phi}_\HS$, cf.~\cite[Appendix~C]{DaPratoZabczyk2014}. A \emph{random time} is a random variable $\sigma\colon\Om\to[0,T]$, and a random time $\sigma$ is a \emph{stopping time} if $\{\sigma\le t\}\in\F_t$ for all $t\in[0,T]$. Two processes $X,Y\colon[0,T]\times\Om\to E$ with values in a set $E$ are \emph{indistinguishable} if there is a $\P$-null set $N$ such that $X(t,\omega)=Y(t,\omega)$ for all $t\in[0,T]$ and $\omega\in\Om\setminus N$. For a random time $\sigma$ we say that $X=Y$ on $[0,\sigma]$ if there is a $\P$-null set $N$ such that $X(t,\omega)=Y(t,\omega)$ for all $\omega\in\Om\setminus N$ and $t\in[0,\sigma(\omega)]$. For a measurable $f\colon\O\to\R$ let $f^*(\zeta):=\inf\{\lambda\ge0:|\{x\in\O:|f(x)|>\lambda\}|\le \zeta\}$, $\zeta\ge0$, be its decreasing rearrangement. The norm of the Zygmund space $\llogl(\O)$ is $\norm{f}_{\llogl_\O}:=\int_0^{|\O|}f^*(\zeta)\log\frac{|\O|}{\zeta}\d \zeta\in[0,\infty]$; for $\O=(0,1)$ this is the norm of~\cite[Notation~2.2]{HausenblasMukherjeeTran2022}.
\end{notation}

\subsection{\texorpdfstring{It\^o's Formula in Hilbert Spaces}{Ito's Formula in Hilbert Spaces}}\label{subsec:ito-hilbert}

We recall It\^o's formula for processes with values in a Hilbert space $H$ whose drift takes values in $H$ itself.

\begin{theorem}[It\^o formula]\label{thm:ito}
    Let $H$ be a separable Hilbert space, $\W$ a cylindrical Wiener process on $\H$ over $\A$, $(e_k)_{k\in\Z}$ an orthonormal basis of $\H$, and let $\phi\in C^2(H;\R)$ such that $\phi$, $D\phi$ and $D^2\phi$ are uniformly continuous on bounded subsets of $H$. Let $X$ be an adapted process which fulfills
    \begin{equation*}
        X(t) = X(0) + \int_0^t F(s)\d s + \int_0^t G(s)\d\W(s), \qquad\forall t\in[0,T],
    \end{equation*}
    where $F$ and $G$ are progressively measurable processes with values in $H$ and $L_2(\H,H)$, respectively, such that $F\in L^1(0,T;H)$ and $G\in L^2(0,T;L_2(\H,H))$ $\P$-a.s.
    Then $\P$-a.s.\ for all $t\in[0,T]$ the following It\^o formula holds
    \begin{align*}
        \phi(X(t)) &= \phi(X(0)) + \int_0^t D\phi(X(s))[F(s)]\d s + \int_0^t D\phi(X(s))[G(s)\d\W(s)] \\ 
        &\quad + \f12\sum_{k\in\Z}\int_0^t D^2\phi(X(s))[G(s)e_k, G(s)e_k]\d s.
    \end{align*}
\end{theorem}
\begin{proof}
    See~\cite[Theorem~4.32]{DaPratoZabczyk2014}.
\end{proof}

\subsection{\texorpdfstring{It\^o's Formula for $\into\psi(w)$ in a Gelfand Triple}{Ito's Formula for int psi(w) in a Gelfand Triple}}\label{subsec:ito-psi}

The equations in Section~\ref{sec:main-proof} hold only in a weak (variational) sense: their drift takes values in the dual space $(H^1(\O))^*$, so Theorem~\ref{thm:ito} cannot be applied directly in $L^2(\O)$. In this subsection we derive an It\^o formula for functionals $\into\psi(w)$ in the Gelfand triple $H^1(\O)\hookrightarrow L^2(\O)\hookrightarrow(H^1(\O))^*$. The main result is Proposition~\ref{cor:ito-psi-lip} for $\psi$ with Lipschitz continuous derivative, which is used in Section~\ref{sec:main-proof} for $\psi(\zeta)=\zeta^2$, $\psi(\zeta)=(\zeta^\pm)^2$ and the regularized entropy. For $\psi\in C^2(\R)$ with bounded second derivative, the formula is a special case of the It\^o formula for variational solutions in~\cite[Lemma~2.15]{Pardoux2021}. The Lipschitz case then follows by mollifying $\psi$, where the level sets on which $\psi''$ may jump have to be controlled. The details are given in Appendix~\ref{app:ito-psi}.

\paragraph{\textbf{\upshape Setting.}} Throughout the rest of this subsection we assume:
\begin{enumerate}[label=(S\arabic*)]
    \item\label{S1} $\O=(a,b)\subseteq\R$ is a bounded open interval, $H:=L^2(\O)$ and $V:=H^1(\O)$ with $(y,\varphi)_V:=\into\nabla y\cdot\nabla\varphi+\into y\varphi$, and $V\hookrightarrow H\cong H^*\hookrightarrow V^*$. Since $d=1$, we have $V\hookrightarrow C(\overline{\O})$ with $\|y\|_{L^\infty_\O}\le C_E\|y\|_V$ (Remark~\ref{rem:agmon}).
    \item\label{S2} $\W$ is a cylindrical Wiener process on $\H$ over $\A$ and $(e_k)_{k\in\Z}$ is an orthonormal basis of $\H$.
    \item\label{S3} $w_0$ is an $\mathcal F_0$-measurable $H$-valued random variable, and $w$, $F$, $G$ are progressively measurable processes with values in $H$, $V^*$ and $L_2(\H,H)$, respectively, such that $\P$-a.s.
    \begin{equation*}
        w\in L^\infty(0,T;H)\cap L^2(0,T;V),\qquad F\in L^2(0,T;V^*),\qquad G\in L^2(0,T;L_2(\H,H)).
    \end{equation*}
    Moreover, for every $\varphi\in V$, $\P$-a.s.,
    \begin{equation}\label{eq:weak-ito}
        \into w(t)\varphi=\into w_0\varphi+\int_0^t\langle F(s),\varphi\rangle_{V^*,V}\d s+\int_0^t\big(\varphi,G(s)\d\W(s)\big)_H\qquad\forall t\in[0,T].
    \end{equation}
\end{enumerate}
Let $\Xi$ be an $H$-valued progressively measurable process with $\int_0^T\|G^*\Xi\|_\H^2\d s<\infty$ $\P$-a.s. Then $\int_0^t(\Xi,G\d\W)_H$ denotes the stochastic integral of the $L_2(\H,\R)$-valued integrand $h\mapsto(\Xi(s),G(s)h)_H$. Its norm satisfies $\|G(s)^*\Xi(s)\|_\H\le\|G(s)\|_{L_2(\H,H)}\|\Xi(s)\|_H$. For $\psi\colon\R\to\R$ we consider the formula
\begin{equation}\label{eq:ito-psi}
    \begin{aligned}
        \into\psi(w(t))&=\into\psi(w_0)+\int_0^t\langle F,\psi'(w)\rangle_{V^*,V}\d s+\int_0^t\big(\psi'(w),G\d\W(s)\big)_H\\
        &\quad+\f12\sum_{k\in\Z}\int_0^t\into\psi''(w)\,(Ge_k)^2\d s .
    \end{aligned}
\end{equation}

\begin{proposition}[It\^o formula for $\into\psi(w)$]\label{cor:ito-psi-lip}
    Assume \ref{S1}--\ref{S3}. Let $\psi\in C^1(\R)$ such that $\psi'$ is Lipschitz continuous with constant $L_\psi$ and $\psi\in C^2(\R\setminus\{\zeta_1,\dots,\zeta_m\})$ for finitely many points $\zeta_1<\dots<\zeta_m$. Let $\psi''\colon\R\to\R$ denote the second derivative on $\R\setminus\{\zeta_1,\dots,\zeta_m\}$, extended by arbitrary values in $[-L_\psi,L_\psi]$ at $\zeta_1,\dots,\zeta_m$.

    Then $\P$-a.s.\ $\psi'(w)\in L^2(0,T;V)\cap L^\infty(0,T;H)$ with $\nabla\psi'(w)=\psi''(w)\nabla w$, and all terms in \eqref{eq:ito-psi} are well defined. For every $t\in[0,T]$, \eqref{eq:ito-psi} holds $\P$-a.s. In particular, the right-hand side of \eqref{eq:ito-psi} does not depend on the choice of $\psi''(\zeta_j)$. If in addition $w\in C([0,T];H)$ $\P$-a.s., then $\P$-a.s.\ \eqref{eq:ito-psi} holds for all $t\in[0,T]$ simultaneously.
\end{proposition}
The proof is given in Appendix~\ref{app:ito-psi}.

\begin{remark}[Example]\label{rem:ito-psi-examples}
    $\psi(\zeta)=\f12(\zeta^-)^2$ satisfies Proposition~\ref{cor:ito-psi-lip} with $\zeta_1=0$, $\psi'(\zeta)=-\zeta^-$ and $\psi''=\mathds 1_{(-\infty,0)}$:
        \begin{align*}
            \f12\|w^-(t)\|_H^2&=\f12\|w_0^-\|_H^2-\int_0^t\langle F,w^-\rangle_{V^*,V}\d s-\int_0^t\big(w^-,G\d\W(s)\big)_H\\
            &\quad+\f12\sum_{k\in\Z}\int_0^t\into\mathds 1_{\{w<0\}}(Ge_k)^2\d s .
        \end{align*}
        Analogously, $\psi(\zeta)=\f12(\zeta^+)^2$ satisfies Proposition~\ref{cor:ito-psi-lip} with $\zeta_1=0$, $\psi'(\zeta)=\zeta^+$ and $\psi''=\mathds 1_{(0,\infty)}$, and the same applies to the truncations $\psi(\zeta)=\f12((\zeta-\kappa)^\pm)^2$, $\kappa\in\R$, with $\zeta_1=\kappa$.
\end{remark}

\begin{remark}[Neumann eigenbasis]\label{rem:neumann-basis}
    Let $(\varphi_j,\mu_j)_{j\in\N_0}$ be the $L^2(\O)$-orthonormal Neumann eigenpairs of $-\Delta$, i.e.\ $\varphi_0=L^{-1/2}$, $\varphi_j(x)=(2/L)^{1/2}\cos\big(j\pi(x-a)/L\big)$ for $j\ge1$, and $\mu_j=(j\pi/L)^2$ for $j\in\N_0$. Since $\partial_x\varphi_j(a)=\partial_x\varphi_j(b)=0$ and $-\partial_x^2\varphi_j=\mu_j\varphi_j$, integration by parts gives $(\varphi_j,y)_V=(1+\mu_j)(\varphi_j,y)_H$ for $y\in V$. Hence $\big((1+\mu_j)^{-1/2}\varphi_j\big)_j$ is an orthonormal basis of $V$. It is complete, since $(y,\varphi_j)_V=0$ for all $j$ implies $(y,\varphi_j)_H=0$ for all $j$, i.e.\ $y=0$. With $y_j:=(y,\varphi_j)_H$ and $f_j:=\langle f,\varphi_j\rangle_{V^*,V}$, the Riesz representation in $V$ yields
    \begin{equation*}
        \|y\|_H^2=\sum_jy_j^2,\qquad\|y\|_V^2=\sum_j(1+\mu_j)y_j^2,\qquad\|f\|_{V^*}^2=\sum_j(1+\mu_j)^{-1}f_j^2 .
    \end{equation*}
\end{remark}

\subsection{Further Tools}\label{subsec:tools}

Finally, we recall two standard tools from stochastic analysis and Agmon's inequality in one dimension.

\begin{lemma}[It\^o product rule]\label{lem:ito-product}
    Let $X$ be a real continuous semimartingale and $Y$ a real continuous adapted process of finite variation, e.g.\ $Y(t)=e^{-ct}$ with $c\in\R$ or $Y(t)=\exp\big(-\int_0^t\kappa(s)\d s\big)$ with a progressively measurable process $\kappa$ satisfying $\int_0^T|\kappa|\d s<\infty$ $\P$-a.s. Then $\langle X,Y\rangle\equiv0$ and $\P$-a.s.\ for all $t\in[0,T]$
    \begin{equation*}
        X(t)Y(t)=X(0)Y(0)+\int_0^tY(s)\d X(s)+\int_0^tX(s)\d Y(s).
    \end{equation*}
\end{lemma}
\begin{proof}
    This is the integration by parts formula for continuous semimartingales, see~\cite[Ch.~IV, \S3]{RevuzYor1999}; the bracket $\langle X,Y\rangle$ vanishes since $Y$ is continuous and of finite variation.
\end{proof}

\begin{lemma}[Burkholder--Davis--Gundy inequality]\label{lem:bdg}
    Let $\W$ be a cylindrical Wiener process on $\H$ over $\A$, let $U$ be a separable Hilbert space, let $\Phi$ be a progressively measurable $L_2(\H,U)$-valued process with $\int_0^T\norm{\Phi(s)}_{L_2(\H,U)}^2\d s<\infty$ $\P$-a.s., and let $p\in(0,\infty)$. Then there is a constant $C_{\mathrm{BDG},p}>0$, depending only on $p$, such that for every stopping time $\tau\le T$
    \begin{equation*}
        \E\Big[\sup_{t\in[0,\tau]}\Big\|\int_0^t\Phi(s)\d\W(s)\Big\|_U^p\Big]\le C_{\mathrm{BDG},p}\,\E\Big[\Big(\int_0^\tau\norm{\Phi(s)}_{L_2(\H,U)}^2\d s\Big)^{p/2}\Big].
    \end{equation*}
\end{lemma}
\begin{proof}
    This is the special case $S\equiv I$ of the maximal inequality for stochastic convolutions with contraction semigroups in~\cite[Prop.~1.3(ii) and Remark~1.2]{HausenblasSeidler2008} (the driving martingale being continuous, all $p\in(0,\infty)$ are admissible).
\end{proof}

\begin{remark}[Agmon's inequality in one dimension]\label{rem:agmon}
    Let $C_E:=(2+\f1L)^{1/2}$. Then for all $w\in H^1(\O)$
    \begin{equation*}
        \norm{w}_{L^\infty_\O}^2\le C_E^2\norm{w}_{L^2_\O}\norm{w}_{H^1_\O}\le C_E^2\norm{w}_{H^1_\O}^2,
    \end{equation*}
    in particular $\norm{w}_{L^\infty_\O}\le C_E\norm{w}_{H^1_\O}$ and $H^1(\O)\hookrightarrow L^\infty(\O)$. Indeed, $w$ is absolutely continuous, and for $x,y\in\O$ we have $w(x)^2=w(y)^2+2\int_y^xw\,\partial_xw\d z\le w(y)^2+2\norm{w}_{L^2_\O}\norm{\partial_xw}_{L^2_\O}$. Averaging over $y\in\O$ gives $w(x)^2\le\f1L\norm{w}_{L^2_\O}^2+2\norm{w}_{L^2_\O}\norm{\partial_xw}_{L^2_\O}$, which implies the claim. This embedding, which holds only for $d=1$, is used throughout Section~\ref{sec:main-proof}, together with the one-dimensional identities of Lemma~\ref{lem:step4-v}.
\end{remark}

\section{Statement of the Main Result}
\label{sec:main-result}

\subsection{Formulation of the Problem}

Let $\O=(a,b)\subset\R$ be a bounded open interval with length $L:=b-a$ (as in Section~\ref{sec:prelim}), let $\H_1$ and $\H_2$ be separable Hilbert spaces and let $T>0$. Let $\A=(\Om,\F,\Filt,\P)$ be a complete filtered probability space whose filtration $\Filt = (\F_t)_{t\ge0}$ satisfies the usual conditions. On $[0,T]$ we use the restricted filtration $(\F_t)_{t\in[0,T]}$, which again satisfies the usual conditions, as in Section~\ref{sec:prelim}. We keep writing $\A$ and $\Filt$ for the restricted objects.
Let $\W_1$ and $\W_2$ be cylindrical Wiener processes on $\H_1$ and $\H_2$, respectively, over $\A$ and defined for all $t\ge0$ (see \cite[Section~4.1]{DaPratoZabczyk2014}), i.e.\ each $\W_i$ is given by a series with respect to an orthonormal basis of $\H_i$, $i=1,2$, see Assumption~\ref{ass:noise}.

The noise models intrinsic fluctuations; therefore the stochastic integrals in~\eqref{eq:main-system} are understood in the Stratonovich sense (cf.~\cite{WongZakai1965} for the justification of this interpretation by smooth approximations of the noise, and~\cite[Section~4.5.1]{DuanWang2014} for the conversion into It\^o form).

As in~\cite{HausenblasMukherjeeTran2022}, we use the orthonormal basis $(e_k)_{k\in\Z}$ of $L^2(\O)$ consisting of trigonometric functions:
\begin{equation*}
    e_k(x) =
    \begin{cases}
        \sqrt{2/L}\,\sin\big(2\pi k(x-a)/L\big), & \text{if }k\ge1,\ x\in\O, \\
        1/\sqrt L, & \text{if }k = 0,\ x\in\O, \\
        \sqrt{2/L}\,\cos\big(2\pi k(x-a)/L\big), & \text{if }k\le-1,\ x\in\O.
    \end{cases}
\end{equation*}
Since $\O\subset\R$ is an interval, $(e_k)_{k\in\Z}$ is precisely the standard real (periodic) Fourier basis of $L^2(\O)$; we write $\lambda_k:=(2\pi k/L)^2$ for the associated frequencies, so that $\norm{\nabla e_k}_{L^2_\O}^2=\lambda_k$. This basis is chosen for the pointwise identity $\sum_{k\in\Z}\big(e_k^{(\delta_1)}(x)\big)^2=2\gamma_1$ used in Section~\ref{subsec:to-ito} below, which relies on the paired sine/cosine structure; since its sine functions do not satisfy the Neumann boundary condition, it is \emph{not} the Neumann-Laplacian eigenbasis $(\varphi_j)_{j\in\N_0}$ of Remark~\ref{rem:neumann-basis}, which is used, e.g., for the mild forms in the proofs of Lemmas~\ref{lem:u-forcing} and~\ref{lem:v-forcing}.
We impose the following regularity assumption on the noises. It ensures that $\W_1$ and $\W_2$ take values (in the Hilbert--Schmidt sense, cf.~\cite[Section~4.1]{DaPratoZabczyk2014}) in $L^2(\O)$ and $H^1(\O)$, respectively.

\begin{assumption}\label{ass:noise}
    For a sequence $(\eta_k)_{k\in\Z}\subset(0,\infty)$ with $\sum_{k\in\Z}\eta_k^2<\infty$ and $\eta_{-k}=\eta_k$ for all $k\in\Z$ (this symmetry is what makes the correction term in Section~\ref{subsec:to-ito} below a multiple of the identity, cf.\ the pointwise identity there), let $\H$ be the \emph{Bessel potential space} $\H:=\Big\{\sum_{k\in\Z}c_ke_k : \sum_{k\in\Z}\eta_k^{-2}c_k^2<\infty\Big\}$, a separable Hilbert space with orthonormal basis $e_k^{(\delta_1)}:=\eta_ke_k$, $k\in\Z$ (the superscript $(\delta_1)$ is only a label; for $\eta_k=(1+\lambda_k)^{-\delta_1/2}$ as in Remark~\ref{rem:bessel-potential-example} it is the order of $\H$). Then the embedding $\iota\colon\H\to L^2(\O)$, $e_k^{(\delta_1)}\mapsto\eta_ke_k$, is a Hilbert--Schmidt operator (cf.~\cite[Section~4.1]{DaPratoZabczyk2014}), since $\norm{\iota}_\HS^2=\sum_{k\in\Z}\eta_k^2<\infty$ by assumption. The Wiener process $\W$ is a cylindrical process on $\H$, i.e.\ $\W=\sum_{k\in\Z}\beta_ke_k^{(\delta_1)}=\sum_{k\in\Z}\eta_k\beta_ke_k$ for independent real Wiener processes $(\beta_k)_{k\in\Z}$, cf.~\cite[Section~4.1]{DaPratoZabczyk2014}. We set $\H_1:=\H$ and $\W_1:=\W$.
    The second noise $\W_2=\sum_{k\in\Z}\beta_k^{(2)}e_k^{(\delta_2)}$ is constructed in the same way from a sequence $(\eta_k^{(2)})_{k\in\Z}\subset(0,\infty)$ with $\eta_{-k}^{(2)}=\eta_k^{(2)}$, $e_k^{(\delta_2)}:=\eta_k^{(2)}e_k$ and mutually independent real Wiener processes $(\beta_k^{(2)})_{k\in\Z}$, where we additionally require $\sum_{k\in\Z}\big(\eta_k^{(2)}\big)^2\lambda_k<\infty$, i.e.\ $\W_2$ takes values (in the Hilbert--Schmidt sense) in $H^1(\O)$. Thus $\W_2$ is a cylindrical Wiener process on the Bessel potential space $\H_2:=\big\{\sum_{k\in\Z}c_ke_k:\sum_{k\in\Z}(\eta_k^{(2)})^{-2}c_k^2<\infty\big\}$ with orthonormal basis $(e_k^{(\delta_2)})_{k\in\Z}$, and $\iota_2\colon\H_2\to L^2(\O)$ denotes the corresponding embedding. We do not assume that $\W_1$ and $\W_2$ are independent.
\end{assumption}

The condition $\sum_{k\in\Z}\big(\eta_k^{(2)}\big)^2\lambda_k<\infty$ is needed for the $H^2$-regularity of $v$ (Lemma~\ref{lem:v-forcing}), without which $\int_0^t\norm{v}_{H^2_\O}^2\d s$ may be infinite, so that the cutoff $\theta_n$ in Definition~\ref{def:truncated-system}, which involves $\norm{\cdot}_{\mathcal Y_t}$, would vanish from some time on for every $n$ and could not be lifted as $n\to\infty$.

\begin{remark}[Example]\label{rem:bessel-potential-example}
    As a concrete instance of Assumption~\ref{ass:noise}, following the construction of~\cite[Remark~2.4]{HausenblasMukherjeeTran2022}, one may take $\eta_k:=(1+\lambda_k)^{-\delta_1/2}$ for a fixed $\delta_1>\tfrac12$; then $\sum_{k\in\Z}\eta_k^2=\sum_{k\in\Z}(1+\lambda_k)^{-\delta_1}<\infty$, $\gamma_1=\tfrac1{2L}\sum_{k\in\Z}\eta_k^2<\infty$ (see Section~\ref{subsec:to-ito}), and $\H=H^{\delta_1}_{\mathrm{per}}(\O)$ is the periodic Sobolev space of order $\delta_1$ (with an equivalent norm), with orthonormal basis $e_k^{(\delta_1)}=(1+\lambda_k)^{-\delta_1/2}e_k$. In~\cite[Remark~2.4]{HausenblasMukherjeeTran2022} the choice $\delta_1>\tfrac32$ is made; \cite[Assumption~2.3]{HausenblasMukherjeeTran2022} additionally requires $\iota$ to be Hilbert--Schmidt into $H^s(\O)$ for some $s>\tfrac12$, which is not needed here. For $\W_2$ one takes analogously $\eta_k^{(2)}:=(1+\lambda_k)^{-\delta_2/2}$; then $\gamma_2'=\tfrac1{2L}\sum_{k\in\Z}\big(\eta_k^{(2)}\big)^2\lambda_k<\infty$ (see Section~\ref{subsec:to-ito}) if and only if $\delta_2>\f32$, which is exactly the threshold of~\cite{HausenblasMukherjeeTran2022}.
\end{remark}

\subsection{\texorpdfstring{Conversion to It\^o Form and Notion of Solution}{Conversion to Ito Form and Notion of Solution}}
\label{subsec:to-ito}

Since It\^o's formula is our main tool, we first transform the system from the Stratonovich form to the It\^o form.

The noise terms $u\circ\d\W_1$ and $v\circ\d\W_2$ in~\eqref{eq:main-system} act through the (pointwise multiplication) operators $B_i(w)\colon\H_i\to L^2(\O)$, $B_i(w)h:=w\,\iota_ih$, $i=1,2$, where $\iota_1:=\iota$, i.e.\ $u\circ\d\W_1=B_1(u)\circ\d\W_1$ and $v\circ\d\W_2=B_2(v)\circ\d\W_2$. By definition of the cylindrical Wiener process (Assumption~\ref{ass:noise}), $B_1(w)\circ\d\W_1=\sum_{k\in\Z}w\,e_k^{(\delta_1)}\circ\d\beta_k$. For a scalar Stratonovich SDE $\d X=b(X)\d t+\sigma(X)\circ\d\beta$, the equivalent It\^o SDE is $\d X=\big(b(X)+\tfrac12\sigma(X)\sigma'(X)\big)\d t+\sigma(X)\d\beta$ (cf.~\cite[Section~4.5.1]{DuanWang2014}). Applied term-by-term to each channel $k$ of $B_1(w)\circ\d\W_1=\sum_k(we_k^{(\delta_1)})\circ\d\beta_k$, with $\sigma_k(w):=we_k^{(\delta_1)}$ so that $\sigma_k'(w)=e_k^{(\delta_1)}$, the correction term for channel $k$ is $\tfrac12\sigma_k(w)\sigma_k'(w)=\tfrac12w\big(e_k^{(\delta_1)}\big)^2$. Summing over all channels and using that $\sum_{k\in\Z}\big(e_k^{(\delta_1)}(x)\big)^2$ does not depend on $x\in\O$ (pair $k$ with $-k$ and use $\eta_{-k}=\eta_k$ and $\sin^2+\cos^2=1$; explicitly it equals $\f1L\sum_{k\in\Z}\eta_k^2$), the total It\^o correction drift is
\begin{equation*}
    \f12\sum_{k\in\Z}w\big(e_k^{(\delta_1)}\big)^2=\gamma_1w,\qquad\text{where}\quad\gamma_1:=\f12\sum_{k\in\Z}\big(e_k^{(\delta_1)}(x)\big)^2=\f1{2L}\sum_{k\in\Z}\eta_k^2<\infty .
\end{equation*}
For $\W_2$ the same computation with $e_k^{(\delta_2)}=\eta_k^{(2)}e_k$ and $\beta_k^{(2)}$ in place of $e_k^{(\delta_1)}$ and $\beta_k$ gives the correction $\gamma_2v$ with $\gamma_2:=\f12\sum_{k\in\Z}\big(e_k^{(\delta_2)}(x)\big)^2=\f1{2L}\sum_{k\in\Z}\big(\eta_k^{(2)}\big)^2$. Thus $\gamma_1$ and $\gamma_2$ are exactly the scalar factors in front of $u$ and $v$ in the It\^o form below, and throughout we use
\begin{equation}\label{eq:gamma-identity}
    \sum_{k\in\Z}\big(e_k^{(\delta_i)}\big)^2\equiv2\gamma_i\quad\text{in }\O,\qquad\text{hence}\qquad\sum_{k\in\Z}\norm{w\,e_k^{(\delta_i)}}_{L^2_\O}^2=2\gamma_i\norm{w}_{L^2_\O}^2,\qquad i=1,2.
\end{equation}
Consequently,~\eqref{eq:main-system} is formally equivalent to the following system in It\^o form:

\begin{equation}\label{eq:ito-system}
    \begin{cases}
        \d u=\bigl(\Delta u + \gamma_1 u - \divv(u\nabla v)\bigr)\d t + u\d\W_1, & \text{in }(0,T)\times\O,\\[2pt]
        \d v = \bigl(\Delta v + \gamma_2 v - uv\bigr)\d t + v\d\W_2, & \text{in }(0,T)\times\O,\\[2pt]
        \partial_\nu u=\partial_\nu v=0, & \text{on }(0,T)\times\pO,\\[2pt]
        (u(0),v(0)) = (u_0,v_0), & \text{in }\O.
    \end{cases}
\end{equation}
From now on we work exclusively with~\eqref{eq:ito-system}. In particular, the operators $A_1:=\Delta+\gamma_1 I$ and $A_2:=\Delta+\gamma_2 I$, which appear in the mild formulation in Remark~\ref{rem:solution-concepts}, are precisely the generators obtained by absorbing the It\^o correction into the linear part of the drift. Finally, pairing $k$ with $-k$ shows that $\gamma_2':=\f12\sum_{k\in\Z}\big|\nabla e_k^{(\delta_2)}(x)\big|^2$ does not depend on $x\in\O$ and equals $\f1{2L}\sum_{k\in\Z}\big(\eta_k^{(2)}\big)^2\lambda_k$, which is finite by Assumption~\ref{ass:noise}; this constant enters the It\^o correction for $\norm{v}_{H^1_\O}^2$ (Lemma~\ref{lem:v-forcing}).

\begin{definition}[Solution]\label{def:solution}
    A pair $(u,v)$ of $\Filt$-progressively measurable processes over the given $\A$ is called a \emph{solution} (probabilistically strong and analytically weak, i.e.\ variational) of~\eqref{eq:ito-system} on $[0,T]$ if $\P$-a.s.\
    \begin{equation*}
        u\in C([0,T];L^2_\O)\cap L^2(0,T;H^1_\O),\qquad v\in C([0,T];H^1_\O)\cap L^2(0,T;H^2_\O),
    \end{equation*}
    with $\partial_\nu v=0$ on $\pO$ for a.e.\ $t\in(0,T)$, and for all $\varphi\in H^1_\O$, $\P$-a.s.\ for all $t\in[0,T]$,
    \begin{equation}\label{eq:solution-weak}
        \begin{aligned}
            \into u(t)\varphi&=\into u_0\varphi+\int_0^t\Big(-\into\nabla u\cdot\nabla\varphi+\gamma_1\into u\varphi+\into u\nabla v\cdot\nabla\varphi\Big)\d s\\
            &\quad+\int_0^t\into u\varphi\d\W_1(s),\\
            \into v(t)\varphi&=\into v_0\varphi+\int_0^t\Big(-\into\nabla v\cdot\nabla\varphi+\gamma_2\into v\varphi-\into uv\varphi\Big)\d s\\
            &\quad+\int_0^t\into v\varphi\d\W_2(s).
        \end{aligned}
    \end{equation}
    (All terms are well defined, since $\norm{u\nabla v}_{L^2_\O}\le\norm{u}_{L^2_\O}\norm{\nabla v}_{L^\infty_\O}$ and $\norm{\nabla v}_{L^\infty_\O}^2\le C_E^2\norm{v}_{H^1_\O}\norm{v}_{H^2_\O}$ by Remark~\ref{rem:agmon}.)

    A \emph{solution on $[0,\infty)$}, also called a \emph{global solution}, is defined in the same way with $[0,T]$ replaced by $[0,\infty)$ and $L^2(0,T;\cdot)$ by $L^2_{\mathrm{loc}}([0,\infty);\cdot)$, i.e.\ $\P$-a.s.\ $u\in C([0,\infty);L^2_\O)\cap L^2_{\mathrm{loc}}([0,\infty);H^1_\O)$ and $v\in C([0,\infty);H^1_\O)\cap L^2_{\mathrm{loc}}([0,\infty);H^2_\O)$ with $\partial_\nu v=0$ on $\pO$ for a.e.\ $t>0$, and~\eqref{eq:solution-weak} holds for all $\varphi\in H^1_\O$, $\P$-a.s.\ for all $t\ge0$.
\end{definition}

Here, in the notation of Section~\ref{subsec:ito-psi},
\begin{equation*}
    \int_0^t\into u\varphi\d\W_1(s):=\int_0^t\big(\varphi,B_1(u)\d\W_1(s)\big)_{L^2_\O}=\sum_{k\in\Z}\int_0^t\into u\varphi e_k^{(\delta_1)}\d x\d\beta_k(s),
\end{equation*}
and analogously for the $v$-equation with $B_2$, $e_k^{(\delta_2)}$ and $\beta_k^{(2)}$; the same notation is used below.

A solution in the sense of Definition~\ref{def:solution} is \emph{probabilistically strong}: it is defined on the given stochastic basis $\A$ and driven by the given Wiener processes $\W_1$ and $\W_2$ (in contrast to martingale solutions, see Remark~\ref{rem:solution-concepts}). Analytically, the equation for $u$ holds in the weak sense, i.e.\ tested with $\varphi\in H^1_\O$, which also encodes the no-flux boundary condition. Since $v\in L^2(0,T;H^2_\O)$ with $\partial_\nu v=0$ and $\norm{uv}_{L^2_\O}\le\norm{u}_{L^2_\O}\norm{v}_{L^\infty_\O}$, the drift of the $v$-equation lies in $L^2(0,T;L^2_\O)$ $\P$-a.s., and the weak formulation extends to all $\varphi\in L^2_\O$ (cf.\ the proof of Corollary~\ref{cor:step4-f}). Hence the equation for $v$ holds as an identity in $L^2_\O$,
\begin{equation*}
    v(t)=v_0+\int_0^t\big(\Delta v+\gamma_2v-uv\big)\d s+\int_0^tv\d\W_2(s),\qquad t\in[0,T],\ \P\text{-a.s.},
\end{equation*}
i.e.\ $v$ is a strong solution in the analytic sense and $\partial_\nu v=0$ holds in the sense of traces for a.e.\ $t$.

We say that \emph{pathwise uniqueness} holds for~\eqref{eq:ito-system} if any two solutions in the sense of Definition~\ref{def:solution} over the same $\A$, with the same Wiener processes $\W_1,\W_2$ and the same initial values, are indistinguishable, on $[0,T]$ for solutions on $[0,T]$ and on $[0,\infty)$ for solutions on $[0,\infty)$.

\subsection{Main Result}

\begin{assumption}[Initial data]\label{ass:setting}
Let $u_0\in {L^2(\O)}$ and $v_0\in H^1(\O)$ be two random variables over $\A$ such that
\begin{itemize}
    \item[(a)] $u_0\ge0$ and $v_0\ge0$;
    \item[(b)] $(u_0,v_0)$ is $\F_0$-measurable;
    \item[(c)] $\E\big[\norm{u_0}_{L^2_\O}^2\big]<\infty$ and $\E\big[\norm{v_0}_{H^1_\O}^2\big]<\infty$;
    \item[(d)] $\sqrt{v_0}\in H^1(\O)$ $\P$-a.s.\ and $\E\big[\into|\nabla\sqrt{v_0}|^2\d x\big]<\infty$ (used in Proposition~\ref{prop:step4-lyapunov} below).
\end{itemize}
\end{assumption}

Our main result reads as follows.

\begin{theorem}[Main result]\label{thm:main}
Let Assumption \ref{ass:noise} be satisfied. Then for all initial conditions $(u_0,v_0)$ satisfying Assumption \ref{ass:setting} there exists a probabilistically strong solution pair $(u,v)$ of~\eqref{eq:ito-system} on $[0,\infty)$ over the given $\A$ in the sense of Definition~\ref{def:solution}, and it is pathwise unique in this class. For every $T>0$, its restriction to $[0,T]$ is the pathwise unique solution on $[0,T]$. It satisfies $u\ge0$ and $0\le v\le\bar v$ on $[0,\infty)$, where $\bar v$ is the unique solution on $[0,\infty)$ of the linear equation $\d\bar v=(\Delta\bar v+\gamma_2\bar v)\d t+\bar v\d\W_2$ with $\partial_\nu\bar v=0$ and $\bar v(0)=v_0$. In particular, for every $T>0$, $(u,v)$ is a strong solution and $(\A,(\W_1,\W_2),(u,v))$ is a martingale solution of~\eqref{eq:main-system} on $[0,T]$ in the sense of the analogues of~\cite[Definitions~2.1 and~2.2]{HausenblasMukherjeeTran2022}, see Remark~\ref{rem:solution-concepts}. Moreover, for every $T>0$:
\begin{itemize}
    \item[(i)] there exists a constant $C=C(T,|\O|,\gamma_1,\gamma_2,\gamma_2',\E\norm{v_0}_{L^2_\O}^2,\E[\mathcal L(u_0,v_0)])>0$ such that
    \begin{multline*}
        \E\!\left[\sup_{s\in[0,T]}\norm{u(s)}_{\llogl_\O}\right] + \E\!\left[\sup_{s\in[0,T]}\into|\nabla\sqrt{v(s)}|^2\d x\right]\\
        + \E\!\left[\int_0^T\!\!\into\Big(\frac{|\nabla u|^2}{u}+\frac{|\Delta v|^2}{v}+u\frac{|\nabla v|^2}{v}\Big)\d x\d s\right] \le C,
    \end{multline*}
    \item[(ii)] if in addition $\E\big[(\mathcal L(u_0,v_0)+|\O|/e)^{rp}\big]<\infty$, $\E\norm{v_0}_{L^2_\O}^{rp}<\infty$ and $\E\big[\norm{v_0}_{H^1_\O}^q\big]<\infty$ for some $p\in(1,\infty)$, $r\in[1,\infty)$ and $q:=\max\{2,\f{rp}{p-1}\}$, then there exists a constant $C'=C'\big(p,r,T,|\O|,\gamma_1,\gamma_2,\gamma_2',\E[(\mathcal L(u_0,v_0)+|\O|/e)^{rp}],\E\norm{v_0}_{L^2_\O}^{rp},\E\norm{v_0}_{H^1_\O}^q\big)$ such that
    \begin{equation*}
        \E\!\left[\left(\sup_{s\in[0,T]}\norm{\nabla v(s)}_{L_\O^2}^2+\int_0^T\norm{\nabla v(s)}_{H_\O^1}^2\d s\right)^r\right] \le {C'}.
    \end{equation*}
\end{itemize}
Here $\mathcal L(u,v)=\into u\log u+2\into|\nabla\sqrt v|^2$ is the Lyapunov functional from~\eqref{eq:step4-functional-f}, and the integrands in (i) are set to $0$ where $u=0$ resp.\ $v=0$.
\end{theorem}

\begin{corollary}[Continuous dependence in probability]\label{cor:continuous-dependence}
    Suppose Assumption~\ref{ass:noise} holds, and let $(u_0^k,v_0^k)$, $k\in\N$, and $(u_0,v_0)$ satisfy Assumption~\ref{ass:setting} on the same stochastic basis. Assume
    \begin{equation}\label{eq:cd-initial-convergence}
        d_k:=\E\Big[\norm{u_0^k-u_0}_{L^2_\O}^2+\norm{v_0^k-v_0}_{H^1_\O}^2\Big]\longrightarrow0
    \end{equation}
    and, writing $(u_0^0,v_0^0):=(u_0,v_0)$,
    \begin{equation}\label{eq:cd-uniform-data}
        M_0:=\sup_{k\ge0}\E\Big[\norm{u_0^k}_{L^2_\O}^2+\norm{v_0^k}_{H^1_\O}^2+\into|\nabla\sqrt{v_0^k}|^2\d x\Big]<\infty .
    \end{equation}
    Let $(u^k,v^k)$ and $(u,v)$ be the global solutions of Theorem~\ref{thm:main}, all driven by the same Wiener processes $\W_1,\W_2$. Then, for every $T>0$ and $\eps>0$,
    \begin{equation}\label{eq:cd-conclusion}
        \P\Big(\norm{(u^k-u,v^k-v)}_{\mathcal Y_T}^2>\eps\Big)\longrightarrow0,
    \end{equation}
    where, as in~\eqref{eq:Y-norm}, the squared norm is
    \begin{equation*}
        \begin{aligned}
        \norm{(u^k-u,v^k-v)}_{\mathcal Y_T}^2
        &:=\sup_{t\le T}\norm{u^k(t)-u(t)}_{L^2_\O}^2
          +\sup_{t\le T}\norm{v^k(t)-v(t)}_{H^1_\O}^2\\
        &\quad+\int_0^T\Big(\norm{\nabla(u^k-u)}_{L^2_\O}^2
                    +\norm{v^k-v}_{H^2_\O}^2\Big)\d t .
        \end{aligned}
    \end{equation*}
    The uniform second-moment bounds in~\eqref{eq:cd-uniform-data} already follow from~\eqref{eq:cd-initial-convergence}, so the uniform bound on the expected Fisher information is the only additional uniformity requirement. No higher moments as in Theorem~\ref{thm:main}(ii) are required.
\end{corollary}

\begin{remark}[Uniqueness in law and well-posedness]\label{rem:wellposedness}
    If, in addition, $\W_1$ and $\W_2$ are independent, then for every initial distribution satisfying Assumption~\ref{ass:setting}, solutions in the class of Definition~\ref{def:solution} are unique in law, even when constructed on different stochastic bases. We use the Yamada--Watanabe theorem for stochastic equations in the fixed-input-law form of~\cite[Theorem~3.14]{Kurtz2007}; see also~\cite{RoecknerSchmulandZhang2008} for the variational SPDE framework.

    Indeed, fix $T>0$ and take the solution space
    \[
        E_T:=\big(C([0,T];L^2_\O)\cap L^2(0,T;H^1_\O)\big)\times\big\{v\in C([0,T];H^1_\O)\cap L^2(0,T;H^2_\O):\partial_\nu v=0\text{ a.e.}\big\}
    \]
    with the norm $\norm{\cdot}_{\mathcal Y_T}$ from~\eqref{eq:Y-norm}. This space is a separable Banach space, hence Polish. The input consists of $(u_0,v_0)$ and the two countable families of real Brownian paths from Assumption~\ref{ass:noise}. Its law is the product of the initial law and the Brownian law, since the initial data are $\F_0$-measurable. The coefficients are Borel measurable on the indicated Sobolev spaces, and the weak identities~\eqref{eq:solution-weak} can be imposed at rational times and on a countable dense set of test functions in $H^1_\O$. Their stochastic integrals are limits in probability of finite noise sums and left-point time sums, after localization; continuity of the scalar noise integrands and~\eqref{eq:noise-sup} justify these approximations. Thus these identities define measurable constraints on joint input--solution laws, preserved by mixtures, as in~\cite[Example~3.9]{Kurtz2007}. Adaptedness and independence of future Brownian increments from $\F_t$ give the compatibility condition of that theorem. For jointly compatible solutions the Brownian processes remain Brownian in the common filtration, so Proposition~\ref{prop:step5-uniqueness} supplies the required pathwise uniqueness. Theorem~\ref{thm:main} gives existence for the prescribed initial law. The cited theorem therefore gives joint uniqueness in law of the solution and input, in particular uniqueness of the solution law on $E_T$. Applying this for integer $T$ gives uniqueness in law on the global path space with the topology of convergence on every finite interval.

    Consequently, the system is well-posed: it has global probabilistically strong solutions, pathwise uniqueness, uniqueness in law, and continuous dependence in probability in the sense of Corollary~\ref{cor:continuous-dependence}.
\end{remark}

\begin{remark}[Solution concepts]\label{rem:solution-concepts}
    \begin{enumerate}[label=(\roman*)]
        \item In~\cite{HausenblasMukherjeeTran2022}, compactness methods (tightness and the Skorokhod representation theorem, see~\cite{BrzezniakGatarek1999}) are used to show the existence of solutions of the production model; the solutions obtained in this way are, in general, defined on a different probability space. One obtains a \emph{martingale solution}~\cite[Definition~2.2]{HausenblasMukherjeeTran2022}, i.e.\ a tuple $(\A',(\W_1',\W_2'),(u,v))$ consisting of some filtered probability space $\A'$ satisfying the usual conditions, cylindrical Wiener processes $\W_1',\W_2'$ over $\A'$ and a solution $(u,v)$ over $\A'$; such solutions are also called probabilistically weak. In contrast, the fixed-point argument of Step~I works on the given probability space, and we obtain probabilistically strong solutions in the sense of Definition~\ref{def:solution}.
        \item In~\cite[Definition~2.1]{HausenblasMukherjeeTran2022}, solutions are formulated in mild form, with the Neumann heat semigroup and Stratonovich integrals, and are called \emph{strong solutions}. The solution of Theorem~\ref{thm:main} satisfies the mild form of~\eqref{eq:ito-system},
        \begin{align*}
            u(t)&=e^{tA_1}u_0-\int_0^te^{(t-s)A_1}\divv\big(u\nabla v\big)\d s+\int_0^te^{(t-s)A_1}u\d\W_1(s),\\
            v(t)&=e^{tA_2}v_0-\int_0^te^{(t-s)A_2}\big(uv\big)\d s+\int_0^te^{(t-s)A_2}v\d\W_2(s),
        \end{align*}
        where the first identity holds in $(H^1_\O)^*$ (Lemmas~\ref{lem:u-forcing}(ii) and~\ref{lem:v-forcing}(ii) and the proof of Theorem~\ref{thm:main}). After the Stratonovich--It\^o conversion of Section~\ref{subsec:to-ito}, this is the mild formulation of~\cite[Definition~2.1]{HausenblasMukherjeeTran2022}: there, the Stratonovich convolution equals the It\^o convolution plus $\int_0^te^{(t-s)\Delta}\gamma_iw\d s$ for $w\in\{u,v\}$, and both mild formulations (with $e^{t\Delta}$ and the additional drift $\gamma_iw$, and with $e^{tA_i}$) are equivalent to the weak formulation of Definition~\ref{def:solution}, by the coefficient-wise argument of Step~3 of the proof of Lemma~\ref{lem:u-forcing}.
    \end{enumerate}
\end{remark}

\begin{remark}[Assumptions on the initial data]\label{rem:assumptions}
    \begin{enumerate}[label=(\roman*)]
        \item Compared to~\cite{HausenblasMukherjeeTran2022}, the Fisher information of $v_0$ has to be integrable (Assumption~\ref{ass:setting}(d)). This reflects the replacement of the $v$-dependent terms of their functional (a multiple of the cross term $-\into uv$ and multiples of $\norm{\nabla v}_{L^2_\O}^2$ and $\norm{v}_{L^2_\O}^2$) by the Fisher information term in $\mathcal L$. As in~\cite{HausenblasMukherjeeTran2022}, finite second moments of $u_0$ in $L^2(\O)$ suffice. For the production model, pathwise uniqueness and the existence of strong solutions are studied in~\cite{MukherjeeHausenblasTran2026} under higher moments and additional regularity of the initial data, namely $\E\norm{u_0}_{L^1_\O}^{12}<\infty$ and $\E\norm{v_0}_{B^{5/6}_{2,12}}^{12}<\infty$~\cite[Proposition~2.1]{MukherjeeHausenblasTran2026}. Our argument requires only the second moments in Assumption~\ref{ass:setting}(c) and the integrability of the Fisher information of $v_0$ (Assumption~\ref{ass:setting}(d)).
        \item On every finite time interval $[0,T]$, the comparison with the solution $\bar v$ of the linear equation without consumption yields the random bound
        \[
            \sup_{t\in[0,T]}\norm{v(t)}_{L^\infty_\O}\le\sup_{t\in[0,T]}\norm{\bar v(t)}_{L^\infty_\O}<\infty\qquad\P\text{-a.s.}
        \]
        The proof of the moment bounds for $\nabla v$ in Theorem~\ref{thm:main}(ii) uses higher moments of the initial data to control this random bound and the Lyapunov functional by H\"older's inequality. Whether these bounds also hold under the assumptions of Theorem~\ref{thm:main}(i) alone remains open.
    \end{enumerate}
\end{remark}

The proof of this main result is presented in the following sections.

\section{Proof of Theorem~\ref{thm:main}}
\label{sec:main-proof}

Throughout Steps~I--V, $T>0$ is fixed, and all processes are considered on $[0,T]$ with respect to the restricted filtration $(\F_t)_{t\in[0,T]}$. Propositions~\ref{prop:step5-existence} and~\ref{prop:step5-uniqueness} thus yield existence and pathwise uniqueness on $[0,T]$ for every $T>0$. The passage to $[0,\infty)$ is carried out at the end of the proof of Theorem~\ref{thm:main}.

\subsection{Step I: The Truncated System}
\label{subsec:step-1}

Fix an even function $\psi\in C^\infty(\R)$, nonincreasing on $[0,\infty)$, with $\mathds 1_{[-1,1]}\le\psi\le\mathds 1_{(-2,2)}$, and set $\psi_n:=\psi(\cdot/n)$ for $n\in\N$. Then $\psi_n=1$ on $[-n,n]$ and $\psi_n=0$ outside $(-2n,2n)$. In particular, $\psi_n$ takes values in $[0,1]$, $\psi_n$ is Lipschitz continuous with $\norm{\psi_n'}_{L^\infty}=\f1n\norm{\psi'}_{L^\infty}$, and $\psi_n\to1$ pointwise as $n\to\infty$.

Since the nonlinear terms in~\eqref{eq:ito-system} are hard to deal with, we truncate them by a single cutoff acting on the whole solution pair. Cutoffs depending on a pathwise norm of the solution on $[0,t]$ go back to~\cite[Section~3]{deBouardDebussche1999} for the stochastic nonlinear Schr\"odinger equation. In~\cite{HausenblasMukherjeeTran2022}, only the chemotactic term of the $u$-equation is truncated, by a product of three cutoffs acting on $\sup_{s\le t}\norm{u(s)}_{L^1_\O}$, $\sup_{s\le t}\norm{\nabla v(s)}_{L^2_\O}$ and $\int_0^t\norm{\nabla v}_{H^1_\O}^2\d s$. For $t\in[0,T]$ and a pair $\Psi=(u,v)$ of functions with $u\in C([0,t];L^2_\O)\cap L^2(0,t;H^1_\O)$ and $v\in C([0,t];H^1_\O)\cap L^2(0,t;H^2_\O)$ we set
\begin{equation}\label{eq:Y-norm}
    \norm{\Psi}_{\mathcal Y_t}^2:=\sup_{s\in[0,t]}\norm{u(s)}_{L^2_\O}^2+\int_0^t\norm{\nabla u(s)}_{L^2_\O}^2\d s+\sup_{s\in[0,t]}\norm{v(s)}_{H^1_\O}^2+\int_0^t\norm{v(s)}_{H^2_\O}^2\d s ,
\end{equation}
where $\norm{w}_{H^2_\O}^2:=\norm{w}_{H^1_\O}^2+\norm{\Delta w}_{L^2_\O}^2$, as in the proof of Lemma~\ref{lem:v-forcing} below. For fixed $\Psi$, $t\mapsto\norm{\Psi}_{\mathcal Y_t}$ is continuous and nondecreasing, and for fixed $t$, $\Psi\mapsto\norm{\Psi}_{\mathcal Y_t}$ is a seminorm (the square root of a sum of squares of seminorms), so that
\begin{equation}\label{eq:Y-seminorm}
    \big|\norm{\Psi}_{\mathcal Y_t}-\norm{\tilde\Psi}_{\mathcal Y_t}\big|\le\norm{\Psi-\tilde\Psi}_{\mathcal Y_t}.
\end{equation}
For a random time $\sigma$ we write $\norm{\Psi}_{\mathcal Y_\sigma}:=\norm{\Psi}_{\mathcal Y_t}\big|_{t=\sigma}$. For $t\in(0,T]$, let $\mathcal Z_t$ be the space of all $\Filt$-adapted processes $\Psi=(u,v)$ on $[0,t]$ such that $\P$-a.s.\
\begin{equation*}
    u\in C([0,t];L^2_\O)\cap L^2(0,t;H^1_\O),\qquad v\in C([0,t];H^1_\O)\cap L^2(0,t;H^2_\O),
\end{equation*}
with $\partial_\nu v=0$ on $\pO$ for a.e.\ $s\in(0,t)$, and $\norm{\Psi}_{\mathcal Z_t}:=\big(\E\norm{\Psi}_{\mathcal Y_t}^2\big)^{1/2}<\infty$, where indistinguishable processes are identified. Since $\norm{\cdot}_{\mathcal Y_t}$ is equivalent to the natural norm of $E_t:=\big(C([0,t];L^2_\O)\cap L^2(0,t;H^1_\O)\big)\times\big\{v\in C([0,t];H^1_\O)\cap L^2(0,t;H^2_\O):\partial_\nu v=0\text{ a.e.}\big\}$, the space $\mathcal Z_t$ is a closed subspace of $L^2(\Om;E_t)$ (each $\Psi\in\mathcal Z_t$ is a random variable with values in the separable Banach space $E_t$, and adaptedness is preserved under limits in $L^2(\Om;E_t)$, by passing to an a.s.\ convergent subsequence and using that $\Filt$ is complete) and hence a Banach space. Processes in $\mathcal Z_t$ have continuous paths and are therefore progressively measurable.

For $n\in\N$ and $\Psi\in\mathcal Z_T$ we define the cutoff
\begin{equation*}
    \theta_n^\Psi(t):=\psi_n\big(\norm{\Psi}_{\mathcal Y_t}\big)=\psi\Big(\f1n\norm{\Psi}_{\mathcal Y_t}\Big),\qquad t\in[0,T].
\end{equation*}
$\theta_n^\Psi$ is continuous, adapted and $[0,1]$-valued, $\theta_n^\Psi(t)=1$ as long as $\norm{\Psi}_{\mathcal Y_t}\le n$, and $\theta_n^\Psi(t)=0$ as soon as $\norm{\Psi}_{\mathcal Y_t}\ge2n$.

\begin{definition}[Truncated system]\label{def:truncated-system}
    For fixed $n\in\N$, the truncated system reads
    \begin{equation}\label{eq:truncated-system}
        \begin{cases}
            \d u_n = \bigl(\Delta u_n + \gamma_1 u_n - \theta_n\divv(u_n^+\nabla v_n)\bigr)\d t + u_n\d\W_1, \\
            \d v_n = \bigl(\Delta v_n + \gamma_2 v_n - \theta_n u_n^+v_n\bigr)\d t + v_n\d\W_2,
        \end{cases}\qquad\theta_n:=\theta_n^{(u_n,v_n)},
    \end{equation}
    with $\partial_\nu u_n=\partial_\nu v_n=0$ on $\pO$ and $(u_n(0),v_n(0))=(u_0,v_0)$, where $(u_0,v_0)$ fulfill Assumption~\ref{ass:setting}. A probabilistically strong solution of~\eqref{eq:truncated-system} is a process $\Psi_n=(u_n,v_n)\in\mathcal Z_T$ over the given $\A$ such that for all $\varphi\in H^1_\O$, $\P$-a.s.\ for all $t\in[0,T]$,
    \begin{equation}\label{eq:truncated-weak}
        \begin{aligned}
            \into u_n(t)\varphi&=\into u_0\varphi+\int_0^t\Big(-\into\nabla u_n\cdot\nabla\varphi+\gamma_1\into u_n\varphi+\theta_n\into u_n^+\nabla v_n\cdot\nabla\varphi\Big)\d s\\
            &\quad+\int_0^t\into u_n\varphi\d\W_1(s),\\
            \into v_n(t)\varphi&=\into v_0\varphi+\int_0^t\Big(-\into\nabla v_n\cdot\nabla\varphi+\gamma_2\into v_n\varphi-\theta_n\into u_n^+v_n\varphi\Big)\d s\\
            &\quad+\int_0^t\into v_n\varphi\d\W_2(s).
        \end{aligned}
    \end{equation}
    As in Definition~\ref{def:solution}, the equation for $u_n$ holds in the weak sense and, since $v_n\in L^2(0,T;H^2_\O)$ with $\partial_\nu v_n=0$, the one for $v_n$ as an identity in $L^2_\O$.
\end{definition}

The cutoff acts on both equations and on the norm $\norm{\cdot}_{\mathcal Y_t}$ of the whole pair (not on its square), so that all truncated coefficients are bounded \emph{deterministically} in terms of $n$ (Lemma~\ref{lem:lipschitz-truncated}). This allows us to construct solutions by Banach's fixed-point theorem on the given probability space, without any compactness argument. The positive part $u_n^+$ makes the non-negativity of $u_n$ immediate (Step~II) and once $u_n\ge0$ is known, $u_n^+=u_n$. As long as $\norm{(u_n,v_n)}_{\mathcal Y_t}\le n$, the truncated system coincides with~\eqref{eq:ito-system} (Step~III).

The strategy is as follows. For a given $\tilde\Psi=(\tilde u,\tilde v)\in\mathcal Z_T$ we freeze the nonlinearities and set
\begin{equation*}
    \Gamma_n(\tilde\Psi):=(u_n,v_n),\quad\text{where}\quad
    \left\{\begin{aligned}
        \d u_n&=\bigl(\Delta u_n+\gamma_1u_n-\divv G_n(\tilde\Psi)\bigr)\d t+u_n\d\W_1,&u_n(0)&{}=u_0,\\
        \d v_n&=\bigl(\Delta v_n+\gamma_2v_n-g_n(\tilde\Psi)\bigr)\d t+v_n\d\W_2,&v_n(0)&{}=v_0,
    \end{aligned}\right.
\end{equation*}
with $G_n(\tilde\Psi):=\theta_n^{\tilde\Psi}\tilde u^+\nabla\tilde v$ and $g_n(\tilde\Psi):=\theta_n^{\tilde\Psi}\tilde u^+\tilde v$. The \emph{linear} equations are treated in Lemmas~\ref{lem:u-forcing} and~\ref{lem:v-forcing}. By Banach's fixed-point theorem, $\Gamma_n\colon\mathcal Z_T\to\mathcal Z_T$ has a unique fixed point, and it is the solution of~\eqref{eq:truncated-system} (Proposition~\ref{prop:truncated-solution}).

From now on, $v\d\W_2=\sum_{k\in\Z}v\,e_k^{(\delta_2)}\d\beta_k^{(2)}$, and $\gamma_2'$ is the constant from Section~\ref{subsec:to-ito}. Pairing $k$ with $-k$ and using $\eta_{-k}^{(2)}=\eta_k^{(2)}$, the trigonometric basis satisfies, besides the identity of Section~\ref{subsec:to-ito},
\begin{equation}\label{eq:noise-identities}
    \sum_{k\in\Z}\big(e_k^{(\delta_2)}\big)^2\equiv2\gamma_2,\qquad
    \sum_{k\in\Z}e_k^{(\delta_2)}\nabla e_k^{(\delta_2)}\equiv0,\qquad
    \sum_{k\in\Z}\big|\nabla e_k^{(\delta_2)}\big|^2\equiv2\gamma_2'\qquad\text{in }\O .
\end{equation}

Moreover, with $\eta_k^{(1)}:=\eta_k$, we have $\norm{e_k^{(\delta_i)}}_{L^\infty_\O}^2\le\f2L\big(\eta_k^{(i)}\big)^2$ and $\norm{\nabla e_k^{(\delta_2)}}_{L^\infty_\O}^2\le\f2L\big(\eta_k^{(2)}\big)^2\lambda_k$, hence
\begin{equation}\label{eq:noise-sup}
    \sum_{k\in\Z}\norm{e_k^{(\delta_i)}}_{L^\infty_\O}^2\le4\gamma_i,\quad i=1,2,\qquad\qquad\sum_{k\in\Z}\norm{\nabla e_k^{(\delta_2)}}_{L^\infty_\O}^2\le4\gamma_2' .
\end{equation}

\begin{lemma}\label{lem:u-forcing}
    Let $G\colon\Om\times[0,T]\to L^2_\O$ be progressively measurable with $\E\int_0^T\norm{G}_{L^2_\O}^2\d t<\infty$, and let $u_0$ be an $\F_0$-measurable $L^2_\O$-valued random variable with $\E\norm{u_0}_{L^2_\O}^2<\infty$. Then there exists an (up to indistinguishability) unique weak solution $u$ of the linear equation
    \begin{equation}\label{eq:u-G-stoch}
        \begin{aligned}
            \d u &= \bigl(\Delta u + \gamma_1 u - \divv G\bigr)\d t + u\d\W_1\ \text{ in }[0,T]\times\O, \\
            \partial_\nu u &= 0\ \text{ on }[0,T]\times\pO,\quad u(0,\cdot)=u_0\ \text{ on }\O.
        \end{aligned}
    \end{equation}
    Furthermore $u$ is an $(\F_t)$-progressively measurable process and the following statements hold:
    \begin{itemize}
        \item[(i)] $\P$-a.s.\ $u\in C([0,T];L^2_\O)\cap L^2(0,T;H^1_\O)$, $\E\big[\sup_{t\in[0,T]}\norm{u(t)}_{L^2_\O}^2+\int_0^T\norm{u}_{H^1_\O}^2\d t\big]<\infty$ as well as for all $\varphi\in H^1_\O$, $\P$-a.s.\ for all $t\in[0,T]$,
        \begin{equation}\label{eq:u-G-weak}
            \into u(t)\varphi=\into u_0\varphi+\int_0^t\Big(-\into\nabla u\cdot\nabla\varphi+\gamma_1\into u\varphi+\into G\cdot\nabla\varphi\Big)\d s+\int_0^t\into u\varphi\d\W_1(s).
        \end{equation}
        Uniqueness up to indistinguishability holds even among all progressively measurable $u\in C([0,T];L^2_\O)\cap L^2(0,T;H^1_\O)$ satisfying~\eqref{eq:u-G-weak}, i.e.\ without any moment condition.
        \item[(ii)] $u$ is a mild solution, i.e.\ $\P$-a.s.\ for all $t\in[0,T]$, as an identity in $(H^1_\O)^*$,
        \begin{equation}\label{eq:u-G-mild}
            u(t) = e^{t(\Delta+\gamma_1 I)}u_0 - \int_0^t e^{(t-s)(\Delta+\gamma_1 I)}\divv G(s)\d s+\int_0^t e^{(t-s)(\Delta+\gamma_1 I)}u(s)\d{\W_1}(s).
        \end{equation}
        \item[(iii)] For every stopping time $\sigma\le T$ and every $p\in[2,\infty)$ there is a constant $C=C(p,\gamma_1,T)$, independent of $\sigma$, $G$ and $u_0$, such that
        \begin{align*}
            &\E\Big[\sup_{t\in[0,\sigma]}\norm{u(t)}_{L^2_\O}^p+\Big(\int_0^\sigma\norm{\nabla u}_{L^2_\O}^2\d t\Big)^{p/2}\Big]\\
            &\qquad\le C\Big(\E\norm{u_0}_{L^2_\O}^p+\E\Big(\int_0^\sigma\norm{G}_{L^2_\O}^2\d t\Big)^{p/2}\Big).
        \end{align*}
    \end{itemize}
\end{lemma}
\begin{proof}
    Let $V:=H^1_\O\hookrightarrow H:=L^2_\O\hookrightarrow V^*$, where $\langle\Delta w,\varphi\rangle_{V^*,V}:=-\into\nabla w\cdot\nabla\varphi$, and define $\divv G\in V^*$ by $\langle\divv G,\varphi\rangle_{V^*,V}:=-\into G\cdot\nabla\varphi$ (this encodes the no-flux boundary condition). Then~\eqref{eq:u-G-stoch} reads
    \begin{equation*}
        \d u=A(t,u)\d t+B(u)\d\W_1(t),\qquad A(t,w):=\Delta w+\gamma_1w+F(t),\quad F(t):=-\divv G(t),
    \end{equation*}
    with $B:=B_1$ from Section~\ref{subsec:to-ito}, i.e.\ $B(w)h=w\,\iota_1h$ for $h\in\H_1$. This equation is affine in $u$, and the forcing $F$ does not depend on $u$.

    \underline{1. The forcing:} We have $\norm{F(t)}_{V^*}\le\norm{G(t)}_{L^2_\O}$, hence $\E\int_0^T\norm{F}_{V^*}^2\d t\le\E\int_0^T\norm{G}_{L^2_\O}^2\d t<\infty$, and $F$ is progressively measurable since $G$ is.

\underline{2. Existence and uniqueness:} By~\eqref{eq:gamma-identity}, $\norm{B(w)}_{L_2(\H,L^2_\O)}^2=\sum_{k\in\Z}\norm{we_k^{(\delta_1)}}_{L^2_\O}^2=2\gamma_1\norm{w}_{L^2_\O}^2$. For $w,\tilde w\in V$, using $2\langle F,w\rangle_{V^*,V}\le\norm{F}_{V^*}^2+\norm{w}_{H^1_\O}^2$,
    \begin{align*}
        &2\langle A(t,w)-A(t,\tilde w),w-\tilde w\rangle_{V^*,V}+\norm{B(w)-B(\tilde w)}_{L_2(\H,L^2_\O)}^2\le4\gamma_1\norm{w-\tilde w}_{L^2_\O}^2,\\
        &2\langle A(t,w),w\rangle_{V^*,V}+\norm{B(w)}_{L_2(\H,L^2_\O)}^2\le-\norm{w}_{H^1_\O}^2+(2+4\gamma_1)\norm{w}_{L^2_\O}^2+\norm{F(t)}_{V^*}^2,\\
        &\norm{A(t,w)}_{V^*}\le(1+\gamma_1)\norm{w}_{H^1_\O}+\norm{F(t)}_{V^*}.
    \end{align*}
    $A$ is affine and hence hemicontinuous, $A$ and $B$ are progressively measurable, $\norm{F}_{V^*}^2\in L^1(\Om\times[0,T])$ by Step~1, and $\E\norm{u_0}_{L^2_\O}^2<\infty$ by assumption. Hence hemicontinuity, weak monotonicity, coercivity and boundedness (with $\alpha=2$) hold, and the variational existence and uniqueness theorem~\cite[Thm.~4.2.4]{PrevotRoeckner2007} yields a unique solution $u$ with the stated regularity, while testing the equation in $V^*$ with $\varphi\in V$ gives~\eqref{eq:u-G-weak}. Uniqueness among all progressively measurable $u\in C([0,T];L^2_\O)\cap L^2(0,T;H^1_\O)$ satisfying~\eqref{eq:u-G-weak} follows from the following statement with $\sigma=T$ and $G=0$, since the difference of two such solutions satisfies~\eqref{eq:u-G-weak} with $G=0$ and $u_0=0$.

    \emph{Uniqueness on stochastic intervals:} Let $\sigma\le T$ be a stopping time, let $G\colon\Om\times[0,T]\to L^2_\O$ be progressively measurable with $\int_0^T\norm{G}_{L^2_\O}^2\d t<\infty$ $\P$-a.s.\ and $G=0$ on $[0,\sigma]$, and let $z$ be progressively measurable with $z\in C([0,T];L^2_\O)\cap L^2(0,T;H^1_\O)$ $\P$-a.s., satisfying~\eqref{eq:u-G-weak} with $z$ in place of $u$ and with zero initial value. Then $z=0$ on $[0,\sigma]$. Indeed, the drift of $z$ lies in $L^2(0,T;V^*)$ $\P$-a.s., so It\^o's formula for $\norm{z}_{L^2_\O}^2$ (Proposition~\ref{cor:ito-psi-lip} for $\psi(\zeta)=\zeta^2$) gives, since $G=0$ on $[0,\sigma]$, for $t\in[0,T]$
    \begin{equation*}
        \norm{z(t\wedge\sigma)}_{L^2_\O}^2=\int_0^{t\wedge\sigma}\Big(-2\norm{\nabla z}_{L^2_\O}^2+4\gamma_1\norm{z}_{L^2_\O}^2\Big)\d s+M_{t\wedge\sigma}
    \end{equation*}
    with the continuous local martingale $M_t:=2\sum_{k\in\Z}\int_0^t\into z^2e_k^{(\delta_1)}\d x\d\beta_k$, $M_0=0$. For $m\in\N$ let $\rho_m:=\inf\{t\in[0,T]:\norm{z(t)}_{L^2_\O}\ge m\}\wedge T$. Then $\norm{z(s\wedge\sigma\wedge\rho_m)}_{L^2_\O}\le m$ for all $s\in[0,T]$, and by~\eqref{eq:noise-sup}
    \begin{equation*}
        \langle M\rangle_{T\wedge\sigma\wedge\rho_m}\le4\sum_{k\in\Z}\norm{e_k^{(\delta_1)}}_{L^\infty_\O}^2\int_0^{T\wedge\sigma\wedge\rho_m}\norm{z}_{L^2_\O}^4\d s\le16\gamma_1Tm^4,
    \end{equation*}
    so the stopped process $M_{\cdot\wedge\sigma\wedge\rho_m}$ is a square-integrable martingale with expectation $0$. Since $z(s)=z(s\wedge\sigma\wedge\rho_m)$ for $s\le t\wedge\sigma\wedge\rho_m$, taking expectations gives
    \begin{equation*}
        \E\norm{z(t\wedge\sigma\wedge\rho_m)}_{L^2_\O}^2\le4\gamma_1\int_0^t\E\norm{z(s\wedge\sigma\wedge\rho_m)}_{L^2_\O}^2\d s,\qquad t\in[0,T],
    \end{equation*}
    where the integrand is bounded by $m^2$. Gronwall's lemma and the continuity of $z$ in $L^2_\O$ yield $z=0$ on $[0,\sigma\wedge\rho_m]$. Finally, since $z$ has continuous paths, $\P$-a.s.\ $\rho_m=T$ for all $m>\sup_{t\in[0,T]}\norm{z(t)}_{L^2_\O}$, hence $z=0$ on $[0,\sigma]$.

    \underline{3. Mild form:} The Neumann semigroup $S(t):=e^{t(\Delta+\gamma_1I)}$ maps $H^1_\O$ into itself and extends to $V^*$ by $\langle S(t)g,\varphi\rangle_{V^*,V}:=\langle g,S(t)\varphi\rangle_{V^*,V}$, so the deterministic convolution in~\eqref{eq:u-G-mild} is a $V^*$-valued Bochner integral. Let $(\varphi_j,\mu_j)_{j\in\N_0}$ be the $L^2_\O$-orthonormal Neumann eigenpairs of $-\Delta$. Testing~\eqref{eq:u-G-weak} with $\varphi_j$ shows that $c_j(t):=\into u(t)\varphi_j$ satisfies
    \begin{equation*}
        \d c_j=\Big((\gamma_1-\mu_j)c_j+\langle F,\varphi_j\rangle_{V^*,V}\Big)\d t+\sum_{k\in\Z}\into ue_k^{(\delta_1)}\varphi_j\,\d x\,\d\beta_k,
    \end{equation*}
    and It\^o's product rule for $e^{-(\gamma_1-\mu_j)t}c_j(t)$ gives
    \begin{multline*}
        c_j(t)=e^{(\gamma_1-\mu_j)t}c_j(0)+\int_0^te^{(\gamma_1-\mu_j)(t-s)}\langle F(s),\varphi_j\rangle_{V^*,V}\d s\\
        +\sum_{k\in\Z}\int_0^te^{(\gamma_1-\mu_j)(t-s)}\into ue_k^{(\delta_1)}\varphi_j\d x\d\beta_k(s).
    \end{multline*}
    Since $S(t-s)\varphi_j=e^{(\gamma_1-\mu_j)(t-s)}\varphi_j$, the right-hand side is the $j$-th coefficient $\langle\cdot,\varphi_j\rangle_{V^*,V}$ of the right-hand side of~\eqref{eq:u-G-mild} (this is the argument of~\cite[Thm.~3.2]{GawareckiMandrekar2011}, with $e^{(\gamma_1-\mu_j)(t-s)}\varphi_j$ in place of $S^*(t-s)h$, but we cannot cite it directly, since there the drift is $L^2_\O$-valued, while $F$ is only $V^*$-valued). The stochastic convolution is well defined in $L^2_\O\subset V^*$, since $\E\int_0^T\sum_k\norm{ue_k^{(\delta_1)}}_{L^2_\O}^2\d s=2\gamma_1\E\int_0^T\norm{u}_{L^2_\O}^2\d s<\infty$. Since $\operatorname{span}\{\varphi_j\}$ is dense in $V$, an element of $V^*$ is determined by its coefficients, so~\eqref{eq:u-G-mild} holds in $V^*$ $\P$-a.s.\ for every $t$. As $S$ is strongly continuous on $V^*$ (since $\norm{g}_{V^*}^2=\sum_j(1+\mu_j)^{-1}\langle g,\varphi_j\rangle_{V^*,V}^2$, cf.\ Remark~\ref{rem:neumann-basis}, and $S(t)$ multiplies the $j$-th coefficient by $e^{(\gamma_1-\mu_j)t}$, this follows by dominated convergence) and $F\in L^2(0,T;V^*)$ $\P$-a.s., the deterministic convolution is continuous in $V^*$. Together with the continuity of $u$ and $t\mapsto S(t)u_0$ in $L^2_\O\hookrightarrow V^*$, the process $u-S(\cdot)u_0-\int_0^\cdot S(\cdot-s)F(s)\d s$ is a continuous version of the stochastic convolution, with which~\eqref{eq:u-G-mild} holds for all $t$ simultaneously. Conversely, the same computation shows that every mild solution in the above class satisfies~\eqref{eq:u-G-weak} for $\varphi=\varphi_j$, $j\in\N_0$, hence for all $\varphi\in H^1_\O$ by density. So $u$ is also the unique mild solution in this class.

    \underline{4. Proof of (iii):} Let $\sigma\le T$ be a stopping time, $p\in[2,\infty)$ and $r:=\f p2\in[1,\infty)$. We may also assume that the right-hand side of (iii) is finite. Proposition~\ref{cor:ito-psi-lip} with $\psi(\zeta)=\zeta^2$ (as in Step~2) and $2\into G\cdot\nabla u\le\norm{\nabla u}_{L^2_\O}^2+\norm{G}_{L^2_\O}^2$ give $\P$-a.s.\ for all $t\in[0,T]$
    \begin{equation*}
        \norm{u(t)}_{L^2_\O}^2+\int_0^t\norm{\nabla u}_{L^2_\O}^2\d s\le\norm{u_0}_{L^2_\O}^2+4\gamma_1\int_0^t\norm{u}_{L^2_\O}^2\d s+\int_0^t\norm{G}_{L^2_\O}^2\d s+M_t,
    \end{equation*}
    with $M_t:=2\sum_{k\in\Z}\int_0^t\into u^2e_k^{(\delta_1)}\d x\d\beta_k$ and, by~\eqref{eq:noise-sup}, $\d\langle M\rangle_t\le4\big(\sum_k\norm{e_k^{(\delta_1)}}_{L^\infty_\O}^2\big)\norm{u}_{L^2_\O}^4\d t\le16\gamma_1\norm{u}_{L^2_\O}^4\d t$. For $N\in\N$ let $\sigma_N:=\sigma\wedge\inf\{t\in[0,T]:\norm{u(t)}_{L^2_\O}^2+\int_0^t\norm{\nabla u}_{L^2_\O}^2\d s\ge N\}$ and
    \begin{equation*}
        \Phi(t):=\sup_{s\in[0,t\wedge\sigma_N]}\norm{u(s)}_{L^2_\O}^2+\int_0^{t\wedge\sigma_N}\norm{\nabla u}_{L^2_\O}^2\d s,
    \end{equation*}
    so that $\Phi\le2N+\norm{u_0}_{L^2_\O}^2$ and $\E\Phi(T)^r<\infty$. Then
    \begin{equation*}
        \Phi(t)\le2\Big(\norm{u_0}_{L^2_\O}^2+4\gamma_1\int_0^t\Phi(s)\d s+\int_0^\sigma\norm{G}_{L^2_\O}^2\d s+\sup_{s\in[0,t]}|M_{s\wedge\sigma_N}|\Big),
    \end{equation*}
    and by Lemma~\ref{lem:bdg}, $\norm{u(s)}_{L^2_\O}^4\le\Phi(t)\Phi(s)$ for $s\le t\wedge\sigma_N$, and Young's inequality, for every $\eta>0$
    \begin{align*}
        \E\sup_{s\in[0,t]}|M_{s\wedge\sigma_N}|^r&\le C_{\mathrm{BDG},r}\E\Big[\Big(16\gamma_1\int_0^{t\wedge\sigma_N}\norm{u}_{L^2_\O}^4\d s\Big)^{r/2}\Big]\le C\,\E\Big[\Phi(t)^{r/2}\Big(\int_0^t\Phi(s)\d s\Big)^{r/2}\Big]\\
        &\le\eta\,\E\Phi(t)^r+C_\eta\E\Big(\int_0^t\Phi(s)\d s\Big)^r .
    \end{align*}
    Raising the previous inequality to the power $r$, taking expectations, choosing $\eta$ small, absorbing $\E\Phi(t)^r$ and using $(\int_0^t\Phi)^r\le T^{r-1}\int_0^t\Phi^r$, we obtain
    \begin{equation*}
        \E\Phi(t)^r\le C\Big(\E\norm{u_0}_{L^2_\O}^{2r}+\E\Big(\int_0^\sigma\norm{G}_{L^2_\O}^2\d s\Big)^r\Big)+C\int_0^t\E\Phi(s)^r\d s
    \end{equation*}
    with $C=C(p,\gamma_1,T)$. Gronwall's lemma and monotone convergence as $N\to\infty$ (note $\sigma_N\nearrow\sigma$) yield~(iii).
\end{proof}

For the fixed-point map $\Gamma_n$ we also need the linear $v$-equation with a given forcing $g$.

\begin{lemma}\label{lem:v-forcing}
    Let $g\colon\Om\times[0,T]\to L^2_\O$ be progressively measurable with $\E\int_0^T\norm{g}_{L^2_\O}^2\d t<\infty$, and let $v_0$ be an $\F_0$-measurable $H^1_\O$-valued random variable with $\E\norm{v_0}_{H^1_\O}^2<\infty$. Then there exists an (up to indistinguishability) unique weak solution $v$ of the linear equation
    \begin{equation*}
        \begin{aligned} 
            \d v &= \bigl(\Delta v + \gamma_2 v - g\bigr)\d t + v\d\W_2\ \text{ in }[0,T]\times\O,\\
            \partial_\nu v &= 0\ \text{ on }[0,T]\times\pO,\quad v(0,\cdot)=v_0\ \text{ on }\O.
        \end{aligned}
    \end{equation*}
    Furthermore $v$ is an $(\F_t)$-progressively measurable process and the following statements hold:
    \begin{itemize}
        \item[(i)] $\P$-a.s.\ $v\in C([0,T];H^1_\O)\cap L^2(0,T;H^2_\O)$ with $\partial_\nu v=0$ for a.e.\ $t$, $\E\big[\sup_{t\in[0,T]}\norm{v(t)}_{H^1_\O}^2+\int_0^T\norm{v}_{H^2_\O}^2\d t\big]<\infty$ as well as for all $\varphi\in H^1_\O$, $\P$-a.s.\ for all $t\in[0,T]$,
        \begin{equation}\label{eq:v-g-weak}
            \into v(t)\varphi=\into v_0\varphi+\int_0^t\Big(-\into\nabla v\cdot\nabla\varphi+\gamma_2\into v\varphi-\into g\varphi\Big)\d s+\int_0^t\into v\varphi\d\W_2(s).
        \end{equation}
        Uniqueness up to indistinguishability holds even among all progressively measurable $v\in C([0,T];L^2_\O)\cap L^2(0,T;H^1_\O)$ satisfying~\eqref{eq:v-g-weak}, i.e.\ without any moment condition.
        \item[(ii)] $v$ is a mild solution, i.e.\ $\P$-a.s.\ for all $t\in[0,T]$, as an identity in $L^2_\O$,
        \begin{equation}\label{eq:v-g-mild}
            v(t)=e^{t(\Delta+\gamma_2 I)}v_0-\int_0^te^{(t-s)(\Delta+\gamma_2 I)}g(s)\d s+\int_0^te^{(t-s)(\Delta+\gamma_2 I)}v(s)\d\W_2(s).
        \end{equation}
        \item[(iii)] For every stopping time $\sigma\le T$ and every $p\in[2,\infty)$ there is a constant $C=C(p,\gamma_2,\gamma_2',T)$, independent of $\sigma$, $g$ and $v_0$, such that
        \begin{align*}
            &\E\Big[\sup_{t\in[0,\sigma]}\norm{v(t)}_{H^1_\O}^p+\Big(\int_0^\sigma\norm{\Delta v}_{L^2_\O}^2\d t\Big)^{p/2}\Big]\\
            &\qquad\le C\Big(\E\norm{v_0}_{H^1_\O}^p+\E\Big(\int_0^\sigma\norm{g}_{L^2_\O}^2\d t\Big)^{p/2}\Big).
        \end{align*}
        \item[(iv)] $\P$-a.s.\ for all $t\in[0,T]$
        \begin{equation}\label{eq:ito-H1-v-g}
            \begin{aligned}
                \norm{v(t)}_{H^1_\O}^2&=\norm{v_0}_{H^1_\O}^2+\int_0^t\Big[-2\norm{\nabla v}_{L^2_\O}^2-2\norm{\Delta v}_{L^2_\O}^2+4\gamma_2\norm{v}_{H^1_\O}^2+2\gamma_2'\norm{v}_{L^2_\O}^2\Big]\d s\\
                &\quad-2\int_0^t\into g(v-\Delta v)\d x\d s\\
                &\quad+2\sum_{k\in\Z}\int_0^t\Big(\into v^2e_k^{(\delta_2)}\d x+\into\nabla v\cdot\nabla\big(ve_k^{(\delta_2)}\big)\d x\Big)\d\beta_k^{(2)} .
            \end{aligned}
        \end{equation}
        \item[(v)] For $g=0$ and $v_0$ as in Assumption~\ref{ass:setting} we denote the solution by $\bar v$, i.e.\ $\bar v$ is the solution of the linear equation $\d\bar v=(\Delta\bar v+\gamma_2\bar v)\d t+\bar v\d\W_2$ without consumption, with $\partial_\nu\bar v=0$ and $\bar v(0)=v_0$. In particular $\bar v\in C([0,T];H^1_\O)$ and $\sup_{t\in[0,T]}\norm{\bar v(t)}_{L^\infty_\O}<\infty$ $\P$-a.s.
    \end{itemize}
\end{lemma}
\begin{proof}
    \underline{1. Uniqueness:} If $v^1,v^2$ are two such processes, then $z:=v^1-v^2$ satisfies~\eqref{eq:v-g-weak} with $g=0$ and $v_0=0$. The argument for uniqueness on stochastic intervals in Step~2 of the proof of Lemma~\ref{lem:u-forcing} applies verbatim to~\eqref{eq:v-g-weak}, with $\gamma_2$ and $\W_2$ in place of $\gamma_1$ and $\W_1$ (i.e.\ $e_k^{(\delta_2)}$ and $\beta_k^{(2)}$ in place of $e_k^{(\delta_1)}$ and $\beta_k$, using~\eqref{eq:noise-sup} with $i=2$): if $v_0$ is replaced by $0$ and the forcing $g$ vanishes on $[0,\sigma]$ for a stopping time $\sigma\le T$, then the solution vanishes on $[0,\sigma]$. With $\sigma=T$ this gives $z=0$.

    \underline{2. Existence, (i) and (iv):} Let $V_2:=\{w\in H^2_\O:\partial_\nu w=0\text{ on }\pO\}$ with the norm $\norm{\cdot}_{H^2_\O}$ and consider the Gelfand triple $V_2\hookrightarrow H^1_\O\hookrightarrow V_2^*$, where $g\in L^2_\O$ is identified with the functional $w\mapsto\into g(w-\Delta w)$; for $g\in H^1_\O$ this is $\langle g,w\rangle_{H^1_\O}$ by integration by parts, and $\norm{g}_{V_2^*}\le\sqrt2\norm{g}_{L^2_\O}$. Let $B:=B_2$ from Section~\ref{subsec:to-ito}, i.e.\ $B(w)h=w\,\iota_2h$ for $w\in V_2$ and $h\in\H_2$. By definition of $\iota_2$, $B(w)e_k^{(\delta_2)}=we_k^{(\delta_2)}$, and by~\eqref{eq:noise-identities}
    \begin{equation*}
        \norm{B(w)}_{L_2(\H_2,H^1_\O)}^2=\sum_{k\in\Z}\Big(\into w^2(e_k^{(\delta_2)})^2\d x+\into\big|e_k^{(\delta_2)}\nabla w+w\nabla e_k^{(\delta_2)}\big|^2\d x\Big)=2\gamma_2\norm{w}_{H^1_\O}^2+2\gamma_2'\norm{w}_{L^2_\O}^2,
    \end{equation*}
    which is finite since $\gamma_2'<\infty$; this is where Assumption~\ref{ass:noise} on $\W_2$ enters. We set $A(t,w):=\Delta w+\gamma_2w-g(t)$ for $w\in V_2$. Integration by parts gives, for $w\in V_2$,
    \begin{align*}
        &2\langle A(t,w),w\rangle_{V_2^*,V_2}+\norm{B(w)}_{L_2(\H_2,H^1_\O)}^2\\
        &\qquad=-2\norm{\nabla w}_{L^2_\O}^2-2\norm{\Delta w}_{L^2_\O}^2+4\gamma_2\norm{w}_{H^1_\O}^2+2\gamma_2'\norm{w}_{L^2_\O}^2-2\into g(t)(w-\Delta w)\d x,
    \end{align*}
    and $2\big|\into g(w-\Delta w)\d x\big|\le\norm{w}_{L^2_\O}^2+\norm{\Delta w}_{L^2_\O}^2+2\norm{g}_{L^2_\O}^2$. Since $-2\norm{\nabla w}_{L^2_\O}^2-\norm{\Delta w}_{L^2_\O}^2\le-\norm{w}_{H^2_\O}^2+\norm{w}_{H^1_\O}^2$, we obtain for $w,\tilde w\in V_2$
    \begin{align*}
        &2\langle A(t,w)-A(t,\tilde w),w-\tilde w\rangle_{V_2^*,V_2}+\norm{B(w)-B(\tilde w)}_{L_2(\H_2,H^1_\O)}^2\\
        &\qquad\le\big(4\gamma_2+2\gamma_2'\big)\norm{w-\tilde w}_{H^1_\O}^2,\\
        &2\langle A(t,w),w\rangle_{V_2^*,V_2}+\norm{B(w)}_{L_2(\H_2,H^1_\O)}^2\\
        &\qquad\le-\norm{w}_{H^2_\O}^2+\big(2+4\gamma_2+2\gamma_2'\big)\norm{w}_{H^1_\O}^2+2\norm{g(t)}_{L^2_\O}^2,\\
        &\norm{A(t,w)}_{V_2^*}^2\le4(1+\gamma_2)^2\norm{w}_{H^2_\O}^2+4\norm{g(t)}_{L^2_\O}^2 .
    \end{align*}
    $A$ is affine and hence hemicontinuous, $A$ and $B$ are progressively measurable, $\norm{g}_{L^2_\O}^2\in L^1(\Om\times[0,T])$, and $v_0\in L^2(\Om,\F_0;H^1_\O)$ by assumption. Hence~\cite[Thm.~4.2.4]{PrevotRoeckner2007} yields a solution $v$ in this triple with the stated regularity and integrability, and~\cite[Thm.~4.2.5]{PrevotRoeckner2007} together with the identity above gives~\eqref{eq:ito-H1-v-g}. For $\varphi\in V_2$, the equation tested in this triple reads
    \begin{multline*}
        \into v(t)(\varphi-\Delta\varphi)=\into v_0(\varphi-\Delta\varphi)+\int_0^t\into\big(\Delta v+\gamma_2v-g\big)(\varphi-\Delta\varphi)\d x\d s\\
        +\sum_{k\in\Z}\int_0^t\into ve_k^{(\delta_2)}(\varphi-\Delta\varphi)\d x\d\beta_k^{(2)} .
    \end{multline*}
    Since $I-\Delta\colon V_2\to L^2_\O$ is bijective (in the eigenbasis $(\varphi_j)$ of Remark~\ref{rem:neumann-basis} it acts as multiplication by $1+\mu_j$, and $V_2=\{\sum_jc_j\varphi_j:\sum_j(1+\mu_j)^2c_j^2<\infty\}$), $\psi:=\varphi-\Delta\varphi$ runs through all of $L^2_\O$, so this identity holds with any $\psi\in L^2_\O$ in place of $\varphi-\Delta\varphi$. Taking $\psi\in H^1_\O$ and using $\into\Delta v\psi=-\into\nabla v\cdot\nabla\psi$ (as $\partial_\nu v=0$) gives~\eqref{eq:v-g-weak}.

    \underline{3. Proof of (iii):} By~\eqref{eq:ito-H1-v-g} and the estimate of the forcing term above, $\P$-a.s.\ for all $t\in[0,T]$
    \begin{equation*}
        \norm{v(t)}_{H^1_\O}^2+\int_0^t\norm{\Delta v}_{L^2_\O}^2\d s\le\norm{v_0}_{H^1_\O}^2+\big(1+4\gamma_2+2\gamma_2'\big)\int_0^t\norm{v}_{H^1_\O}^2\d s+2\int_0^t\norm{g}_{L^2_\O}^2\d s+M_t,
    \end{equation*}
    where $M_t=2\sum_k\int_0^t\big(v,ve_k^{(\delta_2)}\big)_{H^1_\O}\d\beta_k^{(2)}$ satisfies $\d\langle M\rangle_t\le4\norm{v}_{H^1_\O}^2\norm{B(v)}_{L_2(\H_2,H^1_\O)}^2\d t\le8(\gamma_2+\gamma_2')\norm{v}_{H^1_\O}^4\d t$. This has the same structure as the inequality in Step~4 of the proof of Lemma~\ref{lem:u-forcing}, with $\norm{u}_{L^2_\O}^2$, $\norm{\nabla u}_{L^2_\O}^2$ and $\norm{G}_{L^2_\O}^2$ replaced by $\norm{v}_{H^1_\O}^2$, $\norm{\Delta v}_{L^2_\O}^2$ and $2\norm{g}_{L^2_\O}^2$, and the argument given there yields~(iii).

    \underline{4. Proof of (v):} The claim follows from $\bar v\in C([0,T];H^1_\O)$ and~Remark~\ref{rem:agmon}.

    \underline{5. Proof of (ii):} Let $(\varphi_j,\mu_j)_{j\in\N_0}$ be the $L^2_\O$-orthonormal Neumann eigenpairs of $-\Delta$. Testing~\eqref{eq:v-g-weak} with $\varphi_j$ shows that the real continuous semimartingale $c_j(t):=\into v(t)\varphi_j$ satisfies
    \begin{equation*}
        \d c_j=\Big((\gamma_2-\mu_j)c_j-\into g\varphi_j\Big)\d t+\sum_{k\in\Z}\into ve_k^{(\delta_2)}\varphi_j\,\d x\,\d\beta_k^{(2)},
    \end{equation*}
    and It\^o's product rule for $e^{-(\gamma_2-\mu_j)t}c_j(t)$ gives
    \begin{equation*}
        c_j(t)=e^{(\gamma_2-\mu_j)t}c_j(0)-\int_0^te^{(\gamma_2-\mu_j)(t-s)}\into g\varphi_j\d x\d s+\sum_{k\in\Z}\int_0^te^{(\gamma_2-\mu_j)(t-s)}\into ve_k^{(\delta_2)}\varphi_j\d x\d\beta_k^{(2)}(s).
    \end{equation*}
    Since $e^{(t-s)(\Delta+\gamma_2)}$ is self-adjoint with $e^{(t-s)(\Delta+\gamma_2)}\varphi_j=e^{(\gamma_2-\mu_j)(t-s)}\varphi_j$, the right-hand side is the $j$-th coefficient of the right-hand side of~\eqref{eq:v-g-mild}. All terms in~\eqref{eq:v-g-mild} are well defined in $L^2_\O$, since $g\in L^2(0,T;L^2_\O)$ $\P$-a.s.\ and $\E\int_0^T\sum_k\norm{ve_k^{(\delta_2)}}_{L^2_\O}^2\d s=2\gamma_2\E\int_0^T\norm{v}_{L^2_\O}^2\d s<\infty$. As $(\varphi_j)_j$ is an orthonormal basis, \eqref{eq:v-g-mild} holds $\P$-a.s.\ for every $t$. Since $v$, $t\mapsto e^{t(\Delta+\gamma_2)}v_0$ and the deterministic convolution are continuous in $L^2_\O$, the stochastic convolution has a continuous version, with which~\eqref{eq:v-g-mild} holds for all $t$ simultaneously.
\end{proof}

\subsubsection{The Fixed-Point Argument}

Throughout this subsection $n\in\N$ is fixed. For $\Psi=(u,v)$ as in~\eqref{eq:Y-norm} (in particular for $\Psi\in\mathcal Z_T$) we write
\begin{equation}\label{eq:G-truncated}
    G_n(\Psi):=\theta_n^\Psi\,u^+\nabla v,\qquad g_n(\Psi):=\theta_n^\Psi\,u^+v .
\end{equation}
For $\Psi\in\mathcal Z_T$ both are progressively measurable, since $\theta_n^\Psi$ is continuous and adapted and $u^+\nabla v$, $u^+v$ are progressively measurable. Note that $G_n(\Psi)(s)$ and $g_n(\Psi)(s)$ only depend on $\Psi|_{[0,s]}$.

\begin{lemma}\label{lem:linear-difference}
    There is a constant $C_0=C_0(\gamma_1,\gamma_2,\gamma_2',T)$ with the following property. Let $G,g\colon\Om\times[0,T]\to L^2_\O$ be progressively measurable with $\int_0^T(\norm{G}_{L^2_\O}^2+\norm{g}_{L^2_\O}^2)\d t<\infty$ $\P$-a.s., and let $\Psi=(u,v)$ be progressively measurable with $\P$-a.s.\ $u\in C([0,T];L^2_\O)\cap L^2(0,T;H^1_\O)$ and $v\in C([0,T];H^1_\O)\cap L^2(0,T;H^2_\O)$ with $\partial_\nu v=0$ on $\pO$ for a.e.\ $t$, such that $u$ satisfies~\eqref{eq:u-G-weak} and $v$ satisfies~\eqref{eq:v-g-weak}, both with these $G$, $g$ and with zero initial values, i.e.\ with $u_0$ and $v_0$ replaced by $0$. Then for every stopping time $\sigma\le T$
    \begin{equation}\label{eq:linear-difference}
        \E\norm{\Psi}_{\mathcal Y_\sigma}^2\le C_0\,\E\int_0^\sigma\Big(\norm{G}_{L^2_\O}^2+\norm{g}_{L^2_\O}^2\Big)\d t .
    \end{equation}
\end{lemma}
\begin{proof}
    We may assume that the right-hand side is finite. Let $\hat u$ and $\hat v$ be the solutions of Lemma~\ref{lem:u-forcing} and Lemma~\ref{lem:v-forcing} with forcings $\mathds 1_{[0,\sigma]}G$ resp.\ $\mathds 1_{[0,\sigma]}g$ (which are progressively measurable, as $\sigma$ is a stopping time) and zero initial values. Then $w:=u-\hat u$ satisfies~\eqref{eq:u-G-weak} with forcing $\mathds 1_{(\sigma,T]}G$ and zero initial value, and its drift lies in $L^2(0,T;(H^1_\O)^*)$ $\P$-a.s. Proposition~\ref{cor:ito-psi-lip} with $\psi(\zeta)=\zeta^2$ gives, since the forcing vanishes on $[0,\sigma]$,
    \begin{equation*}
        \norm{w(t\wedge\sigma)}_{L^2_\O}^2+2\int_0^{t\wedge\sigma}\norm{\nabla w}_{L^2_\O}^2\d s=4\gamma_1\int_0^{t\wedge\sigma}\norm{w}_{L^2_\O}^2\d s+M_{t\wedge\sigma}
    \end{equation*}
    with a continuous local martingale $M$, $M_0=0$, so $w=0$ on $[0,\sigma]$ as in Step~2 of the proof of Lemma~\ref{lem:u-forcing}. In the same way (in the triple $H^1_\O\hookrightarrow L^2_\O\hookrightarrow(H^1_\O)^*$, with $\gamma_2$ in place of $\gamma_1$) we get $v=\hat v$ on $[0,\sigma]$. Hence $\norm{\Psi}_{\mathcal Y_\sigma}=\norm{(\hat u,\hat v)}_{\mathcal Y_\sigma}$, and Lemma~\ref{lem:u-forcing}(iii) and Lemma~\ref{lem:v-forcing}(iii) with $p=2$, together with $\int_0^\sigma\norm{\hat v}_{H^2_\O}^2\d t\le T\sup_{t\le\sigma}\norm{\hat v(t)}_{H^1_\O}^2+\int_0^\sigma\norm{\Delta\hat v}_{L^2_\O}^2\d t$, give~\eqref{eq:linear-difference}.
\end{proof}

\begin{lemma}\label{lem:lipschitz-truncated}
    Let $C(n):=32\,C_E^2\big(1+\norm{\psi'}_{L^\infty}^2\big)\big(1+T^{1/2}\big)n^2$ with $C_E$ from~Remark~\ref{rem:agmon}, let $0\le t_0\le t\le T$, and let $\Psi=(u,v)$, $\tilde\Psi=(\tilde u,\tilde v)$ be deterministic pairs with $u,\tilde u\in C([0,t];L^2_\O)\cap L^2(0,t;H^1_\O)$ and $v,\tilde v\in C([0,t];H^1_\O)\cap L^2(0,t;H^2_\O)$. Then
    \begin{align}
        \int_{t_0}^t\Big(\norm{G_n(\Psi)}_{L^2_\O}^2+\norm{g_n(\Psi)}_{L^2_\O}^2\Big)\d s&\le C(n)\,n^2\,(t-t_0)^{1/2},\label{eq:G-bound}\\
        \int_{t_0}^t\Big(\norm{G_n(\Psi)-G_n(\tilde\Psi)}_{L^2_\O}^2+\norm{g_n(\Psi)-g_n(\tilde\Psi)}_{L^2_\O}^2\Big)\d s&\le C(n)\,(t-t_0)^{1/2}\,\norm{\Psi-\tilde\Psi}_{\mathcal Y_t}^2 .\label{eq:G-lipschitz}
    \end{align}
\end{lemma}
\begin{proof}
    Let $h:=t-t_0$, $\theta:=\theta_n^\Psi$, $\tilde\theta:=\theta_n^{\tilde\Psi}$, $\delta:=\Psi-\tilde\Psi$ with components $\delta=(\delta u,\delta v)$, $\sigma_\Psi:=\inf\{s\in[0,t]:\norm{\Psi}_{\mathcal Y_s}\ge2n\}$ (with $\inf\emptyset:=t$), and analogously $\sigma_{\tilde\Psi}$. Then $\norm{\Psi}_{\mathcal Y_s}\le2n$ for $0<s\le\sigma_\Psi$ (by continuity; if $\sigma_\Psi=0$, then $[0,\sigma_\Psi]=\{0\}$ is a null set), and $\theta=0$ on $(\sigma_\Psi,t]$.

    \underline{1. Bounds on $[0,\sigma_\Psi]$:} Let $I\subseteq[t_0,t]\cap[0,\sigma_\Psi]$ be an interval. By~Remark~\ref{rem:agmon} applied to $\nabla v$ and to $v$, $\norm{\nabla v}_{L^\infty_\O}^2\le C_E^2\norm{v}_{H^1_\O}\norm{v}_{H^2_\O}$ and $\norm{v}_{L^\infty_\O}^2\le C_E^2\norm{v}_{H^1_\O}^2$, and by the Cauchy--Schwarz inequality in time $\int_I\norm{v}_{H^2_\O}\d s\le h^{1/2}\big(\int_I\norm{v}_{H^2_\O}^2\d s\big)^{1/2}\le2nh^{1/2}$. Hence
    \begin{equation}\label{eq:N-bounds}
        \begin{aligned}
            \int_I\norm{u^+\nabla v}_{L^2_\O}^2\d s&\le4n^2C_E^2\,2n\int_I\norm{v}_{H^2_\O}\d s\le16C_E^2 n^4h^{1/2},\\
            \int_I\norm{u^+v}_{L^2_\O}^2\d s&\le16C_E^2 n^4h\le16C_E^2 n^4T^{1/2}h^{1/2}.
        \end{aligned}
    \end{equation}
    Since $0\le\theta\le1$ and $\theta=0$ on $(\sigma_\Psi,t]$, this proves~\eqref{eq:G-bound}.

    \underline{2. Proof of~\eqref{eq:G-lipschitz}:} By symmetry we may assume $\sigma_\Psi\le\sigma_{\tilde\Psi}$ without loss of generality. With $N_1(\Psi):=u^+\nabla v$ and $N_2(\Psi):=u^+v$ we write $G_n(\Psi)-G_n(\tilde\Psi)$ and $g_n(\Psi)-g_n(\tilde\Psi)$ as $\theta\big(N_j(\Psi)-N_j(\tilde\Psi)\big)+(\theta-\tilde\theta)N_j(\tilde\Psi)$ with $j=1$ and $j=2$, respectively. The first term vanishes outside $I:=[t_0,t]\cap[0,\sigma_\Psi]$, where $\norm{\Psi}_{\mathcal Y_s},\norm{\tilde\Psi}_{\mathcal Y_s}\le2n$ for $s>0$. Using $|a^+-b^+|\le|a-b|$ and~Remark~\ref{rem:agmon},
    \begin{align*}
        \norm{N_1(\Psi)-N_1(\tilde\Psi)}_{L^2_\O}^2&\le2\norm{\delta u}_{L^2_\O}^2\norm{\nabla v}_{L^\infty_\O}^2+2\norm{\tilde u}_{L^2_\O}^2\norm{\nabla\delta v}_{L^\infty_\O}^2\\
        &\le2C_E^2\Big(\norm{\delta u}_{L^2_\O}^2\norm{v}_{H^1_\O}\norm{v}_{H^2_\O}+4n^2\norm{\delta v}_{H^1_\O}\norm{\delta v}_{H^2_\O}\Big),\\
        \norm{N_2(\Psi)-N_2(\tilde\Psi)}_{L^2_\O}^2&\le2\norm{\delta u}_{L^2_\O}^2\norm{v}_{L^\infty_\O}^2+2\norm{\tilde u}_{L^2_\O}^2\norm{\delta v}_{L^\infty_\O}^2\\
        &\le8C_E^2 n^2\Big(\norm{\delta u}_{L^2_\O}^2+\norm{\delta v}_{H^1_\O}^2\Big),
    \end{align*}
    and integrating over $I$ as in Step~1 (with $\sup_s\norm{\delta v(s)}_{H^1_\O}\big(\int_I\norm{\delta v}_{H^2_\O}^2\big)^{1/2}\le\norm{\delta}_{\mathcal Y_t}^2$),
    \begin{equation*}
        \int_I\sum_{j=1}^2\norm{N_j(\Psi)-N_j(\tilde\Psi)}_{L^2_\O}^2\d s\le16C_E^2 n^2\big(1+T^{1/2}\big)h^{1/2}\norm{\delta}_{\mathcal Y_t}^2 .
    \end{equation*}
    The second term vanishes outside $J:=[t_0,t]\cap[0,\sigma_{\tilde\Psi}]$, as $\theta=\tilde\theta=0$ on $(\sigma_{\tilde\Psi},t]$. By~\eqref{eq:Y-seminorm} and the Lipschitz continuity of $\psi_n$, $|\theta(s)-\tilde\theta(s)|\le\f1n\norm{\psi'}_{L^\infty}\norm{\delta}_{\mathcal Y_s}\le\f1n\norm{\psi'}_{L^\infty}\norm{\delta}_{\mathcal Y_t}$, and~\eqref{eq:N-bounds} for $\tilde\Psi$ on $J$ gives
    \begin{equation*}
        \int_J|\theta-\tilde\theta|^2\sum_{j=1}^2\norm{N_j(\tilde\Psi)}_{L^2_\O}^2\d s\le\f{\norm{\psi'}_{L^\infty}^2}{n^2}\norm{\delta}_{\mathcal Y_t}^2\cdot16C_E^2\big(1+T^{1/2}\big)n^4h^{1/2}.
    \end{equation*}
    Combining both terms with $(a+b)^2\le2a^2+2b^2$ yields~\eqref{eq:G-lipschitz}.
\end{proof}

\begin{proposition}\label{prop:truncated-solution}
    Let Assumption~\ref{ass:setting} hold and $n\in\N$. Then the truncated system~\eqref{eq:truncated-system} has a unique solution $\Psi_n=(u_n,v_n)\in\mathcal Z_T$ in the sense of Definition~\ref{def:truncated-system}. Equivalently, $\Psi_n$ is the unique fixed point of $\Gamma_n\colon\mathcal Z_T\to\mathcal Z_T$, where $\Gamma_n(\tilde\Psi)=(u_n,v_n)$ consists of the solution $u_n$ of Lemma~\ref{lem:u-forcing} with $G=G_n(\tilde\Psi)$ and the solution $v_n$ of Lemma~\ref{lem:v-forcing} with $g=g_n(\tilde\Psi)$.
\end{proposition}
\begin{proof}
    \underline{1. $\Gamma_n$ is well defined and causal:} For $\tilde\Psi\in\mathcal Z_T$, $G_n(\tilde\Psi)$ and $g_n(\tilde\Psi)$ are progressively measurable and, by~\eqref{eq:G-bound}, $\int_0^T(\norm{G_n(\tilde\Psi)}_{L^2_\O}^2+\norm{g_n(\tilde\Psi)}_{L^2_\O}^2)\d s\le C(n)n^2T^{1/2}$. By Lemmas~\ref{lem:u-forcing}(i),(iii) and~\ref{lem:v-forcing}(iii), $\Gamma_n(\tilde\Psi)\in\mathcal Z_T$, where $\E\norm{u_0}_{L^2_\O}^2+\E\norm{v_0}_{H^1_\O}^2<\infty$ by Assumption~\ref{ass:setting}(c). By the uniqueness in these lemmas, $\Psi\in\mathcal Z_T$ solves~\eqref{eq:truncated-system} if and only if $\Gamma_n(\Psi)=\Psi$. Since $G_n(\tilde\Psi)(s)$ and $g_n(\tilde\Psi)(s)$ only depend on $\tilde\Psi|_{[0,s]}$, Lemma~\ref{lem:linear-difference} shows: if $\tilde\Psi=\hat\Psi$ on $[0,t]$, then $\Gamma_n(\tilde\Psi)=\Gamma_n(\hat\Psi)$ on $[0,t]$. In particular, $\Gamma_n$ induces a map on $\mathcal Z_t$ for every $t\in(0,T]$ (extend the forcings by $0$ after $t$ and restrict the solution to $[0,t]$), which we denote again by $\Gamma_n$.

    \underline{2. Contraction on short intervals:} With the constants $C_0$ and $C(n)$ of Lemmas~\ref{lem:linear-difference} and~\ref{lem:lipschitz-truncated}, choose $K\in\N$ with $C_0C(n)(T/K)^{1/2}\le\f12$ and set $T_0:=T/K$. We show by induction over $k=1,\dots,K$ that $\Gamma_n$ has a unique fixed point $\Psi^k\in\mathcal Z_{kT_0}$. Let $\mathcal S_1:=\mathcal Z_{T_0}$ and, for $k\ge2$, $\mathcal S_k:=\{\Psi\in\mathcal Z_{kT_0}:\Psi=\Psi^{k-1}\text{ on }[0,(k-1)T_0]\}$. $\mathcal S_k$ is closed in $\mathcal Z_{kT_0}$ and nonempty: the solution $\Psi^\ast$ of the linear equations on $[0,kT_0]$ with forcings $\mathds 1_{[0,(k-1)T_0]}G_n(\Psi^{k-1})$ and $\mathds 1_{[0,(k-1)T_0]}g_n(\Psi^{k-1})$ coincides with $\Gamma_n(\Psi^{k-1})=\Psi^{k-1}$ on $[0,(k-1)T_0]$ by Lemma~\ref{lem:linear-difference}, so $\Psi^\ast\in\mathcal S_k$. By causality and $\Gamma_n(\Psi^{k-1})=\Psi^{k-1}$, $\Gamma_n(\mathcal S_k)\subseteq\mathcal S_k$. For $\Psi,\tilde\Psi\in\mathcal S_k$, the difference $\Gamma_n(\Psi)-\Gamma_n(\tilde\Psi)$ satisfies~\eqref{eq:u-G-weak} and~\eqref{eq:v-g-weak} with zero initial values and forcings $G_n(\Psi)-G_n(\tilde\Psi)$ and $g_n(\Psi)-g_n(\tilde\Psi)$, which vanish on $[0,(k-1)T_0]$. Lemma~\ref{lem:linear-difference} with $\sigma=kT_0$ and Lemma~\ref{lem:lipschitz-truncated} with $t_0=(k-1)T_0$ and $t=kT_0$ give
    \begin{align*}
        \norm{\Gamma_n(\Psi)-\Gamma_n(\tilde\Psi)}_{\mathcal Z_{kT_0}}^2&\le C_0\,\E\int_{(k-1)T_0}^{kT_0}\Big(\norm{G_n(\Psi)-G_n(\tilde\Psi)}_{L^2_\O}^2+\norm{g_n(\Psi)-g_n(\tilde\Psi)}_{L^2_\O}^2\Big)\d s\\
        &\le C_0C(n)T_0^{1/2}\norm{\Psi-\tilde\Psi}_{\mathcal Z_{kT_0}}^2\le\f12\norm{\Psi-\tilde\Psi}_{\mathcal Z_{kT_0}}^2 .
    \end{align*}
    By Banach's fixed-point theorem, $\Gamma_n$ has a unique fixed point $\Psi^k\in\mathcal S_k$. Every fixed point $\Psi\in\mathcal Z_{kT_0}$ of $\Gamma_n$ restricts, by causality, to a fixed point in $\mathcal Z_{(k-1)T_0}$, hence equals $\Psi^{k-1}$ on $[0,(k-1)T_0]$ by the induction hypothesis. Thus $\Psi\in\mathcal S_k$ and $\Psi=\Psi^k$. For $k=K$ this proves the claim with $\Psi_n:=\Psi^K$.
\end{proof}

\subsection{Step II: Non-negativity of Solutions}
\label{subsec:step-2}

For the non-negativity of the $v$-component and the comparison with the solution $\bar v$ of the equation without consumption (Lemma~\ref{lem:v-forcing}(v)) we use the linear $v$-equation with a given non-negative coefficient $\xi$.

\begin{lemma}\label{lem:v-linear-xi}
    Let $\xi\colon\Om\times[0,T]\to L^2_\O$ be progressively measurable with $\xi\ge0$ $\d t\otimes\P$-a.e.\ and $\int_0^T\norm{\xi}_{L^2_\O}^2\d t<\infty$ $\P$-a.s., let $v_0$ be as in Assumption~\ref{ass:setting}, and let $v$ be a weak solution to the linear equation $\d v=(\Delta v+\gamma_2v-\xi v)\d t+v\d\W_2$ with $\partial_\nu v=0$ and $v(0)=v_0$, i.e.\ an $(\F_t)$-progressively measurable process with $v\in C([0,T];L^2_\O)\cap L^2(0,T;H^1_\O)$ $\P$-a.s.\ and $\E\big[\sup_{t\in[0,T]}\norm{v(t)}_{L^2_\O}^2+\int_0^T\norm{v}_{H^1_\O}^2\d t\big]<\infty$, such that for all $\varphi\in H^1_\O$, $\P$-a.s.\ for all $t\in[0,T]$,
    \begin{equation}\label{eq:v-xi-stoch-weak}
        \into v(t)\varphi=\into v_0\varphi+\int_0^t\Big(-\into\nabla v\cdot\nabla\varphi+\gamma_2\into v\varphi-\into\xi v\varphi\Big)\d s+\int_0^t\into v\varphi\d\W_2(s).
    \end{equation}
    Then the following statements hold.
    \begin{itemize}
        \item[(i)] $\P$-a.s.\ for all $t\in[0,T]$ we have $v(t)\ge0$ a.e.\ in $\O$. Moreover, $v(t)\le \bar v(t)$ a.e.\ in $\O$, where $\bar v$ is the solution of the equation without consumption from Lemma~\ref{lem:v-forcing}(v).
        \item[(ii)] For all $r\in[1,\infty)$ there exists a $C=C(r,\gamma_2,T)$ such that for all $t\in[0,T]$,
        \begin{equation*}
            \E\left[\bigg(\sup_{s\in[0,t]}\norm{v(s)}_{L^2_\O}^2+2\int_0^t\norm{\nabla v}_{L^2_\O}^2\d s+2\int_0^t\into\xi v^2\d x\d s\bigg)^r\right] \le C\E\norm{v_0}_{L^2_\O}^{2r}.
        \end{equation*}
    \end{itemize}
\end{lemma}
\begin{proof}
    In~(i), expectations of stochastic integrals are taken after localizing with stopping times $\rho_m\nearrow T$ for which the respective local martingale is a martingale, and then $m\to\infty$. In~(ii), all estimates are first proven up to the stopping times $\sigma_N:=\inf\{t\in[0,T]:\norm{v(t)}_{L^2_\O}^2+\int_0^t\norm{\nabla v}_{L^2_\O}^2\d s\ge N\}\wedge T$, $N\in\N$, as in Step~4 of the proof of Lemma~\ref{lem:u-forcing}, so that all moments below are finite, and then $N\to\infty$ by monotone convergence.

    \emph{(i)} For $\psi(\zeta)=(\zeta^-)^2$ we have $\psi'(\zeta)=-2\zeta^-$ and $\psi''=2\mathds 1_{(-\infty,0)}$ a.e.\ (cf.\ Remark~\ref{rem:ito-psi-examples}). Together with $\zeta\zeta^-=-(\zeta^-)^2$ and $F=\Delta v+\gamma_2 v-\xi v\in L^2(0,T;(H^1)^*)$ (by~Remark~\ref{rem:agmon}, $\norm{\xi v}_{(H^1_\O)^*}\le C_E\norm{\xi}_{L^2_\O}\norm{v}_{L^2_\O}$, and $\int_0^T\norm{\xi}_{L^2_\O}^2\norm{v}_{L^2_\O}^2\d t\le\sup_t\norm{v(t)}_{L^2_\O}^2\int_0^T\norm{\xi}_{L^2_\O}^2\d t<\infty$), Proposition~\ref{cor:ito-psi-lip} yields
    \begin{equation*}
        \norm{v^-(t)}_{L^2_\O}^2+2\int_0^t\norm{\nabla v^-}_{L^2_\O}^2\d s+2\int_0^t\into\xi(v^-)^2\d x\d s=\norm{v_0^-}_{L^2_\O}^2+4\gamma_2\int_0^t\norm{v^-}_{L^2_\O}^2\d s+M_t,
    \end{equation*}
    with a continuous local martingale $M$, $M_0=0$. Since $v_0\ge0$ and $\xi\ge0$ $\P$-a.s., we get $\E\norm{v^-(t)}_{L^2_\O}^2\le4\gamma_2\int_0^t\E\norm{v^-(s)}_{L^2_\O}^2\d s$, so Gronwall's lemma yields $v^-(t)=0$ $\P$-a.s.\ for each $t$, and by continuity of $v$ in $L^2_\O$ for all $t$ simultaneously. 
    For the comparison, $z:=v-\bar v$ is a weak solution of $\d z=(\Delta z+\gamma_2z-\xi v)\d t+z\d\W_2$, $z(0)=0$, and hence again Proposition~\ref{cor:ito-psi-lip} with $\psi(\zeta)=(\zeta^+)^2$ yields
    \begin{equation*}
        \norm{z^+(t)}_{L^2_\O}^2+2\int_0^t\norm{\nabla z^+}_{L^2_\O}^2\d s+2\int_0^t\into\xi v z^+\d x\d s=4\gamma_2\int_0^t\norm{z^+}_{L^2_\O}^2\d s+M'_t .
    \end{equation*}
    As $\xi vz^+\ge0$ by the first part, $z^+\equiv0$ follows as before.

    \emph{(ii)} By~(i), $v\ge0$. Using Proposition~\ref{cor:ito-psi-lip} with $\psi(\zeta)=(\zeta^+)^2$ gives for all $s\in[0,t]$ for any $t\in[0,T]$,
    \begin{equation*}
        \norm{v(s)}_{L^2_\O}^2+2\int_0^s\norm{\nabla v}_{L^2_\O}^2\d\sigma+2\int_0^s\into\xi v^2\d x\d\sigma=\norm{v_0}_{L^2_\O}^2+4\gamma_2\int_0^s\norm{v}_{L^2_\O}^2\d \sigma+M_s,
    \end{equation*}
    where $M_s=2\sum_k \int_0^s\into v^2 e_k^{(\delta_2)}\d x\d\beta_k^{(2)}$ with (by~\eqref{eq:noise-sup})
    \begin{equation*}
        \langle M\rangle_t\le16\gamma_2\int_0^t\norm{v}_{L^2_\O}^4\d s\le16\gamma_2\sup_{s\in[0,t]}\norm{v(s)}_{L^2_\O}^2\int_0^t\norm{v}_{L^2_\O}^2\d s.
    \end{equation*}
    Taking the supremum over $s\in[0,t]$ for the first term and the identity at $s=t$ for the integral terms, whose integrands are non-negative, we obtain
    \begin{equation}\label{eq:v-stoch-L2}
        \sup_{s\in[0,t]}\norm{v(s)}_{L^2_\O}^2+2\int_0^t\norm{\nabla v}_{L^2_\O}^2\d s+2\int_0^t\into\xi v^2\d x\d s \le2\Big(\norm{v_0}_{L^2_\O}^2+4\gamma_2\int_0^t\norm{v}_{L^2_\O}^2\d s+\sup_{s\in[0,t]}|M_s|\Big).
    \end{equation}
    Call the left-hand side of this inequality $\Phi(t)$. For every $\eta>0$, the BDG inequality and Young's inequality give
    \begin{equation*}
        \E\Big[\sup_{s\in[0,t]}|M_s|^r\Big]\le C_{\mathrm{BDG},r}\E\big[\langle M\rangle_t^{r/2}\big]\le\eta\,\E\Big[\sup_{s\in[0,t]}\norm{v(s)}_{L^2_\O}^{2r}\Big]+C_\eta\E\Big[\Big(\int_0^t\norm{v}_{L^2_\O}^2\d s\Big)^r\Big].
    \end{equation*}
    We raise~\eqref{eq:v-stoch-L2} to the power $r$, use $(a+b+c)^r\le3^{r-1}(a^r+b^r+c^r)$ and take expectations. For $\eta:=6^{-r}$ the resulting term $2^r3^{r-1}\eta\,\E\sup_{s\in[0,t]}\norm{v(s)}_{L^2_\O}^{2r}\le\f13\E\Phi(t)^r$ can be absorbed into the left-hand side. Using $\norm{v(s)}_{L^2_\O}^2\le\Phi(s)$ and $\big(\int_0^t\Phi\d s\big)^r\le T^{r-1}\int_0^t\Phi^r\d s$, we arrive at
    \begin{equation*}
        \E\big[\Phi(t)^r\big]\le C\,\E\norm{v_0}_{L^2_\O}^{2r}+C\int_0^t\E\big[\Phi(s)^r\big]\d s,\qquad C=C(r,\gamma_2,T),
    \end{equation*}
    and Gronwall's lemma yields the claim.
\end{proof}

Throughout, $n\in\N$ and $\Psi_n=(u_n,v_n)$ is the solution from Proposition~\ref{prop:truncated-solution}. Due to the positive part in~\eqref{eq:truncated-system}, the transport term does not contribute to the equation for $u_n^-$, so no approximation argument is needed.

\begin{proposition}\label{prop:u_n-nonneg}
    Under Assumption~\ref{ass:setting}, $\P$-a.s.\ $u_n(t)\ge0$ a.e.\ in $\O$ for all $t\in[0,T]$.
\end{proposition}
\begin{proof}
    The first equation in~\eqref{eq:truncated-weak} is~\eqref{eq:u-G-weak} with $G=G_n(\Psi_n)$, so its drift lies in $L^2(0,T;(H^1_\O)^*)$. Proposition~\ref{cor:ito-psi-lip} with $\psi(\zeta)=(\zeta^-)^2$, $\psi'(\zeta)=-2\zeta^-$ and $\psi''=2\mathds 1_{(-\infty,0)}$ a.e.\ yields, as in the proof of Lemma~\ref{lem:v-linear-xi}(i),
    \begin{equation*}
        \norm{u_n^-(t)}_{L^2_\O}^2+2\int_0^t\norm{\nabla u_n^-}_{L^2_\O}^2\d s=\norm{u_0^-}_{L^2_\O}^2+4\gamma_1\int_0^t\norm{u_n^-}_{L^2_\O}^2\d s-2\int_0^t\theta_n\into u_n^+\nabla v_n\cdot\nabla u_n^-\d x\d s+M_t
    \end{equation*}
    with a continuous local martingale $M$, $M_0=0$. Since $\nabla u_n^-=-\mathds 1_{\{u_n<0\}}\nabla u_n$ a.e.\ and $u_n^+=0$ on $\{u_n<0\}$, we have $u_n^+\nabla u_n^-=0$ a.e., so the transport term vanishes. As $u_0\ge0$, for a localizing sequence $\rho_m\nearrow T$ of $M$ we get $\E\norm{u_n^-(t\wedge\rho_m)}_{L^2_\O}^2\le4\gamma_1\int_0^t\E\norm{u_n^-(s\wedge\rho_m)}_{L^2_\O}^2\d s$, and Gronwall's lemma and the continuity of $u_n$ in $L^2_\O$ yield the claim.
\end{proof}

\begin{proposition}\label{prop:v_n-nonneg}
    Under Assumption~\ref{ass:setting}, $\P$-a.s.\ $0\le v_n(t)\le\bar v(t)$ a.e.\ in $\O$ for all $t\in[0,T]$, where $\bar v$ is the solution of $\d\bar v=(\Delta\bar v+\gamma_2\bar v)\d t+\bar v\d\W_2$ with $\partial_\nu\bar v=0$ and $\bar v(0)=v_0$ from Lemma~\ref{lem:v-forcing}(v). In particular, $\bar v$ does not depend on $n$, and $\sup_{t\in[0,T]}\norm{\bar v(t)}_{L^\infty_\O}<\infty$ $\P$-a.s.
\end{proposition}
\begin{proof}
    Let $\xi_n:=\theta_n^{\Psi_n}u_n^+\ge0$, which is progressively measurable. Since $0\le\xi_n\le u_n^+$, we have $\int_0^T\norm{\xi_n}_{L^2_\O}^2\d t\le\int_0^T\norm{u_n}_{L^2_\O}^2\d t<\infty$ $\P$-a.s. Since $g_n(\Psi_n)=\xi_nv_n$, the second equation in~\eqref{eq:truncated-weak} is~\eqref{eq:v-xi-stoch-weak} with $\xi=\xi_n$, and $v_n$ has the regularity and integrability required in Lemma~\ref{lem:v-linear-xi}, because $\Psi_n\in\mathcal Z_T$. Lemma~\ref{lem:v-linear-xi}(i) gives $0\le v_n\le\bar v$, and the last claim is Lemma~\ref{lem:v-forcing}(v).
\end{proof}

Consequently $u_n^+=u_n$, and $\Psi_n$ satisfies~\eqref{eq:truncated-weak} with $u_n^+$ replaced by $u_n$.

\subsection{Step III: Consistency of the Truncated Solutions}
\label{subsec:step-3}

For $n\in\N$ let
\begin{equation*}
    \tau_n:=\inf\{t\in[0,T]:\norm{\Psi_n}_{\mathcal Y_t}\ge n\}\wedge T\qquad(\inf\emptyset:=T).
\end{equation*}
Since $t\mapsto\norm{\Psi_n}_{\mathcal Y_t}$ is continuous and adapted, $\tau_n$ is a stopping time. We have $\norm{\Psi_n}_{\mathcal Y_t}<n$ for $t<\tau_n$, hence $\theta_n^{\Psi_n}=1$ on $[0,\tau_n)$, and by Step~II the pair $\Psi_n$ satisfies the weak form~\eqref{eq:solution-weak} of the original system~\eqref{eq:ito-system} up to time $\tau_n$ (the time integrals over $[0,\tau_n]$ do not see the value of $\theta_n^{\Psi_n}$ at $\tau_n$). Moreover $\norm{\Psi_n}_{\mathcal Y_{\tau_n}}\le\max\{n,\norm{\Psi_n}_{\mathcal Y_0}\}$, where $\norm{\Psi_n}_{\mathcal Y_0}^2=\norm{u_0}_{L^2_\O}^2+\norm{v_0}_{H^1_\O}^2$.

\begin{lemma}\label{lem:consistency}
    Let $m\ge n$. Then $\P$-a.s.\ $\Psi_m=\Psi_n$ on $[0,\tau_n]$ and $\tau_n\le\tau_m$.
\end{lemma}
\begin{proof}
    Let $\sigma:=\inf\{t\in[0,T]:\norm{\Psi_m}_{\mathcal Y_t}\ge n\}\wedge T$. On $[0,\sigma)$ we have $\theta_m^{\Psi_m}=\theta_n^{\Psi_m}=1$, since $\psi_n=\psi_m=1$ on $[0,n]$. Here $G_m,g_m$ and $G_n,g_n$ denote the maps~\eqref{eq:G-truncated} at level $m$ and $n$, respectively. The difference $\delta:=\Psi_m-\Psi_n\in\mathcal Z_T$ satisfies~\eqref{eq:u-G-weak} and~\eqref{eq:v-g-weak} with zero initial values and forcings $G_m(\Psi_m)-G_n(\Psi_n)$ and $g_m(\Psi_m)-g_n(\Psi_n)$, which coincide with $G_n(\Psi_m)-G_n(\Psi_n)$ and $g_n(\Psi_m)-g_n(\Psi_n)$ on $[0,\sigma]$. Let $T_0=T/K$ be as in the proof of Proposition~\ref{prop:truncated-solution} (at level $n$) and $\sigma_k:=\sigma\wedge kT_0$. Assume $\delta=0$ on $[0,\sigma_{k-1}]$ (which is trivial for $k=1$). Then the forcings vanish on $[0,\sigma_{k-1}]$, and Lemma~\ref{lem:linear-difference} with the stopping time $\sigma_k$ and Lemma~\ref{lem:lipschitz-truncated}, applied pathwise with $t_0=\sigma_{k-1}(\omega)$ and $t=\sigma_k(\omega)$, give
    \begin{align*}
        \E\norm{\delta}_{\mathcal Y_{\sigma_k}}^2&\le C_0\,\E\int_{\sigma_{k-1}}^{\sigma_k}\Big(\norm{G_n(\Psi_m)-G_n(\Psi_n)}_{L^2_\O}^2+\norm{g_n(\Psi_m)-g_n(\Psi_n)}_{L^2_\O}^2\Big)\d s\\
        &\le C_0C(n)T_0^{1/2}\,\E\norm{\delta}_{\mathcal Y_{\sigma_k}}^2\le\f12\E\norm{\delta}_{\mathcal Y_{\sigma_k}}^2 .
    \end{align*}
    As $\E\norm{\delta}_{\mathcal Y_T}^2<\infty$, $\delta=0$ on $[0,\sigma_k]$. After $K$ steps, $\Psi_m=\Psi_n$ on $[0,\sigma]$. Hence $\norm{\Psi_n}_{\mathcal Y_t}=\norm{\Psi_m}_{\mathcal Y_t}$ for $t\le\sigma$, and $\tau_n$ and $\sigma$ are both the first time this common path reaches $n$ (or $T$), i.e.\ $\tau_n=\sigma$. Finally, $\sigma\le\tau_m$ because $n\le m$.
\end{proof}

By Lemma~\ref{lem:consistency}, $(\tau_n)_n$ is nondecreasing and the processes $\Psi_n$ are consistent on $[0,\tau_n]$. It remains to show that $\tau_n=T$ for large $n$ with probability close to one (Step~V). For this we need bounds which are uniform in $n$; they are provided by the Lyapunov functional of Step~IV.

\subsection{Step IV: A Lyapunov Estimate Adapted to Consumption}
\label{subsec:step-4}

In this subsection we want to bound the following functional in expectation
\begin{equation}\label{eq:step4-functional-f}
    \mathcal L(u,v)(t) := \into u\log u + 2\into|\nabla\sqrt{v}|^2.
\end{equation}
In the functional used in~\cite{HausenblasMukherjeeTran2022} for the production model, the entropy is complemented by a multiple of the cross term $-\into uv$ and by multiples of $\norm{\nabla v}_{L^2_\O}^2$ and $\norm{v}_{L^2_\O}^2$. Here these $v$-dependent terms are replaced by
\begin{equation*}
    2\into \abs{\nabla\sqrt{v}}^2 = \f12\into\frac{|\nabla v|^2}{v}.
\end{equation*}
This term is one half of the Fisher information $\into|\nabla v|^2/v$ of $v$, and $\mathcal L$ is the energy functional of the deterministic consumption system, see~\cite{Lankeit2023Survey}. We call it the Fisher information term. Additionally we introduce
\begin{equation*}
    \D(u,v)(t) := \into\frac{|\nabla u|^2}{u} + \into\frac{|\Delta v|^2}{v} + \into u\frac{|\nabla v|^2}{v},
\end{equation*}
where here and below integrands with vanishing denominator are set to $0$ (on $\{u=0\}$ we have $\nabla u=0$ a.e., and on $\{v=0\}$ we have $\nabla v=0$ and $\Delta v=0$ a.e., by~\cite[Lemma~7.7]{GilbargTrudinger2001} applied to $u$, $v$ and $\nabla v$), with the goal to show
\begin{equation*}
    \E\Big[\sup_{t\in[0,\tau_n]}\mathcal L(u_n,v_n)(t)\Big]+\E\Big[\int_0^{\tau_n}\D(u_n,v_n)(s)\d s\Big]\le C
\end{equation*}
for some constant $C>0$ independent of $n$. Here $\mathcal L(u,v)(t)$ and $\D(u,v)(t)$ denote the functionals evaluated at $(u(t),v(t))$.

Throughout this subsection $n\in\N$ is fixed, and we write $(u,v):=(u_n,v_n)$ and $\tau:=\tau_n$. By Steps~II and~III, $u\ge0$, $0\le v\le\bar v$, and on $[0,\tau]$ the pair $(u,v)$ satisfies~\eqref{eq:truncated-weak} with $\theta_n=1$ and $u^+=u$. In particular $u\in L^2(0,T;H^1_\O)$ and $v\in L^2(0,T;H^2_\O)$ with $\partial_\nu v=0$, which is enough regularity for It\^o's formula once the singularities of $\zeta\log \zeta$ and of $|w|^2/\zeta$ at $\zeta=0$ are removed. For $\eps\in(0,1]$ we therefore set $c_0:=|\O|/e$,
\begin{equation*}
    f_\eps(\zeta):=(\zeta+\eps)\log(\zeta+\eps)\ (\zeta\ge0),\quad \mathcal I_\eps(v):=\f12\into\frac{|\nabla v|^2}{v+\eps}\d x,\quad \mathcal L_\eps(u,v):=\into f_\eps(u)\d x+\mathcal I_\eps(v),
\end{equation*}
\begin{equation*}
    \D_\eps(u,v):=\into\frac{|\nabla u|^2}{u+\eps}\d x+\into(v+\eps)\big|D^2\log(v+\eps)\big|^2\d x+\into\frac{(v+2\eps)u|\nabla v|^2}{2(v+\eps)^2}\d x,
\end{equation*}
and let $\eps\to0$ at the end (Proposition~\ref{prop:step4-lyapunov}). Since $\zeta\log \zeta\ge-\f1e$, we have $\mathcal L_\eps+c_0\ge0$ and $\mathcal L+c_0\ge0$. As $\O$ is an interval, $\nabla$, $\Delta$ and $D^2$ reduce to $\partial_x$, $\partial_x^2$ and $\partial_x^2$; we keep the multi-dimensional notation.

\begin{lemma}\label{lem:step4-u}
    For every $\eps\in(0,1]$, $\P$-a.s.\ for all $t\in[0,T]$,
    \begin{align*}
        \into f_\eps(u(t\wedge\tau))\d x&=\into f_\eps(u_0)\d x+\sum_{k\in\Z}\int_0^{t\wedge\tau}\mu_k^\eps\d\beta_k\\
        &\quad+\int_0^{t\wedge\tau}\!\!\into\Big[-\frac{|\nabla u|^2}{u+\eps}+\frac{u\nabla u\cdot\nabla v}{u+\eps}+\gamma_1u\big(\log(u+\eps)+1\big)+\gamma_1\frac{u^2}{u+\eps}\Big]\d x\d s,
    \end{align*}
    where $\mu_k^\eps:=\into u\big(\log(u+\eps)+1\big)e_k^{(\delta_1)}\d x$.
\end{lemma}
\begin{proof}
    We extend $f_\eps$ to $\R$ by $f_\eps(\zeta):=f_\eps(0)+f_\eps'(0)\zeta+\f{\zeta^2}{2\eps}$ for $\zeta<0$; then $f_\eps\in C^2(\R)$ with $0<f_\eps''\le\f1\eps$, so $f_\eps'$ is Lipschitz continuous. Thus \ref{S1}--\ref{S3} hold with $w:=u$, $w_0:=u_0$, $F:=\Delta u+\gamma_1u-\divv(\theta_nu^+\nabla v)\in L^2(0,T;(H^1_\O)^*)$ (cf.\ Proposition~\ref{prop:truncated-solution}) and $G:=B_1(u)$, where $\norm{G}_{L_2(\H,L^2_\O)}^2=2\gamma_1\norm{u}_{L^2_\O}^2$ by~\eqref{eq:gamma-identity}. Proposition~\ref{cor:ito-psi-lip} with $\psi=f_\eps$ yields~\eqref{eq:ito-psi} for $w=u$, i.e.\ It\^o's formula for $\into f_\eps(u(t))\d x$. Since $u\ge0$, we have $f_\eps'(u)=\log(u+\eps)+1$, $\nabla f_\eps'(u)=\frac{\nabla u}{u+\eps}$ and $f_\eps''(u)=\frac1{u+\eps}$, hence
    \begin{align*}
        \langle F,f_\eps'(u)\rangle_{V^*,V}&=\into\Big[-\frac{|\nabla u|^2}{u+\eps}+\theta_n\frac{u\nabla u\cdot\nabla v}{u+\eps}+\gamma_1u\big(\log(u+\eps)+1\big)\Big]\d x,\\
        \f12\sum_{k\in\Z}\into f_\eps''(u)\big(ue_k^{(\delta_1)}\big)^2\d x&=\gamma_1\into\frac{u^2}{u+\eps}\d x
    \end{align*}
    by~\eqref{eq:gamma-identity}, and the stochastic integral in~\eqref{eq:ito-psi} equals $\sum_k\int_0^t\mu_k^\eps\d\beta_k$. Evaluating at $t\wedge\tau$ and using $\theta_n=1$ on $[0,\tau)$ yields the claim.
\end{proof}

For the Fisher information term we need an It\^o formula for a functional which depends on $\nabla v$. We formulate it for a general process $w$ driven by $\W_2$.

\begin{lemma}\label{lem:step4-ito-fisher}
    Let $w\ge0$ be a progressively measurable process such that $\P$-a.s.\ $w\in C([0,T];H^1_\O)$ and $w\in L^2(0,T;H^2_\O)$ with $\partial_\nu w=0$ on $\pO$ for a.e.\ $t$, and let $b\colon\Om\times[0,T]\to L^2_\O$ be progressively measurable with $\int_0^T\norm{b}_{L^2_\O}^2\d t<\infty$ $\P$-a.s., such that $\P$-a.s.\ for all $t\in[0,T]$, as an identity in $L^2_\O$,
    \begin{equation}\label{eq:step4-w-equation}
        w(t)=w(0)+\int_0^tb\d s+\sum_{k\in\Z}\int_0^tw\,e_k^{(\delta_2)}\d\beta_k^{(2)} .
    \end{equation}
    Then for every $\eps\in(0,1]$, $\P$-a.s.\ for all $t\in[0,T]$,
    \begin{equation}\label{eq:step4-ito-fisher}
        \begin{aligned}
        \mathcal I_\eps(w(t))&=\mathcal I_\eps(w(0))+\int_0^t\!\!\into P_\eps(w)\,b\d x\d s+\sum_{k\in\Z}\int_0^tm_k^\eps(w)\d\beta_k^{(2)}\\
        &\quad+\int_0^t\Big(\gamma_2\eps^2\into\frac{|\nabla w|^2}{(w+\eps)^3}\d x+\gamma_2'\into\frac{w^2}{w+\eps}\d x\Big)\d s,
        \end{aligned}
    \end{equation}
    where
    \begin{equation*}
        P_\eps(w):=\frac{|\nabla w|^2}{2(w+\eps)^2}-\frac{\Delta w}{w+\eps},\qquad m_k^\eps(w):=\into\frac{(w+2\eps)|\nabla w|^2}{2(w+\eps)^2}e_k^{(\delta_2)}\d x+\into\frac{w\,\nabla w\cdot\nabla e_k^{(\delta_2)}}{w+\eps}\d x .
    \end{equation*}
\end{lemma}
\begin{proof}
    Fix $\eps\in(0,1]$. Let $\rho\in C^\infty(\R)$ with $\rho(\zeta)=\zeta$ for $\zeta\ge0$, $\rho\ge-\f\eps2$ and $\rho',\rho''$ bounded, let $h:=1/(\rho+\eps)$, and define $J(y):=\f12\into h(y)|\nabla y|^2\d x$ for $y\in H^1_\O$. Since $H^1_\O\hookrightarrow C(\bar\O)$ and $h,h',h''$ are bounded and uniformly continuous on bounded intervals, $J\in C^2(H^1_\O;\R)$ with
    \begin{align*}
        DJ(y)[k]&=\into h(y)\nabla y\cdot\nabla k\d x+\f12\into h'(y)|\nabla y|^2k\d x,\\
        D^2J(y)[k,k]&=\into h(y)|\nabla k|^2\d x+2\into h'(y)k\nabla y\cdot\nabla k\d x+\f12\into h''(y)|\nabla y|^2k^2\d x,
    \end{align*}
    $J$, $DJ$ and $D^2J$ are bounded and uniformly continuous on bounded subsets of $H^1_\O$ (by Taylor's formula for $h$, $\norm{y}_{L^\infty_\O}\le C_E\norm{y}_{H^1_\O}$ and H\"older's inequality for the gradient terms), and $J(y)=\mathcal I_\eps(y)$ for $y\ge0$.

    For $\delta\in(0,1]$ let $Y_\delta:=(I-\delta\Delta)^{-1}$ be the resolvent of the Neumann Laplacian (so that $\Delta Y_\delta=(Y_\delta-I)/\delta$ is the Yosida approximation of $\Delta$). $Y_\delta$ maps non-negative functions to non-negative functions (test $y-\delta\Delta y=f$ with $y^-$), it is a contraction on $L^2_\O$, on $H^1_\O$ and on $V_2:=\{y\in H^2_\O:\partial_\nu y=0\text{ on }\pO\}$ (with the norm $\norm{\cdot}_{H^2_\O}$, as it commutes with $\Delta$), it maps $L^2_\O$ into $V_2$, and $Y_\delta y\to y$ as $\delta\to0$ in $L^2_\O$, $H^1_\O$ resp.\ $H^2_\O$ for $y$ in $L^2_\O$, $H^1_\O$ resp.\ $V_2$. Indeed, in the eigenbasis $(\varphi_j)$ of Remark~\ref{rem:neumann-basis}, $Y_\delta$ multiplies the $j$-th coefficient by $(1+\delta\mu_j)^{-1}\in(0,1]$, which tends to $1$ as $\delta\to0$, and the norms of $L^2_\O$, $H^1_\O$ and $V_2$ are weighted $\ell^2$-norms of the coefficients, so these properties follow by dominated convergence. Applying $Y_\delta$ to~\eqref{eq:step4-w-equation} shows that $w^\delta:=Y_\delta w\ge0$ satisfies, as an identity in $H^1_\O$,
    \begin{equation*}
        w^\delta(t)=Y_\delta w(0)+\int_0^tY_\delta b\d s+\sum_{k\in\Z}\int_0^tY_\delta\big(we_k^{(\delta_2)}\big)\d\beta_k^{(2)},
    \end{equation*}
    where $Y_\delta b\in L^2(0,T;V_2)\subset L^1(0,T;H^1_\O)$ $\P$-a.s.\ and $\sum_k\norm{Y_\delta(we_k^{(\delta_2)})}_{H^1_\O}^2\le\sum_k\norm{we_k^{(\delta_2)}}_{H^1_\O}^2=2\gamma_2\norm{w}_{H^1_\O}^2+2\gamma_2'\norm{w}_{L^2_\O}^2$ (cf.\ Step~2 of the proof of Lemma~\ref{lem:v-forcing}). It\^o's formula (Theorem~\ref{thm:ito} in $H=H^1_\O$) gives $\P$-a.s.\ for all $t$
    \begin{equation}\label{eq:step4-ito-delta}
        \begin{aligned}
        J(w^\delta(t))&=J(Y_\delta w(0))+\int_0^tDJ(w^\delta)[Y_\delta b]\d s+\sum_{k\in\Z}\int_0^tDJ(w^\delta)\big[\ell_k^\delta\big]\d\beta_k^{(2)}\\
        &\quad+\f12\sum_{k\in\Z}\int_0^tD^2J(w^\delta)\big[\ell_k^\delta,\ell_k^\delta\big]\d s,
        \end{aligned}
    \end{equation}
    with $\ell_k:=we_k^{(\delta_2)}$ and $\ell_k^\delta:=Y_\delta \ell_k$. As $w^\delta\ge0$ and $w^\delta\in V_2$, integration by parts (without boundary terms, since $\partial_\nu w^\delta=0$) gives $DJ(w^\delta)[y]=\into P_\eps(w^\delta)y\d x$ for $y\in H^1_\O$.

    We let $\delta\to0$ in~\eqref{eq:step4-ito-delta}, for fixed $\omega$ outside a null set. Since $w([0,T])$ is compact in $H^1_\O$ and $\norm{Y_\delta}_{L(H^1_\O)}\le1$, we have $\sup_t\norm{w^\delta(t)-w(t)}_{H^1_\O}\to0$; in particular the left-hand side and the first term on the right converge to $\mathcal I_\eps(w(t))$ and $\mathcal I_\eps(w(0))$. By dominated convergence in time, $\Delta w^\delta=Y_\delta\Delta w\to\Delta w$ and $Y_\delta b\to b$ in $L^2(0,T;L^2_\O)$. By~Remark~\ref{rem:agmon} applied to $\nabla w^\delta$ and $\nabla w$, $\norm{\nabla w^\delta}_{L^\infty_\O}^2+\norm{\nabla w}_{L^\infty_\O}^2\le2C_E^2\norm{w}_{H^1_\O}\norm{w}_{H^2_\O}$, whence $\big\||\nabla w^\delta|^2-|\nabla w|^2\big\|_{L^2_\O}\le\norm{\nabla(w^\delta-w)}_{L^2_\O}\big(\norm{\nabla w^\delta}_{L^\infty_\O}+\norm{\nabla w}_{L^\infty_\O}\big)\to0$ in $L^2(0,T)$. Together with $w^\delta\to w$ uniformly on $[0,T]\times\bar\O$ this gives $P_\eps(w^\delta)\to P_\eps(w)$ in $L^2(0,T;L^2_\O)$, so the second term converges to $\int_0^t\into P_\eps(w)b$, uniformly in $t$. For the remaining terms, $DJ$ and $D^2J$ are bounded and uniformly continuous on bounded subsets of $H^1_\O$, and $\sum_k\norm{\ell_k^\delta-\ell_k}_{H^1_\O}^2\to0$ for every $t$ by dominated convergence in $k$ (with majorant $4\norm{\ell_k}_{H^1_\O}^2$). Hence, by dominated convergence in time,
    \begin{gather*}
        \int_0^T\sum_{k\in\Z}\big|DJ(w^\delta)[\ell_k^\delta]-DJ(w)[\ell_k]\big|^2\d s\to0,\\
        \int_0^T\Big|\sum_{k\in\Z}\big(D^2J(w^\delta)[\ell_k^\delta,\ell_k^\delta]-D^2J(w)[\ell_k,\ell_k]\big)\Big|\d s\to0 .
    \end{gather*}
    The first convergence implies that the stochastic integrals converge in probability, uniformly in $t$ (by Lemma~\ref{lem:bdg} after localization). Along a subsequence $\delta_j\to0$, all terms converge $\P$-a.s.\ uniformly in $t$, and
    \begin{equation*}
        \mathcal I_\eps(w(t))=\mathcal I_\eps(w(0))+\int_0^t\!\!\into P_\eps(w)b\d x\d s+\sum_{k\in\Z}\int_0^tDJ(w)[\ell_k]\d\beta_k^{(2)}+\f12\sum_{k\in\Z}\int_0^tD^2J(w)[\ell_k,\ell_k]\d s .
    \end{equation*}
    It remains to compute the integrands. With $z:=w+\eps$, $h(w)=\f1z$, $h'(w)=-\f1{z^2}$, $h''(w)=\f2{z^3}$ and $\nabla \ell_k=e_k^{(\delta_2)}\nabla w+w\nabla e_k^{(\delta_2)}$,
    \begin{align*}
        DJ(w)[\ell_k]&=\into\frac{e_k^{(\delta_2)}|\nabla w|^2+w\nabla w\cdot\nabla e_k^{(\delta_2)}}{z}\d x-\into\frac{w|\nabla w|^2e_k^{(\delta_2)}}{2z^2}\d x\\
        &=m_k^\eps(w),
    \end{align*}
    since $\f1z-\f w{2z^2}=\frac{w+2\eps}{2z^2}$, and
    \begin{equation*}
        D^2J(w)[\ell_k,\ell_k]=\into\frac{\big|z\nabla \ell_k-\ell_k\nabla w\big|^2}{z^3}\d x=\into\frac{\big|\eps e_k^{(\delta_2)}\nabla w+zw\nabla e_k^{(\delta_2)}\big|^2}{z^3}\d x .
    \end{equation*}
    Expanding the square and summing over $k$ with~\eqref{eq:noise-identities} gives
    \begin{equation*}
        \f12\sum_{k\in\Z}D^2J(w)[\ell_k,\ell_k]=\gamma_2\eps^2\into\frac{|\nabla w|^2}{z^3}\d x+\gamma_2'\into\frac{w^2}{z}\d x,
    \end{equation*}
    which proves~\eqref{eq:step4-ito-fisher}.
\end{proof}

\begin{lemma}\label{lem:step4-v}
    Let $\eps\in(0,1]$, $w\in H^2_\O$ with $w\ge0$ and $\partial_\nu w=0$ on $\pO$, and $u\in H^1_\O$. Then, with $P_\eps$ as in Lemma~\ref{lem:step4-ito-fisher},
    \begin{align*}
        \text{(i)}&&\into P_\eps(w)\Delta w\d x&=-\into (w+\eps)\big|D^2\log(w+\eps)\big|^2\d x,\\
        \text{(ii)}&&\into P_\eps(w)\,uw\d x&=\into\frac{(w+2\eps)u|\nabla w|^2}{2(w+\eps)^2}\d x+\into\nabla u\cdot\nabla w\d x-\eps\into\frac{\nabla u\cdot\nabla w}{w+\eps}\d x .
    \end{align*}
    In particular, (ii) with $u\equiv1$ gives $\into P_\eps(w)w\d x=\into\frac{(w+2\eps)|\nabla w|^2}{2(w+\eps)^2}\d x$.
\end{lemma}
\begin{proof}
    Let $z:=w+\eps$. Note that $z\in H^2_\O$, $z\ge\eps$ and $\nabla z=\nabla w=0$ on $\pO$, so all integrals below are finite and no boundary terms occur; recall that $\Delta=D^2$, as $d=1$. (i) A direct computation with $D^2\log z=\frac{\Delta z}z-\frac{|\nabla z|^2}{z^2}$ shows
    \begin{equation*}
        P_\eps(w)\Delta z+z\big|D^2\log z\big|^2=-\f32\frac{|\nabla z|^2\Delta z}{z^2}+\frac{|\nabla z|^4}{z^3}=-\f12\divv\Big(\frac{|\nabla z|^2\nabla z}{z^2}\Big),
    \end{equation*}
    and integration over $\O$ gives (i), since $\Delta w=\Delta z$. (ii) Integration by parts and $\f wz=1-\f\eps z$, $\f1z-\f w{z^2}=\f\eps{z^2}$ give
    \begin{align*}
        -\into\frac{\Delta z}{z}uw\d x&=\into\nabla z\cdot\nabla\Big(\frac{uw}{z}\Big)\d x=\into\frac{w\,\nabla u\cdot\nabla w}{z}\d x+\into u|\nabla w|^2\Big(\frac1z-\frac w{z^2}\Big)\d x\\
        &=\into\nabla u\cdot\nabla w\d x-\eps\into\frac{\nabla u\cdot\nabla w}z\d x+\eps\into\frac{u|\nabla w|^2}{z^2}\d x .
    \end{align*}
    Adding $\into\frac{|\nabla w|^2}{2z^2}uw\d x$ and using $\f\eps{z^2}+\frac w{2z^2}=\frac{w+2\eps}{2z^2}$ gives (ii).
\end{proof}

\begin{lemma}\label{lem:step4-winkler}
    Let $z\in H^2_\O$ with $z\ge\eps>0$ and $\partial_\nu z=0$ on $\pO$. Then
    \begin{equation*}
        \into\frac{|\nabla z|^4}{z^3}\d x\le9\into z|D^2\log z|^2\d x\qquad\text{and}\qquad\into\frac{|\Delta z|^2}{z}\d x\le20\into z|D^2\log z|^2\d x .
    \end{equation*}
\end{lemma}
\begin{proof}
    The first inequality is proved in~\cite[Lemma~3.3]{Winkler2012} for $n\ge2$ and stated in~\cite[(2.4)]{Lankeit2023Survey} for smooth bounded domains in any dimension. For completeness we include the short proof of both inequalities in the one-dimensional case. With $\frac{\Delta z}{z}=D^2\log z+\frac{|\nabla z|^2}{z^2}$ (recall $\Delta=D^2$, as $d=1$) we have
    \begin{equation*}
        \divv\Big(\frac{|\nabla z|^2\nabla z}{z^2}\Big)=3\frac{|\nabla z|^2\Delta z}{z^2}-2\frac{|\nabla z|^4}{z^3}=3\frac{|\nabla z|^2}{z}D^2\log z+\frac{|\nabla z|^4}{z^3}.
    \end{equation*}
    Integrating over $\O$ (the boundary terms vanish, as $\nabla z=0$ on $\pO$) and using the Cauchy--Schwarz inequality,
    \begin{equation*}
        \into\frac{|\nabla z|^4}{z^3}\d x=-3\into\frac{|\nabla z|^2}{z^{3/2}}\,z^{1/2}D^2\log z\d x\le3\Big(\into\frac{|\nabla z|^4}{z^3}\d x\Big)^{1/2}\Big(\into z|D^2\log z|^2\d x\Big)^{1/2},
    \end{equation*}
    which is the first claim. The second follows from $\frac{|\Delta z|^2}{z}=z\big(D^2\log z+\frac{|\nabla z|^2}{z^2}\big)^2\le2z|D^2\log z|^2+2\frac{|\nabla z|^4}{z^3}$.
\end{proof}

\begin{corollary}\label{cor:step4-f}
    For every $\eps\in(0,1]$, $\P$-a.s.\ for all $t\in[0,T]$,
    \begin{equation}\label{eq:step4-identity}
        \mathcal L_\eps(u,v)(t\wedge\tau)+\int_0^{t\wedge\tau}\D_\eps(u,v)\d s=\mathcal L_\eps(u_0,v_0)+\int_0^{t\wedge\tau}\big(\mathcal B_\eps+\mathcal R_\eps\big)\d s+\mathcal M_\eps(t\wedge\tau),
    \end{equation}
    where $\mathcal M_\eps(t):=\sum_k\int_0^t\mu_k^\eps\d\beta_k+\sum_k\int_0^tm_k^\eps(v)\d\beta_k^{(2)}$, with $\mu_k^\eps$ from Lemma~\ref{lem:step4-u} and $m_k^\eps$ from Lemma~\ref{lem:step4-ito-fisher}, is a continuous local martingale and
    \begin{align*}
        \mathcal B_\eps&:=\gamma_1\into u\big(\log(u+\eps)+1\big)\d x+\gamma_1\into\frac{u^2}{u+\eps}\d x+\gamma_2\into\frac{(v+2\eps)|\nabla v|^2}{2(v+\eps)^2}\d x\\
        &\quad+\gamma_2\eps^2\into\frac{|\nabla v|^2}{(v+\eps)^3}\d x+\gamma_2'\into\frac{v^2}{v+\eps}\d x,\\
        \mathcal R_\eps&:=\eps\into\nabla u\cdot\nabla v\Big(\frac1{v+\eps}-\frac1{u+\eps}\Big)\d x .
    \end{align*}
    Moreover, with $C_1:=3\gamma_1(1+|\O|)+4\gamma_2$,
    \begin{equation}\label{eq:step4-B}
        \mathcal B_\eps\le C_1\big(\mathcal L_\eps(u,v)+c_0+1\big)+\gamma_2'\into v\d x .
    \end{equation}
\end{corollary}
\begin{proof}
    By~\eqref{eq:truncated-weak} and $v\in L^2(0,T;H^2_\O)$ with $\partial_\nu v=0$, $\into v(t)\varphi=\into v_0\varphi+\int_0^t\into b\varphi\d x\d s+\int_0^t\into v\varphi\d\W_2$ for $\varphi\in H^1_\O$, with $b:=\Delta v+\gamma_2v-\theta_nuv$ and here $\norm{uv}_{L^2_\O}\le\norm{u}_{L^2_\O}\norm{v}_{L^\infty_\O}$ shows $b\in L^2(0,T;L^2_\O)$ $\P$-a.s. Both sides are continuous in $\varphi$ with respect to the $L^2_\O$-norm (the stochastic integral in probability), so the identity extends to all $\varphi\in L^2_\O$, i.e.~\eqref{eq:step4-w-equation} holds for $w=v$. Lemma~\ref{lem:step4-ito-fisher} with $w=v$, evaluated at $t\wedge\tau$, and Lemma~\ref{lem:step4-v} with $w=v(s)$, $u=u(s)$ and $\theta_n=1$ on $[0,\tau)$ give
    \begin{align*}
        \into P_\eps(v)b\d x&=-\into(v+\eps)|D^2\log(v+\eps)|^2\d x+\gamma_2\into\frac{(v+2\eps)|\nabla v|^2}{2(v+\eps)^2}\d x\\
        &\quad-\into\frac{(v+2\eps)u|\nabla v|^2}{2(v+\eps)^2}\d x-\into\nabla u\cdot\nabla v\d x+\eps\into\frac{\nabla u\cdot\nabla v}{v+\eps}\d x .
    \end{align*}
    Adding Lemma~\ref{lem:step4-u} and using $\frac{u}{u+\eps}=1-\frac\eps{u+\eps}$, the terms $\pm\into\nabla u\cdot\nabla v$ cancel and what remains of the cross terms is $\mathcal R_\eps$. This proves~\eqref{eq:step4-identity}.

    For~\eqref{eq:step4-B} we use $f_\eps\ge-\f1e$ and $\mathcal I_\eps\ge0$, so that $\into f_\eps(u)\le\mathcal L_\eps(u,v)$ and $\mathcal I_\eps(v)\le\mathcal L_\eps(u,v)+c_0$. Since $\zeta\le \zeta\log \zeta+1$ for $\zeta\ge0$ (applied to $\zeta=u+\eps$) and $u\log(u+\eps)\le f_\eps(u)+\f1e$, we have $\into u\le\into f_\eps(u)+|\O|$ and $\into u\log(u+\eps)\le\into f_\eps(u)+c_0$; moreover $\frac{u^2}{u+\eps}\le u$. For the $v$-terms, $\frac{v+2\eps}{2(v+\eps)^2}\le\frac1{v+\eps}$, $\frac{\eps^2}{(v+\eps)^3}\le\frac1{v+\eps}$ and $\frac{v^2}{v+\eps}\le v$. Hence $\mathcal B_\eps\le3\gamma_1\big(\mathcal L_\eps+c_0+|\O|\big)+4\gamma_2\big(\mathcal L_\eps+c_0\big)+\gamma_2'\into v$, which implies~\eqref{eq:step4-B}.
\end{proof}

\begin{lemma}\label{lem:step4-stochastic-integral}
    There is a constant $C_2=C_2(\gamma_1,\gamma_2,\gamma_2',|\O|)$ such that for all $\eps\in(0,1]$, $\P$-a.s.\ for a.e.\ $s\in[0,T]$,
    \begin{equation*}
        \sum_{k\in\Z}|\mu_k^\eps|^2+\sum_{k\in\Z}|m_k^\eps(v)|^2\le C_2\Big(\mathcal L_\eps(u,v)+c_0+1+\into v\d x\Big)^2 .
    \end{equation*}
    Consequently, by Lemma~\ref{lem:bdg}, for every $p\in[1,\infty)$ and every stopping time $\sigma\le\tau$,
    \begin{equation*}
        \E\Big[\sup_{t\in[0,\sigma]}|\mathcal M_\eps(t)|^p\Big]\le2^pC_{\mathrm{BDG},p}C_2^{p/2}\,\E\Big[\Big(\int_0^\sigma\Big(\mathcal L_\eps(u,v)+c_0+1+\into v\d x\Big)^2\d s\Big)^{p/2}\Big].
    \end{equation*}
\end{lemma}
\begin{proof}
    We use~\eqref{eq:noise-sup}. As in the proof of Corollary~\ref{cor:step4-f}, $\into u|\log(u+\eps)|\d x\le\into f_\eps(u)\d x+2c_0$ (split $\O$ into $\{u+\eps\ge1\}$ and $\{u+\eps<1\}$, where $(u+\eps)|\log(u+\eps)|\le\f1e$) and $\into u\le\into f_\eps(u)+|\O|$, so $|\mu_k^\eps|\le\norm{e_k^{(\delta_1)}}_{L^\infty_\O}\big(2\mathcal L_\eps(u,v)+2c_0+|\O|\big)$. For $m_k^\eps$ we use $\frac{v+2\eps}{2(v+\eps)^2}\le\frac1{v+\eps}$, $\frac v{v+\eps}\le1$ and $\into|\nabla v|\le\big(2\mathcal I_\eps(v)\big)^{1/2}\big(\into(v+\eps)\big)^{1/2}\le\mathcal I_\eps(v)+\f12\into v+\f12|\O|$, so that $|m_k^\eps(v)|\le\big(\norm{e_k^{(\delta_2)}}_{L^\infty_\O}+\norm{\nabla e_k^{(\delta_2)}}_{L^\infty_\O}\big)\big(2\mathcal I_\eps(v)+\into v+|\O|\big)$. Squaring, summing over $k$ with~\eqref{eq:noise-sup} and using $\mathcal I_\eps(v)\le\mathcal L_\eps(u,v)+c_0$ proves the first claim. The second follows by applying Lemma~\ref{lem:bdg} to both sums of stochastic integrals and using $|a+b|^p\le2^{p-1}(|a|^p+|b|^p)$.
\end{proof}

\begin{lemma}\label{lem:step4-f-inequality}
    There is a constant $C_3=C_3(T,|\O|,\gamma_1,\gamma_2,\gamma_2')$, independent of $n$ and $\eps$, such that for all $\eps\in(0,1]$
    \begin{align*}
        &\E\Big[\sup_{t\in[0,\tau]}\big(\mathcal L_\eps(u,v)(t)+c_0\big)\Big]+\E\Big[\int_0^\tau\D_\eps(u,v)\d s\Big]\\
        &\qquad\le C_3\Big(\E\big[\mathcal L_\eps(u_0,v_0)+c_0\big]+1+\E\Big[\sup_{t\in[0,T]}\norm{\bar v(t)}_{L^2_\O}\Big]+\E\Big[\int_0^\tau|\mathcal R_\eps|\d s\Big]\Big).
    \end{align*}
    Moreover, $\E\int_0^\tau|\mathcal R_\eps|\d s\to0$ as $\eps\to0$ (for fixed $n$).
\end{lemma}
\begin{proof}
    Let $X(t):=\sup_{s\in[0,t\wedge\tau]}\big(\mathcal L_\eps(u,v)(s)+c_0\big)\ge0$ and $\Lambda:=|\O|^{1/2}\sup_{t\in[0,T]}\norm{\bar v(t)}_{L^2_\O}$, so that $\into v\le\Lambda$ by $0\le v\le\bar v$. First, $X(T)$ is integrable: since $f_\eps(\zeta)\le(\zeta+1)^2$ for $\zeta\ge0$ and $\mathcal I_\eps(v)\le\f1{2\eps}\norm{\nabla v}_{L^2_\O}^2$, we have $X(T)\le c_0+2|\O|+\big(2+\f1{2\eps}\big)\norm{\Psi_n}_{\mathcal Y_\tau}^2$, and $\norm{\Psi_n}_{\mathcal Y_\tau}\le\max\{n,\norm{\Psi_n}_{\mathcal Y_0}\}$ with $\E\norm{\Psi_n}_{\mathcal Y_0}^2=\E\norm{u_0}_{L^2_\O}^2+\E\norm{v_0}_{H^1_\O}^2<\infty$.

    By~\eqref{eq:step4-identity}, $\D_\eps\ge0$ and~\eqref{eq:step4-B}, for all $t\in[0,T]$
    \begin{equation}\label{eq:step4-X}
        X(t)\le\mathcal L_\eps(u_0,v_0)+c_0+C_1\int_0^t\big(X(s)+1\big)\d s+\gamma_2'T\Lambda+\int_0^\tau|\mathcal R_\eps|\d s+\sup_{s\in[0,t]}\big|\mathcal M_\eps(s\wedge\tau)\big| .
    \end{equation}
    For $s\le t\wedge\tau$ we have $\mathcal L_\eps(u,v)(s)+c_0+1+\into v\le\min\{X(t),X(s)\}+1+\Lambda$, so Lemma~\ref{lem:step4-stochastic-integral} with $p=1$ and Young's inequality give
    \begin{align*}
        \E\sup_{s\in[0,t]}\big|\mathcal M_\eps(s\wedge\tau)\big|&\le C\,\E\Big[\big(X(t)+1+\Lambda\big)^{\f12}\Big(\int_0^t\big(X(s)+1+\Lambda\big)\d s\Big)^{\f12}\Big]\\
        &\le\f12\E X(t)+C\int_0^t\E X(s)\d s+C(1+\E\Lambda).
    \end{align*}
    Taking expectations in~\eqref{eq:step4-X}, absorbing $\f12\E X(t)<\infty$ and applying Gronwall's lemma yields the bound for $\E X(T)$. Next,~\eqref{eq:step4-identity} at $t=T$ and $-\mathcal L_\eps\le c_0$ give $\int_0^\tau\D_\eps\d s\le\mathcal L_\eps(u_0,v_0)+c_0+\int_0^\tau(\mathcal B_\eps+|\mathcal R_\eps|)\d s+\mathcal M_\eps(\tau)$. Since $\E\sup_t|\mathcal M_\eps(t\wedge\tau)|<\infty$ by the above, $\mathcal M_\eps(\cdot\wedge\tau)$ is a martingale and $\E\mathcal M_\eps(\tau)=0$. Together with~\eqref{eq:step4-B} and the bound for $\E X(T)$ this gives the bound for $\E\int_0^\tau\D_\eps\d s$. Finally, $\E\Lambda\le|\O|^{1/2}\big(\E\sup_t\norm{\bar v(t)}_{L^2_\O}^2\big)^{1/2}$ is finite by Lemma~\ref{lem:v-linear-xi}(ii) with $\xi=0$.

    For the last claim note that $|\mathcal R_\eps|\le\into|\nabla u||\nabla v|\big(\frac\eps{v+\eps}+\frac\eps{u+\eps}\big)\d x$. As $\eps\to0$, $\frac\eps{v+\eps}\to\mathds 1_{\{v=0\}}$ and $\frac\eps{u+\eps}\to\mathds 1_{\{u=0\}}$ pointwise, while $\nabla v=0$ a.e.\ on $\{v=0\}$ and $\nabla u=0$ a.e.\ on $\{u=0\}$, so the integrand tends to $0$ a.e.\ in $\Om\times[0,\tau]\times\O$. It is dominated by $2|\nabla u||\nabla v|$, and $\int_0^\tau\into|\nabla u||\nabla v|\d x\d s\le T^{1/2}\norm{\Psi_n}_{\mathcal Y_\tau}^2$ is integrable. Dominated convergence yields the claim.
\end{proof}

\begin{proposition}\label{prop:step4-lyapunov}
    Let Assumption~\ref{ass:setting} hold.
    \begin{itemize}
        \item[(i)] There is a constant $C=C(T,|\O|,\gamma_1,\gamma_2,\gamma_2',\E\norm{v_0}_{L^2_\O}^2,\E[\mathcal L(u_0,v_0)])$ such that for every $n\in\N$
        \begin{equation*}
            \E\Big[\sup_{t\in[0,\tau_n]}\big(\mathcal L(u_n,v_n)(t)+c_0\big)\Big]+\E\Big[\int_0^{\tau_n}\D(u_n,v_n)\d s\Big]\le C .
        \end{equation*}
        \item[(ii)] If moreover $\E\big[(\mathcal L(u_0,v_0)+c_0)^p\big]<\infty$ and $\E\norm{v_0}_{L^2_\O}^p<\infty$ for some $p\in(1,\infty)$, then there is a constant $C_p=C_p\big(p,T,|\O|,\gamma_1,\gamma_2,\gamma_2',\E[(\mathcal L(u_0,v_0)+c_0)^p],\E\norm{v_0}_{L^2_\O}^{\max\{2,p\}}\big)$ such that for every $n\in\N$
        \begin{equation*}
            \E\Big[\sup_{t\in[0,\tau_n]}\big(\mathcal L(u_n,v_n)(t)+c_0\big)^p\Big]+\E\Big[\Big(\int_0^{\tau_n}\D(u_n,v_n)\d s\Big)^p\Big]\le C_p .
        \end{equation*}
    \end{itemize}
\end{proposition}
\begin{proof}
    (i) We let $\eps\to0$ in Lemma~\ref{lem:step4-f-inequality}. For $\zeta\ge0$ and $\eps\in(0,1]$, $|f_\eps(\zeta)-\zeta\log \zeta|=\big|\int_{\zeta}^{\zeta+\eps}(\log s+1)\d s\big|\le\eps\big(3+|\log\eps|+\zeta\big)$, hence
    \begin{equation*}
        \sup_{t\le\tau}\Big|\into f_\eps(u(t))\d x-\into u(t)\log u(t)\d x\Big|\le\eps\big(3+|\log\eps|\big)|\O|+\eps|\O|^{1/2}\sup_{t\le\tau}\norm{u(t)}_{L^2_\O}\to0 .
    \end{equation*}
    Moreover, $\mathcal I_\eps(v(t))\nearrow2\into|\nabla\sqrt{v(t)}|^2$ as $\eps\searrow0$ by monotone convergence, for every $t$, so $\sup_{t\le\tau}(\mathcal L_\eps+c_0)\to\sup_{t\le\tau}(\mathcal L+c_0)$ (by the uniform convergence of the entropy part shown above, it suffices to consider $\sup_{t\le\tau}\big(\into u\log u\d x+\mathcal I_\eps(v)+c_0\big)$, the supremum over $t$ of a family which is nondecreasing as $\eps\searrow0$, and such suprema commute with the limit). By Lemma~\ref{lem:step4-winkler} applied to $z=v+\eps$ (note $\Delta z=\Delta v$) and $\frac{v+2\eps}{2(v+\eps)^2}\ge\frac1{2(v+\eps)}$,
    \begin{equation*}
        \D_\eps(u,v)\ge\into\frac{|\nabla u|^2}{u+\eps}+\f1{20}\into\frac{|\Delta v|^2}{v+\eps}+\f12\into\frac{u|\nabla v|^2}{v+\eps},
    \end{equation*}
    and as $\eps\searrow0$ the right-hand side increases to $\into\frac{|\nabla u|^2}{u}+\f1{20}\into\frac{|\Delta v|^2}{v}+\f12\into\frac{u|\nabla v|^2}{v}\ge\f1{20}\D(u,v)$.
    Finally $\E\mathcal L_\eps(u_0,v_0)\to\E\mathcal L(u_0,v_0)$ by dominated convergence, since $|f_\eps(\zeta)|\le(\zeta+1)^2+\f1e$, $\mathcal I_\eps(v_0)\le2\into|\nabla\sqrt{v_0}|^2$, and $\E\norm{u_0}_{L^2_\O}^2+\E\into|\nabla\sqrt{v_0}|^2<\infty$ by Assumption~\ref{ass:setting}(c),(d) and in particular $\E\mathcal L(u_0,v_0)\le\E\norm{u_0}_{L^2_\O}^2+2\E\into|\nabla\sqrt{v_0}|^2<\infty$. By Fatou's lemma, monotone convergence and the last claim of Lemma~\ref{lem:step4-f-inequality}, we obtain (i) with $C:=20\,C_3\big(\E\mathcal L(u_0,v_0)+c_0+1+\E\sup_t\norm{\bar v(t)}_{L^2_\O}\big)$, where $\E\sup_t\norm{\bar v(t)}_{L^2_\O}^2\le C\,\E\norm{v_0}_{L^2_\O}^2$ by Lemma~\ref{lem:v-linear-xi}(ii) and Assumption~\ref{ass:setting}(c).

    (ii) The argument is the same, with $p$-th powers. Let $G_R:=\{\norm{\Psi_n}_{\mathcal Y_0}\le R\}\in\F_0$ for $R>0$. We multiply~\eqref{eq:step4-X} by $\mathds 1_{G_R}$ (note that $\mathds 1_{G_R}\mathcal M_\eps$ is again a continuous local martingale), raise it to the power $p$ and take expectations. Lemma~\ref{lem:step4-stochastic-integral} with this $p$, Young's inequality in the form $\E\big[a^{p/2}\big(\int_0^tb\big)^{p/2}\big]\le\eta\,\E a^p+C_\eta T^{p-1}\int_0^t\E b^p$, $\E[\mathds 1_{G_R}X(T)^p]<\infty$ and Gronwall's lemma give
    \begin{equation*}
        \E\big[\mathds 1_{G_R}X(T)^p\big]\le C\Big(\E\big[(\mathcal L_\eps(u_0,v_0)+c_0)^p\big]+1+\E\Lambda^p+\E\Big[\mathds 1_{G_R}\Big(\int_0^\tau|\mathcal R_\eps|\d s\Big)^p\Big]\Big)
    \end{equation*}
    with $C$ independent of $n$, $\eps$ and $R$, and by~\eqref{eq:step4-identity} the same bound holds for $\E\big[\mathds 1_{G_R}(\int_0^\tau\D_\eps\d s)^p\big]$. Here $\mathcal L_\eps(u_0,v_0)+c_0\le2(\mathcal L(u_0,v_0)+c_0)+5|\O|$ by the estimate for $|f_\eps(\zeta)-\zeta\log \zeta|$ and $\into u_0\le\into u_0\log u_0+|\O|$, $\E\Lambda^p<\infty$ by Lemma~\ref{lem:v-linear-xi}(ii) (with $r=\max\{1,\f p2\}$), since $\E\norm{v_0}_{L^2_\O}^{\max\{2,p\}}<\infty$ (for $p<2$ together with $\E\Lambda^p\le(\E\Lambda^2)^{p/2}$), and the last term tends to $0$ as $\eps\to0$ by dominated convergence as in Lemma~\ref{lem:step4-f-inequality}, since on $G_R$ the majorant is bounded by $T^{1/2}\max\{n,R\}^2$. Letting first $\eps\to0$ as in (i) and then $R\to\infty$ proves (ii).
\end{proof}

\subsection{\texorpdfstring{Step V: Removal of the Cutoff and Pathwise Uniqueness}{Step V: Removal of the Cutoff and Pathwise Uniqueness}}
\label{subsec:step-5}

Finally we show that $\P(\tau_n<T)\to0$ as $n\to\infty$, which by Step~III yields a solution on the whole interval $[0,T]$. Since $\norm{\Psi_n}_{\mathcal Y_t}$ contains the $L^2$-norm of $u_n$, which is not controlled in expectation by the Lyapunov functional, we only show that $\norm{\Psi_n}_{\mathcal Y_{\tau_n}}$ is bounded in probability, uniformly in $n$. This suffices, since $\{\tau_n<T\}\subseteq\{\norm{\Psi_n}_{\mathcal Y_{\tau_n}}\ge n\}$.

We first state a lemma which is used to glue the truncated solutions together in Proposition~\ref{prop:step5-existence}.

\begin{lemma}\label{lem:gluing-progressive}
    Let $(\Om,\F,(\F_t)_{t\in[0,T]},\P)$ be a complete filtered probability space satisfying the usual conditions, $E$ a Polish space, $(\sigma_n)_{n\in\N}$ a nondecreasing sequence of $(\F_t)$-stopping times with values in $[0,T]$, and $(X_n)_{n\in\N}$, $X_n\colon[0,T]\times\Om\to E$, a sequence of $(\F_t)$-adapted processes with $\P$-a.s.\ continuous paths satisfying
    \begin{equation}\label{eq:gluing-compatibility}
        X_{n+1}(t)=X_n(t)\qquad\text{for all }t\in[0,\sigma_n],\quad\P\text{-a.s.},\qquad n\in\N.
    \end{equation}
    Set $\tilde\Om:=\bigcup_{n\in\N}\set{\sigma_n\ge T}$ and, for $\omega\in\tilde\Om$, $n(\omega):=\min\set{n\in\N\colon\sigma_n(\omega)\ge T}$. Define
    \begin{equation*}
        X(t,\omega):=X_{n(\omega)}(t,\omega),\qquad t\in[0,T],\ \omega\in\tilde\Om.
    \end{equation*}
    Then there are a $\P$-null set $N$ and an $(\F_t)$-progressively measurable process $Y\colon[0,T]\times\Om\to E$ such that for all $\omega\in\tilde\Om\setminus N$ the path $X(\cdot,\omega)$ is continuous and $X(\cdot,\omega)=Y(\cdot,\omega)$.
\end{lemma}
\begin{proof}
    Let $N\in\F$ be a $\P$-null set such that for $\omega\notin N$ all paths $X_n(\cdot,\omega)$ are continuous and $X_{n+1}(t,\omega)=X_n(t,\omega)$ for all $t\in[0,\sigma_n(\omega)]$ and $n\in\N$. Let $\omega\in\tilde\Om\setminus N$. For $m\ge n(\omega)$ we have $\sigma_m(\omega)\ge\sigma_{n(\omega)}(\omega)=T$, hence by induction $X_m(\cdot,\omega)=X_{n(\omega)}(\cdot,\omega)=X(\cdot,\omega)$ on $[0,T]$. In particular, $X(\cdot,\omega)$ is continuous, and
    \begin{equation*}
        X(t,\omega)=\lim_{m\to\infty}X_m\big(t\wedge\sigma_m(\omega),\omega\big),\qquad t\in[0,T],
    \end{equation*}
    since the sequence is eventually constant. Fix $e_0\in E$. By the usual conditions $N\in\F_0$, so $\tilde X_m:=\mathds 1_{N^c}X_m+\mathds 1_Ne_0$ is adapted with continuous paths, and so is the stopped process $\tilde X_m(\cdot\wedge\sigma_m)$; in particular, $\tilde X_m(\cdot\wedge\sigma_m)$ is progressively measurable. Since $E$ is Polish, the set $L$ of all $(t,\omega)$ at which $\big(\tilde X_m(t\wedge\sigma_m(\omega),\omega)\big)_m$ converges is progressively measurable, and so is the process $Y$ defined as this limit on $L$ and as $e_0$ outside $L$. By the above, $[0,T]\times(\tilde\Om\setminus N)\subseteq L$ and $X=Y$ there. This proves the claim.
\end{proof}

\begin{lemma}\label{lem:step5-v}
    For $n\in\N$ let
    \begin{equation*}
        R_n^v:=\sup_{t\in[0,\tau_n]}\norm{v_n(t)}_{H^1_\O}^2+\int_0^{\tau_n}\norm{v_n}_{H^2_\O}^2\d t .
    \end{equation*}
    Then $\lim_{M\to\infty}\sup_{n\in\N}\P(R_n^v>M)=0$.
\end{lemma}
\begin{proof}
    Let $\Lambda':=\sup_{t\in[0,T]}\big(\norm{\bar v(t)}_{L^2_\O}^2+\norm{\bar v(t)}_{L^\infty_\O}\big)$, which is $\P$-a.s.\ finite and independent of $n$ (Proposition~\ref{prop:v_n-nonneg}), and $Q_n:=\sup_{t\in[0,\tau_n]}\big(\mathcal L(u_n,v_n)(t)+c_0\big)+\int_0^{\tau_n}\D(u_n,v_n)\d s$. By Proposition~\ref{prop:v_n-nonneg}, $0\le v_n\le\bar v$, and since $\into u\log u\ge-c_0$, we have $\into\frac{|\nabla v_n|^2}{v_n}=4\into|\nabla\sqrt{v_n}|^2\le2\big(\mathcal L(u_n,v_n)+c_0\big)$. Hence for $t\le\tau_n$
    \begin{align*}
        \norm{v_n(t)}_{L^2_\O}^2&\le\Lambda',\\
        \norm{\nabla v_n(t)}_{L^2_\O}^2&\le\norm{v_n(t)}_{L^\infty_\O}\into\frac{|\nabla v_n(t)|^2}{v_n(t)}\d x\le2\Lambda'Q_n,\\
        \int_0^{\tau_n}\norm{\Delta v_n}_{L^2_\O}^2\d t&\le\Lambda'\int_0^{\tau_n}\!\!\into\frac{|\Delta v_n|^2}{v_n}\d x\d t\le\Lambda'Q_n .
    \end{align*}
    With $\norm{w}_{H^2_\O}^2=\norm{w}_{H^1_\O}^2+\norm{\Delta w}_{L^2_\O}^2$ this gives $R_n^v\le(1+T)\Lambda'(1+2Q_n)+\Lambda'Q_n\le3(1+T)\Lambda'(1+Q_n)$. By Proposition~\ref{prop:step4-lyapunov}(i), $\E Q_n\le C$, so for $a,M>0$
    \begin{equation*}
        \P(R_n^v>M)\le\P(\Lambda'>a)+\P\big(3(1+T)a(1+Q_n)>M\big)\le\P(\Lambda'>a)+\frac{3(1+T)a(1+C)}{M}.
    \end{equation*}
    Choosing first $a$ and then $M$ large proves the claim.
\end{proof}

\begin{lemma}\label{lem:step5-u}
    For $n\in\N$ let
    \begin{equation*}
        R_n^u:=\sup_{t\in[0,\tau_n]}\norm{u_n(t)}_{L^2_\O}^2+\int_0^{\tau_n}\norm{\nabla u_n}_{L^2_\O}^2\d t .
    \end{equation*}
    Then $\lim_{M\to\infty}\sup_{n\in\N}\P(R_n^u>M)=0$.
\end{lemma}
\begin{proof}
    Fix $n$ and write $(u,v):=(u_n,v_n)$ and $\theta:=\theta_n^{\Psi_n}$. Proposition~\ref{cor:ito-psi-lip} with $\psi(\zeta)=\zeta^2$, applied to the first equation in~\eqref{eq:truncated-weak} (recall $u^+=u$), gives $\P$-a.s.\ for all $t\in[0,T]$
    \begin{equation*}
        \norm{u(t)}_{L^2_\O}^2=\norm{u_0}_{L^2_\O}^2+\int_0^t\Big(-2\norm{\nabla u}_{L^2_\O}^2+4\gamma_1\norm{u}_{L^2_\O}^2+2\theta\into u\nabla v\cdot\nabla u\d x\Big)\d s+M_t,
    \end{equation*}
    with the continuous local martingale $M_t:=2\sum_k\int_0^t\into u^2e_k^{(\delta_1)}\d x\d\beta_k$. Let $\kappa:=4\gamma_1+\norm{\nabla v}_{L^\infty_\O}^2$, which is progressively measurable with $\int_0^T\kappa\d s<\infty$ $\P$-a.s.\ by~Remark~\ref{rem:agmon}, and $\Lambda(t):=\exp\big(-\int_0^t\kappa\d s\big)\in(0,1]$. Since $2\theta\into u\nabla v\cdot\nabla u\le\norm{\nabla u}_{L^2_\O}^2+\norm{u}_{L^2_\O}^2\norm{\nabla v}_{L^\infty_\O}^2$, It\^o's product rule (Lemma~\ref{lem:ito-product}) yields
    \begin{equation*}
        \Lambda(t)\norm{u(t)}_{L^2_\O}^2+\int_0^t\Lambda\norm{\nabla u}_{L^2_\O}^2\d s\le\norm{u_0}_{L^2_\O}^2+\int_0^t\Lambda\d M=:N_t .
    \end{equation*}
    $N$ is a continuous local martingale with $N\ge0$, hence a supermartingale by Fatou's lemma. For $c>0$ and $S:=\inf\{t:N_t\ge c\}\wedge T$, optional stopping gives $c\,\P\big(\sup_{t\in[0,T]}N_t\ge c\big)\le\E N_S\le\E N_0=\E\norm{u_0}_{L^2_\O}^2$. As $\Lambda(t)\ge\exp(-\int_0^{\tau_n}\kappa\d s)$ for $t\le\tau_n$, we obtain
    \begin{equation*}
        R_n^u\le2\exp\Big(\int_0^{\tau_n}\kappa\d s\Big)\sup_{t\in[0,T]}N_t,
    \end{equation*}
    and by~Remark~\ref{rem:agmon} applied to $\nabla v$, $\int_0^{\tau_n}\kappa\d s\le4\gamma_1T+C_E^2\int_0^{\tau_n}\norm{v}_{H^1_\O}\norm{v}_{H^2_\O}\d s\le4\gamma_1T+C_E^2 T^{1/2}R_n^v$. Hence, for $a>4\gamma_1T$,
    \begin{equation*}
        \P(R_n^u>M)\le\P\Big(R_n^v>\frac{a-4\gamma_1T}{C_E^2 T^{1/2}}\Big)+\frac{2e^a\,\E\norm{u_0}_{L^2_\O}^2}{M},
    \end{equation*}
    and Lemma~\ref{lem:step5-v} yields the claim (choose first $a$, then $M$).
\end{proof}

\begin{lemma}\label{lem:step5-2}
    $\P(\tau_n<T)\to0$ as $n\to\infty$.
\end{lemma}
\begin{proof}
    On $\{\tau_n<T\}$ we have $\norm{\Psi_n}_{\mathcal Y_{\tau_n}}\ge n$ by the continuity of $t\mapsto\norm{\Psi_n}_{\mathcal Y_t}$, and $\norm{\Psi_n}_{\mathcal Y_{\tau_n}}^2=R_n^u+R_n^v$. Hence for every $M>0$ and every $n$ with $n^2>2M$ we have $\P(\tau_n<T)\le\P(R_n^u>M)+\P(R_n^v>M)$, and the claim follows from Lemmas~\ref{lem:step5-v} and~\ref{lem:step5-u}.
\end{proof}

\begin{proposition}\label{prop:step5-existence}
    Let $\Om':=\bigcup_{n\in\N}\{\tau_n=T\}$. Then $\P(\Om')=1$, and there is a progressively measurable process $(u,v)$ with $(u,v)=\Psi_n$ on $[0,\tau_n]$ $\P$-a.s.\ for every $n\in\N$. $(u,v)$ is a solution of~\eqref{eq:ito-system} on $[0,T]$ in the sense of Definition~\ref{def:solution}, and $u\ge0$, $0\le v\le\bar v$.
\end{proposition}
\begin{proof}
    By Lemma~\ref{lem:consistency}, $(\tau_n)_n$ is nondecreasing, so the events $\{\tau_n=T\}$ increase and $\P(\Om')=\lim_n\P(\tau_n=T)=1$ by Lemma~\ref{lem:step5-2}. Lemma~\ref{lem:consistency} also gives the compatibility condition~\eqref{eq:gluing-compatibility} for $X_n:=\Psi_n$ and $\sigma_n:=\tau_n$, so Lemma~\ref{lem:gluing-progressive} yields a progressively measurable process $(u,v)$ (the process $Y$ there) with $\P$-a.s.\ continuous paths, which coincides $\P$-a.s.\ with $X$ on $\Om'$. By Lemma~\ref{lem:consistency}, $(u,v)=\Psi_n$ on $[0,\tau_n]$ for every $n$, $\P$-a.s. The regularity required in Definition~\ref{def:solution}, $u\ge0$ and $0\le v\le\bar v$ are inherited from the $\Psi_n$ (Proposition~\ref{prop:truncated-solution} and Step~II). On $\{\tau_n=T\}$, $\Psi_n$ satisfies~\eqref{eq:truncated-weak} with $\theta_n=1$ and $u_n^+=u_n$ on $[0,T)$, i.e.~\eqref{eq:solution-weak}, and the stochastic integrals in~\eqref{eq:truncated-weak} and~\eqref{eq:solution-weak} coincide on $[0,\tau_n]$ by the local property of the stochastic integral, since $(u,v)=\Psi_n$ there. As $\P(\Om')=1$, $(u,v)$ satisfies~\eqref{eq:solution-weak}.
\end{proof}

For pathwise uniqueness we first show that every solution is non-negative. The proof uses a stochastic Gronwall argument.

\begin{lemma}\label{lem:step5-nonneg}
    Every solution $(\tilde u,\tilde v)$ of~\eqref{eq:ito-system} in the sense of Definition~\ref{def:solution} satisfies $\tilde u\ge0$.
\end{lemma}
\begin{proof}
    Proposition~\ref{cor:ito-psi-lip} with $\psi(\zeta)=(\zeta^-)^2$ applies to the first equation in~\eqref{eq:solution-weak}, since $\norm{\tilde u\nabla\tilde v}_{L^2_\O}\le\norm{\tilde u}_{L^2_\O}\norm{\nabla\tilde v}_{L^\infty_\O}\in L^2(0,T)$ $\P$-a.s. As $\nabla\tilde u^-=-\mathds 1_{\{\tilde u<0\}}\nabla\tilde u$, we have $\tilde u\nabla\tilde u^-=-\tilde u^-\nabla\tilde u^-$, and the transport term contributes $-2\into\tilde u\nabla\tilde v\cdot\nabla\tilde u^-\d x=2\into\tilde u^-\nabla\tilde v\cdot\nabla\tilde u^-\d x\le\norm{\nabla\tilde u^-}_{L^2_\O}^2+\norm{\tilde u^-}_{L^2_\O}^2\norm{\nabla\tilde v}_{L^\infty_\O}^2$. Together with the computation in the proof of Proposition~\ref{prop:u_n-nonneg} and $u_0\ge0$ we obtain, for $\varphi(t):=\norm{\tilde u^-(t)}_{L^2_\O}^2$ and $\kappa:=4\gamma_1+\norm{\nabla\tilde v}_{L^\infty_\O}^2$,
    \begin{equation*}
        \varphi(t)\le N(t):=\int_0^t\varphi(s)\kappa(s)\d s+M(t),\qquad\varphi(0)=N(0)=0,
    \end{equation*}
    with a continuous local martingale $M$, $M(0)=0$; in particular $N\ge0$. Define $\Lambda(t):=\exp(-\int_0^t\kappa(s)\d s)\in(0,1]$, which fulfills $\d\Lambda(t)=-\kappa(t)\Lambda(t)\d t$, and $Z(t):=\Lambda(t)N(t)$, which by the product rule (Lemma~\ref{lem:ito-product}) fulfills
    \begin{equation*}
        0\le Z(t)=\int_0^t\Lambda(s)\big(\varphi(s)-N(s)\big)\kappa(s)\d s+\int_0^t\Lambda(s)\d M(s)=:A(t)+\tilde M(t),
    \end{equation*}
    with $A\le0$ because $\varphi\le N$. Hence $\tilde M=Z-A\ge0$ is a non-negative local martingale, thus a supermartingale by Fatou's lemma, with $\E[\tilde M(t)]\le\tilde M(0)=0$, so $\tilde M=0$ $\P$-a.s.\ in $[0,T]$. Then $Z=A\le0$, hence $\Lambda N=Z=0$, $N=0$ and $\varphi\le N=0$ in $[0,T]$, which yields the claim.
\end{proof}

\begin{proposition}\label{prop:step5-uniqueness}
    Pathwise uniqueness holds for~\eqref{eq:ito-system} in the class of Definition~\ref{def:solution}: if $(\tilde u,\tilde v)$ is a solution with the same initial values, then $(\tilde u,\tilde v)=(u,v)$ up to indistinguishability.
\end{proposition}
\begin{proof}
    Let $\tilde\Psi:=(\tilde u,\tilde v)$; by Lemma~\ref{lem:step5-nonneg}, $\tilde u^+=\tilde u$. Fix $n$ and let $\sigma:=\inf\{t\in[0,T]:\norm{\tilde\Psi}_{\mathcal Y_t}\ge n\}\wedge\tau_n$. The difference $\delta:=\tilde\Psi-\Psi_n$ satisfies~\eqref{eq:u-G-weak} and~\eqref{eq:v-g-weak} with zero initial values and the forcings $G:=\tilde u\nabla\tilde v-G_n(\Psi_n)$ and $g:=\tilde u\tilde v-g_n(\Psi_n)$, which are $\P$-a.s.\ square integrable in time. On $[0,\sigma)$ we have $\theta_n^{\tilde\Psi}=1$, so $(G,g)=(G_n(\tilde\Psi)-G_n(\Psi_n),g_n(\tilde\Psi)-g_n(\Psi_n))$ there. Moreover $\E\norm{\delta}_{\mathcal Y_\sigma}^2\le4\,\E\max\{n,\norm{\Psi_n}_{\mathcal Y_0}\}^2<\infty$. Exactly as in the proof of Lemma~\ref{lem:consistency}, Lemmas~\ref{lem:linear-difference} and~\ref{lem:lipschitz-truncated} applied on $[\sigma\wedge(k-1)T_0,\sigma\wedge kT_0]$, $k=1,\dots,K$, give $\delta=0$ on $[0,\sigma]$. Consequently $\norm{\tilde\Psi}_{\mathcal Y_t}=\norm{\Psi_n}_{\mathcal Y_t}$ for $t\le\sigma$, which implies $\sigma=\tau_n$, i.e.\ $\tilde\Psi=\Psi_n=(u,v)$ on $[0,\tau_n]$. Since $\P(\tau_n=T)\to1$ by Lemma~\ref{lem:step5-2}, $\tilde\Psi=(u,v)$ on $[0,T]$ $\P$-a.s.
\end{proof}

\begin{proof}[Proof of Theorem~\ref{thm:main}]
    Fix $T>0$. Existence on $[0,T]$, $u\ge0$, $0\le v\le\bar v$ and pathwise uniqueness on $[0,T]$ are Propositions~\ref{prop:step5-existence} and~\ref{prop:step5-uniqueness}. Since $(u,v)=\Psi_n$ on $[0,\tau_n]$ and $\tau_n=T$ for all large $n$ $\P$-a.s., the mild forms of Lemma~\ref{lem:u-forcing}(ii) (with $G=G_n(\Psi_n)$) and of Lemma~\ref{lem:v-forcing}(ii) (with $g=g_n(\Psi_n)$) carry over to $(u,v)$, so $(\A,(\W_1,\W_2),(u,v))$ is a martingale solution, see Remark~\ref{rem:solution-concepts}.

    (i) For $\P$-a.e.\ $\omega$ the quantities $\sup_{t\le\tau_n}(\mathcal L(u_n,v_n)(t)+c_0)$ and $\int_0^{\tau_n}\D(u_n,v_n)\d s$ are eventually equal to $\sup_{t\le T}(\mathcal L(u,v)(t)+c_0)$ and $\int_0^T\D(u,v)\d s$. Fatou's lemma and Proposition~\ref{prop:step4-lyapunov}(i) give
    \begin{equation*}
        \E\Big[\sup_{t\in[0,T]}\big(\mathcal L(u,v)(t)+c_0\big)\Big]+\E\Big[\int_0^T\D(u,v)\d s\Big]\le C .
    \end{equation*}
    For $a\ge0$ and $b\in\R$ we have $ab\le a\log a-a+e^b$, since $e^b$ is the maximum of $a\mapsto ab-a\log a+a$. With $a=(u(t))^*(\zeta)$ and $b=\f12\log\frac{|\O|}{\zeta}$, integration over $\zeta\in(0,|\O|)$ and the equimeasurability of $(u(t))^*$ and $u(t)\ge0$ give
    \begin{equation*}
        \norm{u(t)}_{\llogl_\O}\le2\into u(t)\log u(t)\d x-2\into u(t)\d x+2\int_0^{|\O|}\Big(\frac{|\O|}{\zeta}\Big)^{1/2}\d \zeta\le2\big(\mathcal L(u,v)(t)+c_0\big)+4|\O| .
    \end{equation*}
    Together with $2\into|\nabla\sqrt v|^2\le\mathcal L(u,v)+c_0$, this proves (i).

    (ii) By Proposition~\ref{prop:step4-lyapunov}(ii) with $rp$ in place of $p$ and Fatou's lemma as in (i),
    \begin{equation*}
        \E\Big[\sup_{t\in[0,T]}\big(\mathcal L(u,v)(t)+c_0\big)^{rp}\Big]+\E\Big[\Big(\int_0^T\D(u,v)\d s\Big)^{rp}\Big]\le C_{rp}.
    \end{equation*}
    As in the proof of Lemma~\ref{lem:step5-v}, $\norm{\nabla v(t)}_{L^2_\O}^2\le2\norm{\bar v(t)}_{L^\infty_\O}(\mathcal L(u,v)(t)+c_0)$ and $\int_0^T\norm{\Delta v}_{L^2_\O}^2\d t\le\sup_t\norm{\bar v(t)}_{L^\infty_\O}\int_0^T\D(u,v)\d s$. Hence, with $S:=\sup_t\norm{\bar v(t)}_{L^\infty_\O}$ and $Q:=\sup_t\big(\mathcal L(u,v)(t)+c_0\big)+\int_0^T\D(u,v)\d s$,
    \begin{equation*}
        Y:=\sup_t\norm{\nabla v(t)}_{L^2_\O}^2+\int_0^T\norm{\Delta v}_{L^2_\O}^2\d t\le2SQ .
    \end{equation*}
    With $p':=\f p{p-1}$, so that $rp'\le q$, H\"older's inequality and $(a+b)^{rp}\le2^{rp-1}(a^{rp}+b^{rp})$ give
    \begin{equation*}
        \E Y^r\le2^r\big(\E S^{rp'}\big)^{1/p'}\big(\E Q^{rp}\big)^{1/p}\le4^r\big(\E S^{rp'}\big)^{1/p'}C_{rp}^{1/p},
    \end{equation*}
    and
    \begin{equation*}
        \E S^{rp'}\le C_E^{rp'}\big(\E\sup_t\norm{\bar v(t)}_{H^1_\O}^q\big)^{rp'/q}\le C\big(\E\norm{v_0}_{H^1_\O}^q\big)^{rp'/q}<\infty
    \end{equation*}%
    by~Remark~\ref{rem:agmon}, Jensen's inequality and Lemma~\ref{lem:v-forcing}(iii),(v) with $g=0$; here $C_{rp}$ is finite by Proposition~\ref{prop:step4-lyapunov}(ii) with $rp$ in place of $p$, since $\E\norm{v_0}_{L^2_\O}^{rp}<\infty$, and the constants depend only on the quantities listed in Theorem~\ref{thm:main}(ii). Finally, in one dimension
    \begin{equation*}
        \int_0^T\norm{\nabla v}_{H^1_\O}^2\d t=\int_0^T\big(\norm{\nabla v}_{L^2_\O}^2+\norm{\Delta v}_{L^2_\O}^2\big)\d t\le T\sup_t\norm{\nabla v(t)}_{L^2_\O}^2+\int_0^T\norm{\Delta v}_{L^2_\O}^2\d t,
    \end{equation*}
    so the left-hand side of the estimate in Theorem~\ref{thm:main}(ii) is bounded by $(1+T)^r\E Y^r$. This proves (ii).

    \emph{Global solution.} Assumptions~\ref{ass:noise} and~\ref{ass:setting} do not involve $T$, and $\Filt$, $\W_1$ and $\W_2$ are defined for all $t\ge0$, so the above applies for every $T>0$. For $N\in\N$ let $\Psi^N$ denote the solution on $[0,N]$ obtained above with $T=N$. The restriction of $\Psi^{N+1}$ to $[0,N]$ is a solution on $[0,N]$ in the sense of Definition~\ref{def:solution}, since the regularity and~\eqref{eq:solution-weak} for $t\in[0,N]$ are inherited. By Proposition~\ref{prop:step5-uniqueness} with $T=N$, there is a $\P$-null set $Z_N$ such that $\Psi^{N+1}(t,\omega)=\Psi^N(t,\omega)$ for all $t\in[0,N]$ and $\omega\in\Om\setminus Z_N$. The union $Z:=\bigcup_{N\in\N}Z_N$ is a $\P$-null set, and $Z\in\F_0$ by the usual conditions. We define $\Psi(t,\omega):=\Psi^N(t,\omega)$ for $\omega\in\Om\setminus Z$ and $t\in[0,N]$, which does not depend on the choice of $N\ge t$, and $\Psi(t,\omega):=0$ for $\omega\in Z$. For $t\ge0$ and $N\ge t$ we have $\Psi=\mathds 1_{\Om\setminus Z}\Psi^N$ on $[0,t]\times\Om$, so $\Psi$ is progressively measurable. Moreover, for every $T>0$ and $N\ge T$, $\Psi$ and $\Psi^N$ coincide on $[0,T]\times(\Om\setminus Z)$, so the restriction of $\Psi$ to $[0,T]$ is a solution on $[0,T]$ for every $T>0$. Since the conditions of Definition~\ref{def:solution} on $[0,\infty)$ hold $\P$-a.s.\ as soon as they hold $\P$-a.s.\ on $[0,N]$ for every $N\in\N$ (countably many null sets), $\Psi$ is a solution on $[0,\infty)$. From now on we write $(u,v):=\Psi$. If $\tilde\Psi$ is a solution on $[0,\infty)$ with the same initial values, then its restriction to $[0,N]$ is a solution on $[0,N]$, and Proposition~\ref{prop:step5-uniqueness} with $T=N$ gives $\tilde\Psi=\Psi^N=\Psi$ on $[0,N]$ $\P$-a.s.\ for every $N\in\N$, so $\tilde\Psi$ and $\Psi$ are indistinguishable on $[0,\infty)$. In the same way, for every $T>0$ the restriction of $\Psi$ to $[0,T]$ is indistinguishable from the solution on $[0,T]$ constructed above. Hence the properties shown above for that solution, i.e.\ $u\ge0$, $0\le v\le\bar v$, the strong and martingale solution property and the bounds (i) and (ii), hold on $[0,T]$ for every $T>0$. Here the process $\bar v$ on $[0,\infty)$ is obtained in the same way from Lemma~\ref{lem:v-forcing}(v) with $T=N$, using the uniqueness statement in Lemma~\ref{lem:v-forcing}(i) in place of Proposition~\ref{prop:step5-uniqueness}. For every $T>0$, its restriction to $[0,T]$ is the process $\bar v$ of Lemma~\ref{lem:v-forcing}(v). Taking the union of the exceptional sets for the two constructions and for the comparison on $[0,N]$, $N\in\N$, we obtain a single null set outside which $u(t)\ge0$ and $0\le v(t)\le\bar v(t)$ a.e.\ in $\O$ for every $t\ge0$.
\end{proof}

\begin{proof}[Proof of Corollary~\ref{cor:continuous-dependence}]
    Fix $T>0$ and write $\Psi^k:=(u^k,v^k)$, including $\Psi^0:=(u,v)$. Constants below may depend on $T$, $|\O|$ and the fixed noise parameters.

    \emph{Uniform bounds in probability.} Let $\Psi_n^k$, $\tau_n^k$, $Q_n^k$, $\Lambda_k'$ and $R_n^{u,k},R_n^{v,k}$ denote the objects of Steps~IV--V for initial data $(u_0^k,v_0^k)$. Proposition~\ref{prop:step4-lyapunov}(i), with the explicit constant at the end of its proof, gives
    \begin{equation*}
        \sup_{k\ge0,n\in\N}\E Q_n^k\le C_T(M_0),
    \end{equation*}
    since $\E[\mathcal L(u_0^k,v_0^k)+c_0]\le c_0+\E\norm{u_0^k}_{L^2_\O}^2+2\E\into|\nabla\sqrt{v_0^k}|^2$ and $\E\norm{v_0^k}_{L^2_\O}^2\le M_0$. The regularization limit in that proposition is taken separately for each $(k,n)$; the resulting bound is uniform, so uniform convergence of the regularization errors is not needed. By Lemma~\ref{lem:v-forcing}(iii) with $p=2$, $g=0$, and Remark~\ref{rem:agmon},
    \begin{equation*}
        \sup_{k\ge0}\E\Lambda_k'
        \le\sup_{k\ge0}\E\Big[\sup_{t\le T}\norm{\bar v^k(t)}_{H^1_\O}^2
                    +C_E\sup_{t\le T}\norm{\bar v^k(t)}_{H^1_\O}\Big]
        \le C_T(M_0+\sqrt{M_0}).
    \end{equation*}
    The estimate in the proof of Lemma~\ref{lem:step5-v} consequently yields, for $a,M>0$,
    \begin{equation*}
        \sup_{k,n}\P(R_n^{v,k}>M)
        \le\frac{C_T(M_0+\sqrt{M_0})}{a}
             +\frac{3(1+T)a(1+C_T(M_0))}{M}.
    \end{equation*}
    Choosing first $a$ and then $M$ large proves uniform boundedness in probability of $R_n^{v,k}$. The final inequality in the proof of Lemma~\ref{lem:step5-u}, with $\E\norm{u_0^k}_{L^2_\O}^2\le M_0$, gives the same conclusion for $R_n^{u,k}$. Hence
    \begin{equation*}
        \lim_{M\to\infty}\sup_{k,n}
        \P\Big(\norm{\Psi_n^k}_{\mathcal Y_{\tau_n^k}}^2>M\Big)=0.
    \end{equation*}
    For each $k$, Proposition~\ref{prop:step5-existence} and pathwise uniqueness imply that $\Psi_n^k=\Psi^k$ on $[0,T]$ and $\tau_n^k=T$ for all sufficiently large $n$, almost surely. Passing to the limit in the corresponding indicator functions, and using the preceding uniform bound (with $M=R^2/2$), proves
    \begin{equation}\label{eq:cd-uniform-tail}
        b_T(R):=\sup_{k\ge0}\P\Big(\norm{\Psi^k}_{\mathcal Y_T}\ge R\Big)
        \longrightarrow0\qquad(R\to\infty).
    \end{equation}

    \emph{The linear estimate with different initial values.} The proof of Lemma~\ref{lem:linear-difference} also gives, for a pair $Z$ satisfying its linear equations with initial value $Z_0\in L^2(\Om;L^2_\O\times H^1_\O)$ and forcings $G,g$,
    \begin{equation}\label{eq:cd-linear}
        \E\norm{Z}_{\mathcal Y_\sigma}^2
        \le C_*\left(\E\norm{Z_0}_{L^2_\O\times H^1_\O}^2
              +\E\int_0^\sigma\big(\norm{G}_{L^2_\O}^2+\norm{g}_{L^2_\O}^2\big)\d s\right)
    \end{equation}
    for every stopping time $\sigma\le T$, where $C_*=C_*(\gamma_1,\gamma_2,\gamma_2',T)\ge1$ is independent of $\sigma$, the data and the forcings. To see this, construct the two linear solutions with the same initial value $Z_0$ and forcings $\mathds 1_{[0,\sigma]}G$, $\mathds 1_{[0,\sigma]}g$. The stochastic-interval uniqueness argument in Lemma~\ref{lem:linear-difference} identifies them with $Z$ up to $\sigma$. Lemmas~\ref{lem:u-forcing}(iii) and~\ref{lem:v-forcing}(iii), both with $p=2$, give~\eqref{eq:cd-linear}, using $\int_0^\sigma\norm{v}_{H^2_\O}^2\d s\le T\sup_{s\le\sigma}\norm{v(s)}_{H^1_\O}^2+\int_0^\sigma\norm{\Delta v}_{L^2_\O}^2\d s$. As in that lemma, only almost sure square integrability of the original forcings is needed; if the right-hand side is infinite there is nothing to prove.

    \emph{Localization and the difference bound.} For $R\ge1$ define the stopping time
    \begin{equation*}
        \sigma_R^k:=\inf\Big\{t\in[0,T]:
            \max\big\{\norm{\Psi^k}_{\mathcal Y_t},\norm{\Psi^0}_{\mathcal Y_t}\big\}\ge R\Big\}\wedge T,
        \qquad\inf\emptyset:=T.
    \end{equation*}
    Continuity and adaptedness of the path norms justify the stopping-time property, and~\eqref{eq:cd-uniform-tail} gives
    \begin{equation*}
        \sup_{k\ge1}\P(\sigma_R^k<T)\le2b_T(R)\longrightarrow0.
    \end{equation*}
    Put $n_R:=\lceil R\rceil$ and $\delta^k:=\Psi^k-\Psi^0$. On $[0,\sigma_R^k)$ both cutoffs at level $n_R$ equal one. Since $u^k,u\ge0$, the difference equations have initial value $(u_0^k-u_0,v_0^k-v_0)$ and forcings
    \begin{equation*}
        G=u^k\nabla v^k-u\nabla v,\qquad g=u^kv^k-uv,
    \end{equation*}
    which there equal $G_{n_R}(\Psi^k)-G_{n_R}(\Psi^0)$ and $g_{n_R}(\Psi^k)-g_{n_R}(\Psi^0)$. They are almost surely square integrable in time by Definition~\ref{def:solution} and Remark~\ref{rem:agmon}. Also
    \begin{equation*}
        \norm{\delta^k}_{\mathcal Y_{\sigma_R^k}}^2
        \le2\max\{R^2,\norm{\Psi^k}_{\mathcal Y_0}^2\}
             +2\max\{R^2,\norm{\Psi^0}_{\mathcal Y_0}^2\},
    \end{equation*}
    so its expectation is finite, including when $\sigma_R^k=0$.

    Choose $K\in\N$ so that $q:=C_*C(n_R)(T/K)^{1/2}\le1/2$, with $C(n_R)$ from Lemma~\ref{lem:lipschitz-truncated}, and set $s_j:=\sigma_R^k\wedge jT/K$, $j=0,\ldots,K$, and $A_j:=\E\norm{\delta^k}_{\mathcal Y_{s_j}}^2$. Applying~\eqref{eq:cd-linear} at $s_j$ and~\eqref{eq:G-lipschitz} pathwise on each $[s_{i-1},s_i]$ gives
    \begin{equation*}
        A_j\le C_*d_k+q\sum_{i=1}^j A_i,
        \qquad\text{hence}\qquad
        A_j\le2C_*d_k+\sum_{i=1}^{j-1}A_i\le2^jC_*d_k.
    \end{equation*}
    The last inequality follows by induction where all absorptions are legitimate by the preceding integrability bound. Thus $\E\norm{\delta^k}_{\mathcal Y_{\sigma_R^k}}^2\le C(R,T)d_k$ with $C(R,T):=2^KC_*$, independent of $k$. This is the short-interval argument of Proposition~\ref{prop:step5-uniqueness}, retaining both the initial error and the errors on earlier intervals.

    Finally, on $\{\sigma_R^k=T\}$ the stopped and full norms coincide, so Markov's inequality yields
    \begin{equation*}
        \P\Big(\norm{\delta^k}_{\mathcal Y_T}^2>\eps\Big)
        \le\P(\sigma_R^k<T)+\frac{C(R,T)d_k}{\eps}
        \le2b_T(R)+\frac{C(R,T)d_k}{\eps}.
    \end{equation*}
    First let $k\to\infty$ for fixed $R$, using~\eqref{eq:cd-initial-convergence}, and then $R\to\infty$, using~\eqref{eq:cd-uniform-tail}. This proves~\eqref{eq:cd-conclusion} for every $T>0$ and $\eps>0$.
\end{proof}

\section*{Acknowledgments}

I am deeply grateful to Johannes Lankeit, who has guided me since the beginning of my Bachelor's studies and from whom I learned nearly everything I know about chemotaxis. I also thank him for many helpful discussions, for carefully reading the manuscript and for valuable suggestions. Parts of this work are based on my Bachelor's thesis at Leibniz University Hannover, whose topic emerged from discussions with him.

\appendix
\section{\texorpdfstring{Proof of the It\^o formula for $\into\psi(w)$}{Proof of the Ito formula for int psi(w)}}\label{app:ito-psi}

Throughout this appendix we assume \ref{S1}--\ref{S3} of Section~\ref{subsec:ito-psi}. We first treat $\psi\in C^2(\R)$ with bounded second derivative (Proposition~\ref{prop:ito-psi-smooth}), then show that the level sets of $w$ do not contribute to the It\^o correction term (Lemma~\ref{lem:level-sets}), and finally prove Proposition~\ref{cor:ito-psi-lip} by mollification.

For $y\in H$ we write $\Phi_\psi(y):=\into\psi(y)$.

\begin{proposition}[It\^o formula for $\into\psi(w)$, smooth case]\label{prop:ito-psi-smooth}
    Assume \ref{S1}--\ref{S3}, and let $\psi\in C^2(\R)$ with $L_\psi:=\sup_{\zeta\in\R}|\psi''(\zeta)|<\infty$. Then $\P$-a.s.\ $\psi'(w)\in L^2(0,T;V)\cap L^\infty(0,T;H)$, all terms in \eqref{eq:ito-psi} are well defined, and for every $t\in[0,T]$, \eqref{eq:ito-psi} holds $\P$-a.s.
\end{proposition}
\begin{proof}
    The formula is a special case of~\cite[Lemma~2.15]{Pardoux2021} (see also~\cite[Theorem~3.1]{Krylov2013} for a short proof by resolvent regularization), applied with $u:=w$, $v:=F$, the continuous $H$-valued local martingale $M_t:=\int_0^tG\d\W(s)$ and $\Phi:=\Phi_\psi$. Indeed, by~\eqref{eq:weak-ito} for $\varphi$ in a countable dense subset of $V$, $\P$-a.s.\ $w(t)=w_0+\int_0^tF\d s+M_t$ in $V^*$ for all $t\in[0,T]$. Moreover, the stochastic integral $\int_0^t(D\Phi_\psi(w),\d M_s)_H$ of~\cite{Pardoux2021} is the stochastic integral in~\eqref{eq:ito-psi}, and its correction term equals $\f12\int_0^t\operatorname{Tr}\big(D^2\Phi_\psi(w)GG^*\big)\d s=\f12\sum_k\int_0^tD^2\Phi_\psi(w)[Ge_k,Ge_k]\d s$, which is the last term in~\eqref{eq:ito-psi} by~\eqref{eq:Phi-psi-derivatives} below. It remains to verify the assumptions on $\Phi_\psi$ and the integrability of all terms.

    Let $y,h,k\in H$. Since $|\psi(\zeta+\eta)-\psi(\zeta)-\psi'(\zeta)\eta|\le\f{L_\psi}2\eta^2$ and $\psi'$ is Lipschitz continuous with constant $L_\psi$, we have $\Phi_\psi\in C^1(H;\R)$, and $y\mapsto D\Phi_\psi(y)$ is Lipschitz continuous on $H$. By dominated convergence, $D\Phi_\psi$ is G\^ateaux differentiable, and
    \begin{equation}\label{eq:Phi-psi-derivatives}
        D\Phi_\psi(y)[h]=\into\psi'(y)h,\qquad D^2\Phi_\psi(y)[h,k]=\into\psi''(y)hk .
    \end{equation}
    Let $Q=\sum_js_j(\cdot,f_j)_Hg_j$ be a trace class operator on $H$ with $\sum_j|s_j|<\infty$ and $\|f_j\|_H=\|g_j\|_H=1$. Then $\operatorname{Tr}(D^2\Phi_\psi(y)Q)=\sum_js_j\into\psi''(y)f_jg_j$. If $y_n\to y$ in $H$, every subsequence has a further subsequence along which $\psi''(y_n)\to\psi''(y)$ a.e.\ in $\O$. Dominated convergence with the bound $L_\psi|s_j||f_jg_j|$, which is summable in $j$ in $L^1(\O)$, shows that $y\mapsto\operatorname{Tr}(D^2\Phi_\psi(y)Q)$ is continuous on $H$. For $y\in V$, the chain rule~\cite[Lemma~7.5]{GilbargTrudinger2001} gives $\psi'(y)\in V$ with $\nabla\psi'(y)=\psi''(y)\nabla y$. Hence, with $c_\psi:=|\psi'(0)||\O|^{1/2}$,
    \begin{equation}\label{eq:psi-bounds}
        \|\psi'(y)\|_H\le c_\psi+L_\psi\|y\|_H,\qquad\|\psi'(y)\|_V\le c_\psi+L_\psi\|y\|_V .
    \end{equation}
    If $y_n\to y$ in $V$, then $\psi'(y_n)\to\psi'(y)$ in $H$ and $(\psi'(y_n))_n$ is bounded in $V$ by~\eqref{eq:psi-bounds}, so $\psi'(y_n)\rightharpoonup\psi'(y)$ weakly in $V$. Thus all assumptions of~\cite[Lemma~2.15]{Pardoux2021} are satisfied.

    Finally, by~\eqref{eq:psi-bounds}, $\psi'(w)\in L^2(0,T;V)\cap L^\infty(0,T;H)$ and
    \begin{align*}
        |\langle F,\psi'(w)\rangle_{V^*,V}|&\le\|F\|_{V^*}\big(c_\psi+L_\psi\|w\|_V\big)\in L^1(0,T),\\
        \|G^*\psi'(w)\|_\H&\le\|G\|_{L_2(\H,H)}\big(c_\psi+L_\psi\|w\|_{L^\infty(0,T;H)}\big)\in L^2(0,T),\\
        \sum_k\into|\psi''(w)|(Ge_k)^2&\le L_\psi\|G\|_{L_2(\H,H)}^2\in L^1(0,T),
    \end{align*}
    and $\psi(w(t)),\psi(w_0)\in L^1(\O)$, so all terms in~\eqref{eq:ito-psi} are well defined.
\end{proof}

\begin{lemma}[Level sets]\label{lem:level-sets}
    Assume \ref{S1}--\ref{S3}. Then for every $c\in\R$, $\P$-a.s.,
    \begin{equation*}
        \sum_{k\in\Z}\int_0^T\into\mathds 1_{\{w(s)=c\}}\,(G(s)e_k)^2\d s=0 .
    \end{equation*}
\end{lemma}
\begin{proof}
    For $\varepsilon>0$ let $\chi_\varepsilon\in C(\R)$ with $0\le\chi_\varepsilon\le1$, $\chi_\varepsilon=1$ on $[c-\varepsilon,c+\varepsilon]$ and $\chi_\varepsilon=0$ outside $(c-2\varepsilon,c+2\varepsilon)$. Set $\psi_\varepsilon(\zeta):=\int_c^{\zeta}\int_c^y\chi_\varepsilon(z)\d z\d y$. Then $\psi_\varepsilon\in C^2(\R)$, $\psi_\varepsilon''=\chi_\varepsilon$, $|\psi_\varepsilon'|\le4\varepsilon$ and $|\psi_\varepsilon(\zeta)|\le4\varepsilon|\zeta-c|$. Proposition~\ref{prop:ito-psi-smooth} at $t=T$ and $\chi_\varepsilon\ge\mathds 1_{\{c\}}$ give
    \begin{align*}
        0\le\f12\sum_{k}\int_0^T\into\mathds 1_{\{w=c\}}(Ge_k)^2\d s&\le\into\psi_\varepsilon(w(T))-\into\psi_\varepsilon(w_0)\\
        &\quad-\int_0^T\langle F,\psi_\varepsilon'(w)\rangle_{V^*,V}\d s-\int_0^T\big(\psi_\varepsilon'(w),G\d\W(s)\big)_H .
    \end{align*}
    We show that the right-hand side tends to $0$ in probability as $\varepsilon\to0$, which proves the claim.

    The first two terms are bounded by $4\varepsilon(\|w(T)-c\|_{L^1_\O}+\|w_0-c\|_{L^1_\O})$. For $s$ with $w(s)\in V$ we have $\|\psi_\varepsilon'(w)\|_H\le4\varepsilon|\O|^{1/2}$ and $\nabla\psi_\varepsilon'(w)=\chi_\varepsilon(w)\nabla w\to\mathds 1_{\{w=c\}}\nabla w=0$ in $H$. This follows by dominated convergence, since $\nabla w=0$ a.e.\ on $\{w=c\}$ \cite[Lemma~7.7]{GilbargTrudinger2001}. Since $\|\psi_\varepsilon'(w)\|_V\le4\varepsilon|\O|^{1/2}+\|w\|_V$, the drift term tends to $0$ by dominated convergence. Finally, $\int_0^T\|G^*\psi_\varepsilon'(w)\|_\H^2\d s\le16\varepsilon^2|\O|\int_0^T\|G\|_{L_2(\H,H)}^2\d s\to0$, so the stochastic integral tends to $0$ in probability.
\end{proof}

\begin{proof}[Proof of Proposition~\ref{cor:ito-psi-lip}]
    Let $y\in V$. Since $d=1$, $y$ is absolutely continuous, and so is $\psi'(y)$, as $\psi'$ is Lipschitz continuous. At a.e.\ $x$ with $y(x)\notin\{\zeta_1,\dots,\zeta_m\}$, the classical chain rule gives $\nabla\psi'(y)(x)=\psi''(y(x))\nabla y(x)$. On $\{y\in\{\zeta_1,\dots,\zeta_m\}\}$ we have $\nabla y=0$ a.e.~\cite[Lemma~7.7]{GilbargTrudinger2001}, and at every such $x$ where $y$ and $\psi'(y)$ are differentiable, $|\psi'(y(x+h))-\psi'(y(x))|\le L_\psi|y(x+h)-y(x)|=o(h)$ yields $\nabla\psi'(y)(x)=0$. Hence $\psi'(y)\in V$ with $\nabla\psi'(y)=\psi''(y)\nabla y$ for every choice of the values $\psi''(\zeta_j)$, \eqref{eq:psi-bounds} holds, and all terms are well defined as in the proof of Proposition~\ref{prop:ito-psi-smooth}.

    Let $\rho_\varepsilon$ be a symmetric mollifier supported in $[-\varepsilon,\varepsilon]$ and $\psi_\varepsilon:=\psi*\rho_\varepsilon\in C^\infty(\R)$. Since $\psi''\in L^\infty(\R)$ is the weak derivative of $\psi'$, we have $\psi_\varepsilon''=\psi''*\rho_\varepsilon$. Hence:
    \begin{itemize}
        \item $|\psi_\varepsilon''|\le L_\psi$, and $\psi_\varepsilon''(\zeta)\to\psi''(\zeta)$ for $\zeta\notin\{\zeta_1,\dots,\zeta_m\}$;
        \item $|\psi_\varepsilon'-\psi'|\le L_\psi\varepsilon$;
        \item $|\psi_\varepsilon-\psi|\le\f{L_\psi}2\varepsilon^2$, using $\int z\rho_\varepsilon(z)\d z=0$ and $|\psi(\zeta-z)-\psi(\zeta)+\psi'(\zeta)z|\le\f{L_\psi}2z^2$.
    \end{itemize}
    Apply Proposition~\ref{prop:ito-psi-smooth} to $\psi_\varepsilon$ at fixed $t$ and let $\varepsilon\to0$.

    The first two terms converge by uniform convergence. For $s$ with $w(s)\in V$ we have $\|\psi_\varepsilon'(w)-\psi'(w)\|_H\le L_\psi\varepsilon|\O|^{1/2}$. Moreover, $\psi_\varepsilon''(w)\nabla w\to\psi''(w)\nabla w$ a.e.\ in $\O$: on $\{w\notin\{\zeta_j\}\}$ by pointwise convergence, and on $\{w\in\{\zeta_j\}\}$ because $\nabla w=0$ a.e.\ there. The domination is by $L_\psi|\nabla w|$. Hence $\psi_\varepsilon'(w)\to\psi'(w)$ in $V$ with $\|\psi_\varepsilon'(w)\|_V\le c_\psi+L_\psi\varepsilon|\O|^{1/2}+L_\psi\|w\|_V$, and the drift term converges by dominated convergence.

    The stochastic integrals converge in probability, since
    \begin{equation*}
        \|G^*(\psi_\varepsilon'(w)-\psi'(w))\|_\H\le L_\psi\varepsilon|\O|^{1/2}\|G\|_{L_2(\H,H)} .
    \end{equation*}

    For the correction term, consider the finite measure $\mu(\d s,\d x,k):=(G(s)e_k)(x)^2\d s\d x$ on $[0,T]\times\O\times\Z$. By Lemma~\ref{lem:level-sets}, $\{w\in\{\zeta_1,\dots,\zeta_m\}\}$ is a $\mu$-null set, and outside this set $\psi_\varepsilon''(w)\to\psi''(w)$. Since $|\psi_\varepsilon''(w)-\psi''(w)|\le2L_\psi$, dominated convergence with respect to $\mu$ yields convergence of the correction term.

    The same argument shows that the values $\psi''(\zeta_j)$ do not affect the right-hand side. Finally, if $w\in C([0,T];H)$, both sides of~\eqref{eq:ito-psi} are continuous in $t$ ($\Phi_\psi$ is continuous on $H$, since $|\psi(\zeta)-\psi(\tilde\zeta)|\le(|\psi'(0)|+L_\psi(|\zeta|+|\tilde\zeta|))|\zeta-\tilde\zeta|$, and the stochastic integral has continuous paths), so the identity extends from a countable dense subset of $[0,T]$ to all $t\in[0,T]$.
\end{proof}

\section*{Declaration of generative AI and AI-assisted technologies in the manuscript preparation process}

During the preparation of this work the author used Claude (Anthropic) in order to improve language and presentation, to edit the \LaTeX{} source, to check proofs and references for errors, and to draft proofs of individual auxiliary results and revisions of arguments. The author also used a GPT model (OpenAI, via Codex) in order to independently check the globalization argument and to draft Corollary~\ref{cor:continuous-dependence} and Remark~\ref{rem:wellposedness}. After using these tools, the author reviewed, verified and edited all content, including every proof and every reference, and takes full responsibility for the content of the published article.

\printbibliography

\end{document}